%% file: main.tex
\pdfoutput=1
\documentclass[11pt]{article}
\usepackage[T1]{fontenc}
\usepackage{lmodern,amsmath,amssymb,amsthm,mathtools,booktabs,array,graphicx,microtype}
\usepackage[a4paper,margin=27mm]{geometry}
\usepackage[hidelinks]{hyperref}
\allowdisplaybreaks
\newcommand{\R}{\mathbb R}
\newcommand{\C}{\mathbb C}

\newcommand{\dd}{\,\mathrm d}
\DeclareMathOperator{\diag}{diag}
\DeclareMathOperator{\tr}{tr}

\DeclareMathOperator{\sgn}{sgn}
\newtheorem{theorem}{Theorem}[section]
\newtheorem{proposition}[theorem]{Proposition}
\newtheorem{lemma}[theorem]{Lemma}
\newtheorem{corollary}[theorem]{Corollary}
\theoremstyle{remark}
\newtheorem{remark}[theorem]{Remark}
\newtheoremstyle{mainresults}
  {10pt}
  {10pt}
  {\itshape}
  {}
  {\bfseries}
  {.}
  {\newline}
  {\thmname{#1}\thmnumber{ #2}\thmnote{ --- #3}}
\theoremstyle{mainresults}
\newtheorem*{thmA}{Theorem A}
\newtheorem*{thmM}{Theorem M}
\newtheorem*{thmB}{Theorem B}
\newtheorem*{thmC}{Theorem C}
\theoremstyle{plain}
\numberwithin{equation}{section}
\hypersetup{pdftitle={Moeckel's stability conjectures for circular relative equilibria and regimes of elliptic instability in the planar four-body problem},pdfauthor={Xijun Hu and Li Wu},pdflang=en}
\author{Xijun Hu\thanks{Partially supported by the National Natural Science
Foundation of China (Grant No.~12521001) and the Taishan Scholars Climbing
Program of Shandong Province (Grant No.~TSPD20240802).}
\and Li Wu\thanks{Partially supported by the National Natural Science
Foundation of China (Grant No.~12171281).}}
\date{}

\let\standardbibliography\thebibliography
\renewcommand{\thebibliography}[1]{\standardbibliography{#1}\footnotesize\setlength{\itemsep}{0pt}\setlength{\parskip}{0pt}\linespread{0.86}\selectfont}

\title{Moeckel's stability conjectures for circular relative equilibria and regimes~of elliptic instability in the planar four-body problem}

\begin{document}
\maketitle
\begin{abstract}
We prove both of Moeckel's stability conjectures for planar Newtonian
four-body circular relative equilibria of positive masses (Problems~15 and~16
of Albouy, Cabral, and Santos). Spectral stability forces the largest mass to
exceed $R_*=(25+3\sqrt{69})/2$ times the sum of the other three, and forces
the central configuration to be strictly convex, hence a nondegenerate local
minimum of the normalized potential on reduced shape space by Tomar's convex
Hessian bound. This strict threshold equals the classical restricted
three-body Routh critical ratio (identified by Roberts for convex kites): no
spectrally stable positive-mass circular relative equilibrium attains $R_*$,
whereas linearly stable convex kites approach it via a splitting of the
double Routh frequency. Strict convexity follows from ruling out collinear
configurations together with analytic boundary reductions and interval
certification for strictly concave shapes. On the strictly convex class,
interval estimates exclude spectral stability up to $49/2$ in both orderings
and up to $R_*$ when the two largest masses are adjacent, while a weighted
chord inequality and an area--stress comparison close the sharp
opposite-ordering band $[49/2,R_*]$ analytically. Beyond the circular orbit,
strictly concave configurations are spectrally unstable at every eccentricity
$0\le e<1$ once the interior mass fraction is at least a uniform threshold
$m_0^*<1$ (proved analytically without symmetry); for strictly concave
axisymmetric kites, instability holds at all positive masses on
$[0,7/8]\cup(e_H,1)$ for a common $e_H<1$, and at every eccentricity in a
uniform neighborhood of the centered equilateral family.
\end{abstract}

\section{Introduction and main results}\label{sec:intro}

A collision-free planar Newtonian central configuration of $N$ positive masses
generates a family of elliptic relative equilibria parametrized by the Kepler
eccentricity $e\in[0,1)$, reducing at $e=0$ to uniform rigid rotation. After
removing translations and the homographic Kepler variations, the linearized
dynamics over one period is represented by a real symplectic essential return
$M_e$ on a $2(2N-4)$-dimensional phase space; the relative equilibrium is
\emph{spectrally stable} if every Floquet multiplier of $M_e$ lies on the unit
circle, and \emph{linearly stable} if in addition $M_e$ is diagonalizable over
$\C$. In the open problem list of Albouy, Cabral, and Santos \cite{ACS2012},
Problems~15 and~16 (both attributed to Moeckel) ask two fundamental questions
about any linearly stable planar $N$-body circular relative equilibrium:
whether one mass must dominate the sum of the others (with a factor of ten
suggested as a benchmark), and whether the generating central configuration
must be a nondegenerate local minimum of the scale-invariant Newtonian
potential $UI^{1/2}$ on reduced shape space, meaning that its essential shape
stiffness satisfies $R_{\mathrm{ess}}\succ0$ (equivalently, Morse index
$n_-(R_{\mathrm{ess}})=0$ and $\det R_{\mathrm{ess}}>0$). In this paper we settle both conjectures for $N=4$ under the weaker hypothesis
of spectral stability, determine the exact optimal dominant-mass threshold, and
establish regimes of elliptic spectral instability for strictly concave
configurations.

A planar four-body configuration is \emph{strictly concave} if one body lies
in the open convex hull of the other three. The geometry and finiteness of
planar four-body central configurations have been studied since MacMillan and
Bartky \cite{MacMillanBartky1932}, Sim\'o \cite{Simo78}, and Moeckel
\cite{Moe85}: Albouy \cite{Albouy1996} classified the noncollinear planar
central configurations of four equal masses, Leandro \cite{Leandro2006}
analyzed the planar restricted four-body problem, Xia \cite{Xia2004},
P\'erez-Chavela and Santoprete \cite{PCS2007}, and Albouy, Fu, and Sun
\cite{AFS2008} studied symmetry and enumeration of convex four-body
configurations, Hampton and Moeckel \cite{HamptonMoeckel2006} proved finiteness
for four bodies, and Albouy and Kaloshin \cite{AlbouyKaloshin2012} proved
finiteness for five bodies outside an explicit codimension-two exceptional mass
locus. On the stability side, Moeckel \cite{Moe94} established a dominant-mass
linear instability criterion for circular relative equilibria (applicable to a
given configuration branch once the corresponding property of the restricted
potential is verified), and Roberts \cite{RobK} analyzed the stability of
convex and concave kites. For convex kites Roberts identified the limiting mass
ratio $(25+3\sqrt{69})/2=(1-\mu_*)/\mu_*\approx 24.96$ from the classical
circular restricted three-body Routh configuration ($27\mu_*(1-\mu_*)=1$) with
a massless body at each triangular point, and presented numerical stability
diagrams supporting this value as the infimum \cite[Eq.~(40)]{RobK}, leaving
open whether a nonsymmetric quadrilateral, a different cyclic mass ordering, or
a multiple imaginary frequency could achieve a smaller ratio. Theorem~M shows
that this Routh critical ratio is the infimum of the dominant-mass ratio among
spectrally stable planar four-body circular relative equilibria: no spectrally
stable positive-mass circular relative equilibrium attains $R_*$, although
linearly stable convex kites approach it.

\begin{thmM}[Moeckel's two stability questions for four bodies]
\label{thm:moeckel-mass}
Let a planar Newtonian circular relative equilibrium of four positive masses
be spectrally stable on the essential space. Write $M=\sum_i m_i$ and
$m_{\max}=\max_i m_i$. Then
\begin{equation}\label{eq:sharp-total-ratio}
 \frac{m_{\max}}{M-m_{\max}}>R_*:=\frac{25+3\sqrt{69}}2,
 \qquad
 \frac{m_{\max}}{M}>p_*:=\frac{9+\sqrt{69}}{18}.
\end{equation}
The configuration is strictly convex and is a nondegenerate local minimum
of $UI^{1/2}$ on reduced shape space. The constant $R_*$ is the infimum over
all spectrally stable circular relative equilibria and over the linearly stable
ones. A sequence of positive-mass convex kites with four distinct pairs of
purely imaginary essential exponents approaches it.
\end{thmM}

Theorem~M combines a geometric reduction with a sharp mass analysis on the
resulting convex class. The common first step is to exclude all strictly
concave configurations (Theorem~A), which together with the exclusion of
collinear and three-collinear-plus-one configurations yields strict convexity
(Corollary~\ref{cor:convexity}) and, via Tomar's convex Hessian bound
\cite{Tomar2026}, the nondegenerate local-minimum property
(Corollary~\ref{cor:moeckel16}). On this strictly convex class, Section~\ref{sec:dominant-mass} establishes the
dominant-mass bound \eqref{eq:sharp-total-ratio} and its optimality. First,
preliminary interval exclusions (using Tomar's sharp convex Hessian comparison
\cite{TomarSharp} together with his fixed-order uniqueness and analytic
continuation \cite{Tomar2026v2} in the lower pair-ratio reductions) exclude
spectral stability for mass ratios up to $49/2$ in both orderings and up to
$R_*$ when the two largest masses are adjacent. Geometric formulas for the
circular essential polynomial in terms of triangle areas and the Newtonian
stress then yield two analytic obstructions closing the remaining
opposite-ordering band $[49/2,R_*]$, including the critical ratio $R_*$ itself
(with the detailed scalar inequalities carried out in
Appendix~\ref{app:mass-estimates}), while a local Schur-complement expansion at
the double Routh frequency produces the approaching sequence of linearly stable
positive-mass kites.

\begin{thmA}[Circular spectral instability of strictly concave configurations]\label{thm:A}
Every planar Newtonian circular relative equilibrium ($e=0$) generated by a
strictly concave four-body central configuration of positive masses is
spectrally unstable.
\end{thmA}

Because planar four-body central configurations of positive masses fall into
three geometric types once three-on-a-line configurations are excluded, Theorem~A
immediately restricts the shape of every spectrally stable circular equilibrium.

\begin{corollary}[Strict convexity of spectrally stable four-body relative equilibria]
\label{cor:convexity}
Every spectrally stable planar Newtonian four-body circular relative
equilibrium of positive masses is generated by a strictly convex central
configuration. In particular, this holds for every linearly stable planar
four-body circular relative equilibrium.
\end{corollary}

The proof of Corollary~\ref{cor:convexity}, placed at the end of this section,
rules out three-collinear-plus-one configurations from vertical balance and
eliminates collinear configurations via Perron--Frobenius.

Toward Problem~16 of \cite{ACS2012}, for a nonsingular essential Hessian
earlier odd-index criteria \cite{HS2009,BJP2014} (via the symplectic index
theory of \cite{Long2002}) show that an odd Morse index (equivalently,
$\det R_{\mathrm{ess}}<0$) implies spectral instability, leaving open strictly
concave saddle configurations with even Morse index $n_-(R_{\mathrm{ess}})=2$
as well as degenerate critical points with $\det R_{\mathrm{ess}}=0$.

For strictly convex planar four-body central configurations, version~1 of
Tomar \cite{Tomar2026} recently proved (in resolving the Sim\'o--Yoccoz
uniqueness conjecture, Problem~10 of \cite{ACS2012}) that at every
positive-mass strictly convex central configuration, the Hessian quadratic form
$Q$ of $U+(\lambda_c/2)I$ satisfies the uniform lower bound $Q\ge\frac14 K$
against its positive-definite radial part $K$ on the horizontal complement of
the similarity orbit, so every strictly convex four-body central configuration
is a nondegenerate local minimum of $UI^{1/2}$ on reduced shape space. Under our
normalization $R_{\mathrm{ess}}=I+\lambda_c^{-1}D\nabla_m U|_W$ on the
essential shape space $W$, the quadratic form $\lambda_c\langle R_{\mathrm{ess}}u,u\rangle_m$
coincides with $Q[u]$ on $W$, so $Q\ge\frac14 K$ implies
$R_{\mathrm{ess}}\succ0$. Combining Corollary~\ref{cor:convexity} with the bound $Q\ge\frac14 K$ of
version~1 of \cite{Tomar2026} therefore yields the following resolution of
Problem~16 for $N=4$.

\begin{corollary}[Potential-minimum property for spectrally stable four-body relative equilibria]
\label{cor:moeckel16}
Every spectrally stable (and in particular every linearly stable) planar
Newtonian four-body circular relative equilibrium of positive masses is
generated by a nondegenerate local minimum of the normalized potential
$UI^{1/2}$ on reduced shape space, with $n_-(R_{\mathrm{ess}})=0$ and
$\det R_{\mathrm{ess}}>0$.
\end{corollary}

Strict circular spectral instability persists for small positive eccentricity
at each fixed configuration, but pointwise perturbation gives neither a uniform
eccentricity interval across degenerating configurations nor information up to
the collision limit $e\uparrow1$. Turning to elliptic motions, Theorem~B
establishes spectral instability at every eccentricity by a purely analytic
argument without assuming reflection symmetry, whenever the interior mass is
sufficiently dominant.

\begin{thmB}[Instability at every eccentricity for a heavy interior mass]\label{thm:B}
With total mass normalized to $m_0+m_1+m_2+m_3=1$, there exists a constant
$m_0^*\in(0,1)$ such that every planar Newtonian strictly concave four-body
central configuration of positive masses with interior mass $m_0\ge m_0^*$
generates a spectrally unstable elliptic relative equilibrium for every
eccentricity $0\le e<1$.
\end{thmB}

On the reflection locus of axisymmetric kites (two equal outer wing masses and
two axial masses) and along its centered equilateral axis, we prove
instability across the full positive mass range on explicit eccentricity intervals.

\begin{thmC}[Elliptic instability on the reflection locus and centered equilateral axis]\label{thm:C}
For positive-mass strictly concave axisymmetric four-body central configurations, the following hold:
\begin{enumerate}
\item There exists $e_H\in(7/8,1)$, independent of masses and configuration
branches, such that every positive-mass strictly concave axisymmetric four-body
kite generates a spectrally unstable elliptic relative equilibrium for every
eccentricity
\[
 e\in[0,7/8]\cup(e_H,1).
\]
\item On the centered equilateral subfamily (three equal vertex masses around a
central mass $m>0$), the elliptic relative equilibrium is spectrally unstable
for every $m>0$ and every $0\le e<1$. In the kite chart of
Section~\ref{sec:kite}, the same holds throughout $|x-1/\sqrt3|<\delta$
for some $\delta>0$ independent of mass.
\end{enumerate}
\end{thmC}

\begin{figure}[htbp]
\centering
\includegraphics[width=\linewidth]{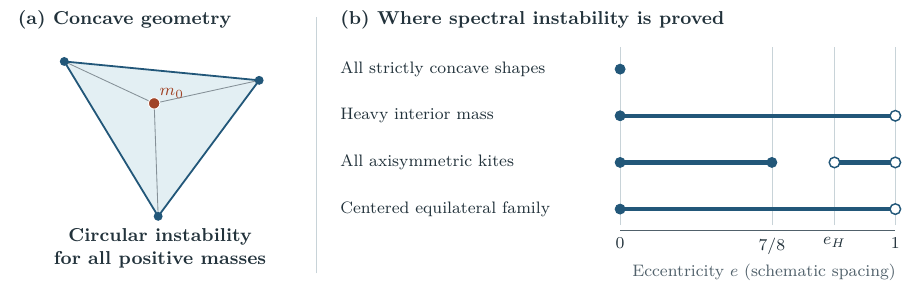}
\caption{The first row covers the circular orbit of every strictly concave planar four-body central
configuration of positive masses. The second covers all $0\le e<1$ when the
interior fraction satisfies $m_0\ge m_0^*$, with a common $m_0^*<1$.
Theorem~C covers the centered equilateral family and a uniform kite
neighborhood at every eccentricity. Section~\ref{subsec:kite-proof} gives
additional all-eccentricity rectangles in the $(x,t)$ chart. The interval
$(7/8,e_H]$ remains open for general kites.}
\label{fig:intro-concave-instability}
\end{figure}

Figure~\ref{fig:intro-concave-instability} summarizes the concave instability domains of Theorems~A--C;
the intermediate interval $(7/8,e_H]$ remains open for general axisymmetric
kites, as does all-eccentricity instability for arbitrary strictly concave
configurations without mass or symmetry restrictions.

\paragraph{Organization of the paper.}
Section~\ref{sec:concave-setup} derives the canonical normal form for the
essential stiffness together with the angular Schur complement criterion, and
Section~\ref{sec:circ-analytic} excises all noncompact and singular boundaries
of the circular problem purely analytically; Section~\ref{sec:circ-cert} then
certifies the remaining compact interior domain for Theorem~A by
outward-rounded interval arithmetic. Building on strict convexity,
Section~\ref{sec:dominant-mass} establishes the sharp dominant-mass bound and
its optimality for Theorem~M, with the analytic geometric inequalities for the
opposite mass ordering collected in Appendix~\ref{app:mass-estimates}.
Section~\ref{sec:nonsym-elliptic} gives a purely analytic proof of Theorem~B
without symmetry assumptions. For Theorem~C(1), Section~\ref{sec:kite} combines
purely analytic outer-strip and small-inner-mass bounds with finite Fourier
comparisons, reduced exterior pairings, a stiffness-cone criterion, and the
finite-eccentricity interval tests of Appendix~\ref{app:kite-cert}.
Section~\ref{sec:equilateral} proves Theorem~C(2) by uniting the analytic
first-contact curve of Proposition~\ref{prop:eq-threshold} with the large-mass
positive-tensor recursion of Appendix~\ref{app:eq-tail} and six exact Hermitian
cone certificates; Appendix~\ref{app:eq-tail} also establishes an independent
box-free complex-trace bound across the intermediate mass range
(Corollary~\ref{cor:eq-trace-bridge}). Finally, Appendix~\ref{app:kite-circ}
provides a self-contained computer-free circular proof on the reflection locus,
and the accompanying \texttt{anc/} directory archives the verification programs
and certified ledgers.

\begin{proof}[Proof of Corollary~\ref{cor:convexity}]
Consider any collision-free planar four-body central configuration of positive
masses $m_0,m_1,m_2,m_3>0$ with multiplier $\lambda_c>0$. We first verify that
three distinct bodies cannot lie on a line with the fourth strictly off it.
After translating and rotating so that $q_1,q_2,q_3$ lie on the horizontal axis
and $q_0=(x_0,y_0)$ satisfies $y_0>0$, the center of mass has ordinate
$y_{\mathrm{cm}}=m_0y_0/\sum_{j=0}^3 m_j\in(0,y_0)$. Vertical central
configuration balance at the three horizontal bodies then requires
$m_0y_0/|q_i-q_0|^3=\lambda_c y_{\mathrm{cm}}$ for $i=1,2,3$, which forces
$q_1,q_2,q_3$ to be equidistant from $q_0$. Since a circle meets a line in at
most two points, this is impossible; hence the configuration is collinear,
strictly concave, or strictly convex.

In the collinear case, rescale lengths so that $\lambda_c=1$, and relabel the
bodies along the line as $x_1<x_2<x_3<x_4$ (with masses $m_1,\dots,m_4$) and
center of mass at the origin. Define the linear operator
$(Lv)_i=\sum_{j\ne i}m_j(v_i-v_j)/|x_i-x_j|^3$, and let $\widetilde L$ denote
its mass-normalized symmetric restriction to the mass-orthogonal complement of
$\operatorname{span}\{\mathbf 1,x\}$. The essential shape stiffness
$R_{\mathrm{ess}}$ then decouples into commuting collinear and transverse
blocks, $R_{\mathrm{col}}=I+2\widetilde L$ and $R_{\mathrm{trans}}=I-\widetilde L$.
On the three-dimensional space of successive differences $\Delta_k=v_{k+1}-v_k$
($k=1,2,3$), the induced matrix $T$ of $L$ has strictly negative off-diagonal
entries: for a step vector $v^{(r)}$ equal to $0$ on $i\le r$ and $1$ on
$i>r$, strict monotonicity of inverse cubes makes $(Lv^{(r)})_i$ strictly
decreasing on $i\le r$ and on $i>r$, so $(Lv^{(r)})_{k+1}-(Lv^{(r)})_k<0$ for
every $k\ne r$. Because the positive gap vector $\Delta x$ satisfies
$T\Delta x=\Delta x$, applying Perron--Frobenius to $cI-T$ for large $c>0$
shows that $1$ is the simple smallest eigenvalue of $T$; hence both eigenvalues
$\mu_1,\mu_2$ of $\widetilde L$ satisfy $\mu_j>1$ (compare \cite{Pac87,Moe90}).
Since $R_{\mathrm{col}}$ and $R_{\mathrm{trans}}$ share the eigenbasis of
$\widetilde L$, the circular essential equation splits into two independent
four-dimensional blocks with stiffness pairs $(a_j,b_j)=(1+2\mu_j,1-\mu_j)$
satisfying $a_j>3>0>b_j$. In $x=s^2$, each block has characteristic polynomial
$(x-a_j)(x-b_j)+4x=x^2+(4-a_j-b_j)x+a_jb_j$, whose negative constant term
$a_jb_j<0$ forces a positive real root $x>0$ and thus a real hyperbolic
multiplier pair (compare also \cite{Rob99}).

Since strictly concave configurations are already excluded by Theorem~A, only
strictly convex central configurations can generate spectrally stable circular
relative equilibria; the final claim follows because linear stability implies
spectral stability.
\end{proof}

\section{Strictly concave configurations, normal form, and index bounds}
\label{sec:concave-setup}

\subsection{Normalized concave coordinates and mass formulas}
\label{subsec:concave-coords}

Let $q_0,q_1,q_2,q_3\in\R^2$ be a planar strictly concave central configuration
of positive masses $m_0,m_1,m_2,m_3>0$, with $q_0$ strictly inside the triangle
$\triangle q_1q_2q_3$. Normalize the total mass to $m_0+m_1+m_2+m_3=1$, place
the interior body at the origin $q_0=0$, and scale lengths so that the central
configuration multiplier equals $\lambda_c=1$. Writing
$r_{ij}=|q_i-q_j|$ and $R_{ij}=r_{ij}^{-3}$, the central configuration equations
with center of mass $q_{\mathrm{cm}}=\sum_{j=0}^3 m_j q_j$ read
\begin{equation}\label{eq:cc-basic}
 \sum_{j\ne i}m_j(R_{ij}-1)(q_j-q_i)=0,\qquad i=0,1,2,3.
\end{equation}
Denote the inner radii by $d_i=|q_i|$ ($i=1,2,3$) and the outer triangle sides
by $D_{ij}=|q_i-q_j|$ ($1\le i<j\le3$). Let $\beta_1,\beta_2,\beta_3>0$ be the
barycentric coordinates of $q_0=0$ in $\triangle q_1q_2q_3$, uniquely determined
by $\sum_{i=1}^3\beta_i=1$ and $\sum_{i=1}^3\beta_i q_i=0$.

Because the vectors $q_1,q_2,q_3$ span $\R^2$ with one-dimensional linear
relation $\sum_{i=1}^3\beta_i q_i=0$, equation \eqref{eq:cc-basic} at $i=0$
forces $m_i(d_i^{-3}-1)$ to be a common multiple of $\beta_i$ for
$i=1,2,3$. For each outer vertex $i$, rewriting $-q_i=\sum_{k\ne i,0}\beta_k(q_k-q_i)$
in \eqref{eq:cc-basic} and using linear independence of the two edges incident
to $q_i$ shows that each $R_{ik}-1$ ($k\ne i,0$) has the opposite sign to
$d_i^{-3}-1$ (and vanishes if $d_i=1$); because all $d_l^{-3}-1$ share the
same sign, every outer factor $R_{jk}-1$ ($1\le j<k\le3$) has that opposite
sign as well. Since the three consecutive angles at $q_0$ sum to
$2\pi$, at least one angle is at least $2\pi/3$, so the largest outer side
satisfies $D_{\max}^2\ge3(\min_i d_i)^2$; hence $d_i\ge1$ for all $i$ would
force $D_{\max}\ge\sqrt3>1$, contradicting $R_{jk}\ge1$. Thus the common
multiple is strictly positive, so $0<d_i<1<D_{jk}<2$ for all $i,j,k$.
Labeling the outer bodies in nondecreasing order $0<d_1\le d_2\le d_3<1$, we
introduce the inner inverse-cube excesses $u_i=d_i^{-3}-1>0$ and the shape
coordinates $(\rho,a,b,z)$ defined by
\begin{equation}\label{eq:concave-params}
 (u_1,u_2,u_3)=\rho(1,a,ab),\qquad
 z=1-D_{12}^{-3}\in(0,7/8),\qquad
 \rho>0,\quad 0<a,b\le1.
\end{equation}
Equating the edge components of \eqref{eq:cc-basic} at the outer vertices gives
$m_2(1-R_{12})=m_0\beta_2 u_1$, $m_1(1-R_{12})=m_0\beta_1 u_2$,
$m_3(1-R_{13})=m_0\beta_3 u_1$, and $m_3(1-R_{23})=m_0\beta_3 u_2$, which
simultaneously determine the remaining outer inverse cubes (giving the side
ordering $1<D_{23}\le D_{13}\le D_{12}<2$) and all four masses:
\begin{equation}\label{eq:concave-R-and-m}
 \begin{aligned}
  (R_{12},R_{13},R_{23})&=(1-z,\,1-bz,\,1-abz),\\
  h=(h_1,h_2,h_3)&=(a\beta_1,\,\beta_2,\,\beta_3/b),\qquad
  S_\beta=\sum_{i=1}^3 h_i,\qquad N=z+\rho S_\beta,\\
  \delta_0&=\frac{\rho}{N},\qquad
  m_0=\frac{z}{N},\qquad m_i=\delta_0 h_i\quad(i=1,2,3),
 \end{aligned}
\end{equation}
where the upper bound $z<7/8$ follows from $D_{12}<d_1+d_2<2$. Note that
$M_o=m_1+m_2+m_3=1-m_0=\delta_0 S_\beta$ and $m_i u_i=\delta_0 a\rho\beta_i$,
which implies the harmonic-mean relation
\begin{equation}\label{eq:harmonic-u}
 \frac{\sum_{i=1}^3 m_i u_i}{M_o}
 =\left(\sum_{i=1}^3\frac{\beta_i}{u_i}\right)^{-1}
 =\frac{a\rho}{S_\beta}.
\end{equation}

In unweighted Cartesian coordinates on $(\R^2)^4$, set
$E(x)=|x|^{-3}(3nn^T-I)$ for $n=x/|x|$ and $E_{ij}=E(q_i-q_j)$, and define the
full rotating stiffness operator $K$ by
\begin{equation}\label{eq:K-def}
 (KX)_i=X_i+\sum_{j\ne i}m_j E_{ij}(X_i-X_j),\qquad i=0,1,2,3.
\end{equation}
On the essential shape space
$W=\{X\in(\R^2)^4:\sum_{i=0}^3 m_i X_i=0,\ \langle X,p\rangle_m=\langle X,J_0p\rangle_m=0\}$
(where $p=q-q_{\mathrm{cm}}$ and $J_0$ acts by quarter-turn rotation on each
$\R^2$ factor), the restriction $R_{\mathrm{ess}}=K|_W$ is self-adjoint for the
mass inner product $\langle X,Y\rangle_m=\sum_{i=0}^3 m_i X_i\cdot Y_i$. Along
an elliptic relative equilibrium of eccentricity $e\in[0,1)$, the essential
linearized equation in rotating--pulsating coordinates reads
\begin{equation}\label{eq:ess-var}
 y''+2Jy'=\frac{R_{\mathrm{ess}}}{q_e(t)}\,y,\qquad
 q_e(t)=1+e\cos t\quad(\text{or }1-e\cos t\text{ after shifting }t\text{ by }\pi),
\end{equation}
where $J=J_0|_W$ (compare \cite[\S2.1]{HuOu2016} and
\cite[Corollary~3.4]{HWmultiplicity}).

Define the scalar Laplacian $L$ on $\R^4$ by
$(Lv)_i=\sum_{j\ne i}m_j R_{ij}(v_i-v_j)$. By \eqref{eq:cc-basic}, $L$ is
mass-self-adjoint, annihilates $\mathbf 1=(1,1,1,1)^T$, and acts as the
identity on the two-dimensional real span of the coordinate vectors of $p$. Its
fourth eigenvalue therefore has the form $1+g$ with
\begin{equation}\label{eq:g-identities}
 g=\tr L-3
  =\sum_{i=0}^3 m_i\sum_{j\ne i}(R_{ij}-1)
  =m_0\sum_{i=1}^3\beta_i u_i+M_o\left(\sum_{i=1}^3\frac{\beta_i}{u_i}\right)^{-1}
  =\delta_0\bigl(a\rho+z(\beta_1+a\beta_2+ab\beta_3)\bigr),
\end{equation}
where the last two equalities follow by substituting \eqref{eq:concave-R-and-m}
and \eqref{eq:harmonic-u}. Since $u_3\le u_2\le u_1$ and $\beta_i>0$ sum to
one, \eqref{eq:g-identities} implies immediately that $ab\rho\le g\le\rho$,
with strict inequalities unless $a=b=1$. Because each pair matrix $E_{ij}$ has
trace $R_{ij}$, we also have $\tr K=8+\tr L=11+g$.

\subsection{The canonical \texorpdfstring{$\C^2=\mathcal D\oplus\mathcal L$}{C2 = D + L} normal form and circular quartic}
\label{subsec:normal-form}

Identifying $\R^2$ with $\C$ so that $J_0$ becomes multiplication by $\mathrm i$,
we equip $\C^4$ with the Hermitian mass inner product
$\langle u,v\rangle_M=\sum_{j=0}^3 m_j\bar u_j v_j$. As complex lines,
translations and homographic motions are $\C\mathbf 1$ and $\C p$. The
essential space $W$ is their Hermitian orthogonal complement of complex
dimension two, spanned by the Dziobek line $\mathcal D=\C e_1$ and the
complementary line $\mathcal L=\C e_2$, where $e_1$ is the unit normalization
of the real vector $(-1/m_0,\beta_1/m_1,\beta_2/m_2,\beta_3/m_3)^T$ (which
spans the $(1+g)$-eigenspace of $L$) and
\[
 e_2=\frac{\bar p-(\langle p,\bar p\rangle_M/\|p\|_M^2)p}
          {\|\bar p-(\langle p,\bar p\rangle_M/\|p\|_M^2)p\|_M},
\]
whose denominator is nonzero by noncollinearity.

\begin{proposition}[Canonical normal form and circular stability inequalities]
\label{prop:normal-form}
In the orthonormal complex basis $(e_1,e_2)$ of $W=\mathcal D\oplus\mathcal L$,
the essential stiffness operator has the real-linear form
$R_{\mathrm{ess}}(z)=Hz+S\bar z$, where the $J$-commuting part is strictly
diagonal and the antilinear part is complex symmetric ($S=S^T$):
\begin{equation}\label{eq:HS-form}
 H=\diag(h_1,h_2)=\diag\!\left(\frac{3+g}{2},\,\frac32\right),\qquad
 S_{kl}=\frac32\sum_{0\le i<j\le3}m_im_j R_{ij}n_{ij}^2\,
        \overline{\Delta_{ij}e_k}\,\overline{\Delta_{ij}e_l},
\end{equation}
with $n_{ij}=(q_i-q_j)/r_{ij}\in\C$ and $\Delta_{ij}v=v_i-v_j$. At $e=0$,
setting $x=s^2$, the characteristic polynomial of the eight-dimensional
essential generator $\bigl(\begin{smallmatrix}0&I\\R_{\mathrm{ess}}&-2J\end{smallmatrix}\bigr)$
is the monic quartic $P_{\mathrm{ess}}(x)=x^4+c_1x^3+c_2x^2+c_3x+c_4$ given by
\begin{equation}\label{eq:quartic-HS}
 P_{\mathrm{ess}}(x)=P_1P_2-v_{11}P_2-v_{22}P_1
                     -2v_{12}\bigl[(x-h_1)(x-h_2)+4x\bigr]+|\det S|^2,
\end{equation}
where $P_j=(x-h_j)^2+4x$ and $v_{kl}=|S_{kl}|^2$. In particular,
$c_1=2-g$, $c_4=\det R_{\mathrm{ess}}$, and with $F=\tr K^2$,
\begin{equation}\label{eq:c2-F}
 c_2=\frac{(2-g)^2-(F-11)}{2}+4(6+g)-16
    =\frac{31+4g+g^2-F}{2}.
\end{equation}
If the circular relative equilibrium is spectrally stable, then all four roots
of $P_{\mathrm{ess}}$ are real and nonpositive; consequently $c_j\ge0$ for
$j=1,2,3,4$ (so $0<g\le2$),
\begin{equation}\label{eq:newton-ineq}
 3c_1^2\ge8c_2,\qquad 4c_2^2\ge9c_1c_3,\qquad 3c_3^2\ge8c_2c_4,
\end{equation}
and the trace invariant $F=\tr K^2$ satisfies
\begin{equation}\label{eq:F-window}
 \frac{112+28g+g^2}{4}\le F\le 31+4g+g^2\le 43.
\end{equation}
\end{proposition}

\begin{proof}
In complex coordinates, the pair Hessian $E_{ij}$ acts on a vector $v\in\C$ by
$v\mapsto R_{ij}(\frac12 v+\frac32 n_{ij}^2\bar v)$. Hence the $\C$-linear part
of $K$ on $\C^4$ is $I+\frac12 L$. Since $Le_1=(1+g)e_1$ and
$Le_2=e_2$ (as $\bar p$ lies in the complexification of the real span of
$\Re p,\Im p$, where $L$ acts as the identity), the restriction to $W$ is
strictly diagonal with
$h_1=(3+g)/2$ and $h_2=3/2$, while testing the antilinear part against
$e_k,e_l$ in $\langle\cdot,\cdot\rangle_M$ gives $S_{kl}$ in \eqref{eq:HS-form}.
Complexifying $s^2z+2\mathrm i sz-Hz-S\bar z=0$ produces the $4\times4$ block
pencil with diagonal blocks $(x+2\mathrm is)I-H$ and $(x-2\mathrm is)I-H$ and
off-diagonal blocks $-S,-\bar S$; expanding its determinant directly yields
\eqref{eq:quartic-HS}, with $c_1=(4-2h_1)+(4-2h_2)=2-g$ and
$c_4=P_{\mathrm{ess}}(0)=\det R_{\mathrm{ess}}$.

For \eqref{eq:c2-F}, the translation plane has stiffness $I_2$ (eigenvalues
$1,1$) and the homographic plane satisfies $Kp=3p$, $K(ip)=0$, so
$\tr(R_{\mathrm{ess}}^2)=\tr K^2-(1^2+1^2+3^2+0^2)=F-11$. On the other hand,
expanding \eqref{eq:quartic-HS} gives
$c_2=(4-2h_1)(4-2h_2)+h_1^2+h_2^2-\tr(S^*\!S)$ while
$\tr(R_{\mathrm{ess}}^2)=2(h_1^2+h_2^2)+2\tr(S^*\!S)$, and eliminating
$\tr(S^*\!S)$ produces \eqref{eq:c2-F}.

Circular spectral stability requires every root $s$ of $P_{\mathrm{ess}}(s^2)=0$
to be purely imaginary, so the four roots $-\lambda_1,\dots,-\lambda_4$ of
$P_{\mathrm{ess}}(x)$ satisfy $\lambda_j\ge0$, forcing $c_j\ge0$. Newton's inequalities for the normalized elementary symmetric functions
$c_j/\binom4j$ give all three bounds in \eqref{eq:newton-ineq}, including
zero roots by continuity. Substitution of \eqref{eq:c2-F} into
$0\le c_2\le3(2-g)^2/8$ gives \eqref{eq:F-window}.
\end{proof}

\begin{corollary}[Algebraic localization of the even-index and positive-definite regimes]
\label{cor:pockets}
In the canonical normal form \eqref{eq:HS-form}, set $r=h_1/h_2=1+g/3$,
$T=H^{-1/2}SH^{-1/2}$, and
\[
 A=h_1^2-v_{11}-r v_{12},\qquad B=h_2^2-v_{22}-v_{12}/r,
\]
so that the diagonal entries of $I_2-TT^*$ are $A/h_1^2,B/h_2^2$ and
$\det(I_2-TT^*)=c_4/(h_1^2h_2^2)$. Then, without any symmetry or phase
assumption on $S$,
\begin{equation}\label{eq:pocket-identities}
 4c_2-c_3=4(1-g)+3A+(3+g)B,\qquad
 c_3=A+(1-g)B+\frac{4g^2}{3(3+g)}\,v_{12}.
\end{equation}
Under circular spectral stability:
\begin{enumerate}
\item if $n_-(R_{\mathrm{ess}})=2$ and $c_4>0$ (equivalently $A<0$, $B<0$,
$c_4>0$), then necessarily
\begin{gather*}
 0<g<1,\qquad c_2<\frac{12(1-g)}{10+g},\qquad
 c_4<\frac{4(1-g)^2}{(10+g)^2},\\
 0<-A-(1-g)B\le\frac{4g^2}{3(3+g)}\,v_{12};
\end{gather*}
\item if $R_{\mathrm{ess}}\succeq0$ (equivalently $A\ge0$, $B\ge0$, $c_4\ge0$),
then $\tr(S^*\!S)\ge 4+2g-g^2/8$ and the largest Takagi singular value
$\sigma_1(T)$ satisfies $\sigma_1(T)^2\ge 1-(2-g)^2/(16h_1h_2)$.
\end{enumerate}
\end{corollary}

\begin{proof}
Expanding \eqref{eq:quartic-HS} yields
$c_2=(h_1^2-v_{11})+(h_2^2-v_{22})-2v_{12}+1-g$ and
$c_3=(h_1^2-v_{11})+(1-g)(h_2^2-v_{22})-(2-g)v_{12}$, from which direct
substitution using $3r=3+g$ gives both identities in
\eqref{eq:pocket-identities}. By Takagi factorization of the complex-symmetric
matrix $T$, the eigenvalues of $H^{-1/2}R_{\mathrm{ess}}H^{-1/2}$ are
$1\pm\sigma_1(T)$ and $1\pm\sigma_2(T)$, giving the stated characterizations of
the two inertia regimes via Sylvester's criterion on $I_2-TT^*$. For four
nonnegative roots $\lambda_j$ of $P_{\mathrm{ess}}(-x)$, elementary symmetric
functions satisfy $c_1c_2\ge 3c_3$ and $c_2\ge 6\sqrt{c_4}$, whence
$4c_2-c_3\ge\frac{10+g}{3}c_2\ge0$. Together with \eqref{eq:pocket-identities}
and $c_3\ge0$, this yields~(1) when $A,B<0$. For~(2), substituting
$c_2\le\frac38(2-g)^2$ into $c_2=h_1^2+h_2^2+1-g-\tr(S^*\!S)$ gives
$\tr(S^*\!S)\ge 4+2g-g^2/8$, while
$(1-\sigma_1(T)^2)^2\le\det(I_2-TT^*)=c_4/(h_1^2h_2^2)\le(2-g)^4/(256h_1^2h_2^2)$
(by AM--GM on the four roots) yields the lower bound on $\sigma_1(T)^2$.
\end{proof}

\subsection{Relative polar Hessian and the angular Schur complement}
\label{subsec:schur}

To control the Morse index $n_-(R_{\mathrm{ess}})$ and the sign of
$c_4=\det R_{\mathrm{ess}}$ uniformly across the concave domain, work in the
relative positions $q_i-q_0=q_i$ ($i=1,2,3$), eliminating translations. At unit
total mass, the augmented potential is
$V_{\mathrm{aug}}=\sum_{0\le i<j\le3}m_im_j\phi(r_{ij})$ with
$\phi(r)=r^{-1}+\frac12 r^2$. Let $\theta_{ij}\in(0,\pi)$ be the angle at $q_0$
between the rays $q_i$ and $q_j$, so the three consecutive angles sum to
$2\pi$, and set for outer pairs $1\le i<j\le3$
\begin{equation}\label{eq:kij-def}
 v_{ij}^o=1-D_{ij}^{-3},\qquad
 k_{ij}=d_id_j v_{ij}^o\cos\theta_{ij}
        +\frac{3(d_id_j)^2\sin^2\theta_{ij}}{D_{ij}^5}.
\end{equation}
Expressing each outer displacement in the local radial--tangential orthonormal
frame $(e_i,Je_i)$ ($e_i=q_i/d_i$) and scaling by $\sqrt{m_i}$ writes the
Hessian of $V_{\mathrm{aug}}$ in the block form
\[
 C=\begin{pmatrix}A&X\\X^T&B_0\end{pmatrix},
\]
where the tangential block $B_0$ acts on $y_i=\sqrt{m_i}d_i\tau_i$ ($i=1,2,3$)
by
\begin{equation}\label{eq:B0-form}
 y^T B_0 y=\sum_{1\le i<j\le3}m_im_j k_{ij}(\tau_i-\tau_j)^2.
\end{equation}
Indeed, differentiating $\phi(D_{ij})$ twice with respect to the polar angles
$\tau_i$ reproduces \eqref{eq:B0-form} because the first derivatives of
$V_{\mathrm{aug}}$ vanish at a central configuration.

\begin{proposition}[Angular Schur complement and all-eccentricity odd-index criterion]
\label{prop:schur}
At every positive-mass strictly concave planar four-body central configuration,
the radial block $A$, off-diagonal block $X$, and angular Schur complement
$B_s=B_0-X^TA^{-1}X$ satisfy
\begin{equation}\label{eq:schur-bounds}
 A\succeq 3m_0 I_3,\qquad \|X\|_2\le 3M_o/2,\qquad
 B_0-3(1-\sqrt{m_0})^2I_3\preceq B_s\preceq B_0.
\end{equation}
Both $B_0$ and $B_s$ annihilate the simultaneous rotation vector
$(\sqrt{m_1}d_1,\sqrt{m_2}d_2,\sqrt{m_3}d_3)^T$; letting $b_-\le b_+$ denote
the two remaining eigenvalues of $B_0$ on its orthogonal complement, the
essential Morse index satisfies $n_-(R_{\mathrm{ess}})\in\{0,1,2\}$ and the
sign of $c_4=\det R_{\mathrm{ess}}$ equals the sign of the product of the two
non-rotational eigenvalues of $B_s$. In particular, whenever
\begin{equation}\label{eq:odd-index-test}
 b_-<0\qquad\text{and}\qquad b_+>3(1-\sqrt{m_0})^2,
\end{equation}
we have $n_-(R_{\mathrm{ess}})=1$ and $\det R_{\mathrm{ess}}<0$, so the
elliptic relative equilibrium admits a positive real Floquet multiplier greater
than one for every eccentricity $0\le e<1$.
\end{proposition}

\begin{proof}
Let $T$ be the outer-pair Hessian in the scaled radial and tangential frame,
with radial block $D$ and mixed block $X$. Each outer pair has Hessian
$(1-D_{ij}^{-3})I_2+3D_{ij}^{-3}n_{ij}n_{ij}^T$ of spectrum in $(0,3)$.
Since $\sum_{i<j}m_im_j|u_i-u_j|^2\le M_o\sum_i m_i|u_i|^2$ on the
outer bodies, $0\preceq T\preceq LI$ for $L=3M_o$. The radial block of
$T^2\preceq LT$ gives $XX^T\preceq D(LI-D)\preceq L^2I/4$.
The inner pairs have zero mixed block and radial entries
$m_0(1+2d_i^{-3})>a=3m_0$, so $A\succeq aI+D$.
Consequently
\[
 \|X^TA^{-1}X\|_2\le\|(aI+D)^{-1/2}X\|_2^2
 \le\max_{0\le t\le L}\frac{t(L-t)}{a+t}
 =(\sqrt{a+L}-\sqrt a)^2=3(1-\sqrt{m_0})^2 .
\]
The scalar maximum occurs at $t=\sqrt{a(a+L)}-a$.
This proves \eqref{eq:schur-bounds} since $X^TA^{-1}X\succeq0$.

Rotation gives a tangential null vector of $C$, hence of both $B_0$ and $B_s$.
Sylvester's law of inertia splits $C$ into $A\succ0$ and $B_s$.
Removing rotation and the positive dilation direction ($Kp=3p$) leaves the
two non-rotational eigenvalues of $B_s$ to determine the negative and zero
counts of $R_{\mathrm{ess}}$. Under \eqref{eq:odd-index-test} their signs
are opposite by \eqref{eq:schur-bounds}. The positive real multiplier then
follows from the periodic parity law \cite[Theorem~A]{HWmultiplicity}.
\end{proof}

\section{Analytic reductions for the circular problem}
\label{sec:circ-analytic}

\begin{figure}[htbp]
\centering
\includegraphics[width=\linewidth]{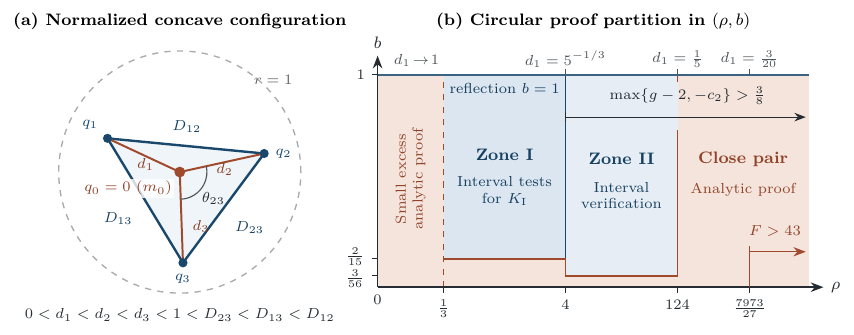}
\caption{(a)~Normalized strictly concave planar four-body configuration
computed from the exact reduction at $\rho=2.5$, $a=0.70$, $b=0.78$, with
interior mass $m_0$ at $q_0=0$, outer radii $0<d_1<d_2<d_3<1$, and outer
chords $D_{12}>D_{13}>D_{23}>1$. (b)~Circular proof in the $(\rho,b)$ plane.
Proposition~\ref{prop:small-rho} covers $0<\rho\le1/3$ analytically.
Interval verification covers $[1/3,4]$ and proves $\max\{g-2,-c_2\}>3/8$
on $[4,124]$. Proposition~\ref{prop:binary-cutoff} extends this bound to
all $\rho\ge124$ and gives $F>43$ for $\rho\ge7973/27$. The chord and $b$ bounds follow from
Proposition~\ref{prop:collars}.}
\label{fig:concave-geom}
\end{figure}

Before introducing any finite-domain certificate for Theorem~A, we excise all
noncompact limits, small-excess boundaries, degenerate geometric corners, and
zero-denominator singularities of the circular problem purely analytically;
Figure~\ref{fig:concave-geom} summarizes the normalized configuration geometry
and the resulting domain decomposition.

\subsection{Close-pair threshold}
\label{subsec:binary-cutoff}

\begin{proposition}[Close-pair threshold]\label{prop:binary-cutoff}
For every positive-mass planar strictly concave four-body central configuration,
\[
 d_1\le1/5\quad\Longrightarrow\quad\max\{g-2,-c_2\}>3/8,
 \qquad
 d_1\le3/20\quad\Longrightarrow\quad F=\tr K^2>43 .
\]
The respective thresholds are \(\rho\ge124\) and
\(\rho\ge\rho_*:=7973/27\). Circular spectral instability also holds
whenever \(ab\rho\ge2\).
\end{proposition}

\begin{proof}
Consider the complex-antilinear part \(S_f\) of the full stiffness \(K\) in a
mass-orthonormal complex basis. Its translation block vanishes, while its
homographic block has coefficient \(3/2\) because \(Kp=3p\) and \(K(ip)=0\);
hence \(\|S_f\|_{\rm F}^2=\|S_{\rm ess}\|_{\rm F}^2+9/4\), where
\(S_{\rm ess}\) is the matrix in \eqref{eq:HS-form}, and equations
\eqref{eq:quartic-HS} and \eqref{eq:c2-F} give
\begin{equation}\label{eq:binary-frob}
 c_2=\frac{31}{4}+\frac g2+\frac{g^2}{4}-\|S_f\|_{\rm F}^2,\qquad
 F=\frac{31}{2}+3g+\frac{g^2}{2}+2\|S_f\|_{\rm F}^2 .
\end{equation}

Assume \(d=d_1\le1/5\), and put \(u=q_1/d\), \(S=m_0+m_1\), \(M=1-S\),
\(\mu=S/d^3\), \(h_j(t)=tdu-q_j\), and \(x_j=d_j\) for \(j=2,3\).
Since \(D_{1j}>1\) forces \(x_j>1-d\ge4/5\), we obtain
\(a<((5/4)^3-1)/124<1/125\) and \(z<1-(5/6)^3\), whence \(R_{23}>0.996\) and
\(D_{23}^2<1.003\). Subtracting the central configuration equations of the
close pair yields
\begin{equation}\label{eq:binary-int}
 Tu=(\mu-1)u,\qquad
 T=\sum_{j=2,3}m_j\int_0^1 E(h_j(t))\,\dd t .
\end{equation}
Because \(x_2^2+x_3^2>D_{23}^2\), the rays \(-q_2\) and \(-q_3\) span an acute
cone containing \(u\) in its interior by barycentricity, so each \(h_j(t)\)
remains in this cone with \(|h_j(t)|\ge x_j\). Adding a suitable scalar matrix
to \(T\) produces a positive sum of projectors onto the rays \(h_j(t)\) that
preserves the cone, whence its interior eigenvector \(u\) corresponds to the
larger eigenvalue of \(T\); write \(G\) for the eigenvalue gap of \(T\).

For \(v=-(q_2+q_3)/|q_2+q_3|\), the two initial projections perpendicular to
\(v\) are opposite and differ by at most \(D_{23}\), while along each segment
the angle with \(v\) decreases until any crossing and thereafter remains
bounded by the total turn of \(h_j\), whose sine is at most
\(d/x_j<D_{23}/(2x_j)\); consequently \(\sin\angle(v,h_j)\le D_{23}/(2x_j)\).
Testing \(2T-(\tr T)I\) on \(v\) and applying Jensen's inequality to
\((x_j+td)^{-3}\) gives, with \(k=1003/800\),
\begin{equation}\label{eq:binary-gap}
 \tfrac12\tr T+\tfrac56 G\ \ge\
 \sum_{j=2,3}m_j\,\frac{3-k/x_j^2}{(x_j+d/2)^3},
\end{equation}
because the combined integrand is bounded below by
\(|h_j|^{-3}(3-5\sin^2\angle(v,h_j))\).

Set \(s=u\cdot h_j/|h_j|\) and \(Q_j=|h_j|^{-3}(2s^2-1)\), so that
\(Q_j'=ds(7-10s^2)/|h_j|^4\) with \(-3\le s(7-10s^2)\le23/10\) for
\(0\le s\le1\). Integrating by parts and using \(|h_j(t)|\ge1-d+td\) bounds the
differences \(\int_0^1 Q_j(t)\,\dd t-Q_j(i)\) at \(i=0,1\), respectively, by
\[
 \frac{23d(3-d)}{60(1-d)^3},\qquad \frac{d(3-2d)}{2(1-d)^2},
\]
both of which lie below \(0.42\), whereas \(|h_j|\ge x_j\) also gives the bound
\(3d/(2x_j^4)\le0.3/x_j^4\) for either difference. Writing
\(E_*(x)=\min(0.42,0.3/x^4)\), we claim that
\[
 (3-k/x^2)/(x+0.1)^3-E_*(x)>1 \qquad(4/5\le x\le1).
\]
Indeed, \(3-k/x^2-1.42(x+0.1)^3\) is concave and positive at both endpoints of
\([4/5,23/25]\), and the same holds on \([23/25,1]\) for
\(3-k/x^2-(1+0.3/x^4)(x+0.1)^3\) because \(x^{-4}(x+0.1)^3\) is a positive sum
of negative powers of \(x\).

Take the real unit binary Jacobi vector
\(\xi=(\sqrt{m_1/(m_0S)},-\sqrt{m_0/(m_1S)},0,0)\) and set \(Z=(2/3)S_f\).
Rotating the diagonal entry of \(Z\) in direction \(\xi\) by minus twice the
angle of \(01\) and taking the real part gives
\[
 X=\mu+\sum_{j=2,3}m_j[m_1Q_j(0)+m_0Q_j(1)]/S>1+M,
\]
since \(\mu=1+(\tr T+G)/2\) and \(\sum_{j=2,3}m_j\int_0^1Q_j=G/3\), so the
inequality follows from \eqref{eq:binary-gap} and the endpoint bounds above.
Because the homographic block supplies \(Z\) with a singular value equal to one
while \(\|Z\|_{\mathrm{op}}\ge X>1\), summing the squares of these two
distinct singular values gives \(\|S_f\|_{\mathrm F}^2\ge(9/4)(1+X^2)\).

If \(g\le19/8\), the scalar Rayleigh quotient satisfies
\[
 \mu+\frac{M}{(1+d)^3}\le\langle\xi,L\xi\rangle_m
 =\mu+\sum_{j=2,3}m_j(m_1 R_{0j}+m_0 R_{1j})/S\le1+g ,
\]
which forces \(S\le27/1000\) and \(X>1.973\); hence
\[
 \|S_f\|_{\mathrm F}^2>\tfrac94(1+1.973^2)>
 \tfrac{2745}{256}=\tfrac{31}{4}+\tfrac{19}{16}+\tfrac14(19/8)^2+\tfrac38 ,
\]
so \eqref{eq:binary-frob} yields \(c_2<-3/8\).

For \(d\le3/20\), \eqref{eq:binary-int} gives the unconditional bound
\(S\le d^3(1+2/(1-d)^3)<0.015\), whence \(X>1.98\), and testing \(T\) on \(v\)
as above yields
\[
 \mu-1\ge\sum_{j=2,3}m_j\frac{2-(3\cdot1.003)/(4x_j^2)}
                                      {(x_j+0.075)^3}>M,
\]
because \(2-(3\cdot1.003)/(4x^2)-(x+0.075)^3\) is concave and positive at
\(0.85\) and \(1\). The preceding scalar Rayleigh quotient therefore gives
\(g\ge\mu-1+M/(1+d)^3>1.6\), and \eqref{eq:binary-frob} implies
\[
 F>15.5+3(1.6)+(1.6)^2/2+(9/2)(1+1.98^2)>43 .
\]

Finally, \(ab\rho\ge2\) implies \(g>2\) by \eqref{eq:g-identities} except at
the centered equilateral point \(a=b=1,\rho=2\), where
\(m_0=(1-3^{-1/2})/(3-3^{-1/2})\). Choosing \(e_2=\bar p/\|p\|_M\) in
\eqref{eq:HS-form} and summing the cube roots of unity yields
\(S_{11}=S_{22}=0\) and \(|S_{12}|=(9/2)\sqrt{m_0}\), so \(c_1=0\) and
\(c_2=(15-81m_0)/2>0\) (since \(36\sqrt3<66\)), violating \(3c_1^2\ge8c_2\).
\end{proof}

\subsection{Uniform small-excess regime}
\label{subsec:small-rho}

\begin{proposition}[Uniform negative angular direction and small-excess regime]
\label{prop:small-rho}
Let $0<a,b\le1$ and let the central configuration be strictly concave with positive masses.
\begin{enumerate}
\item If $0<\rho\le10^{-3}$, then $z>0.8$, $b>0.64$, $M_o<2\rho$, $\rho<3M_o$, and
\begin{equation}\label{eq:B0-neg}
 \lambda_{\min}(B_0)<-M_o/200 .
\end{equation}
\item If $0<\rho\le1/3$, then $c_4<0$ or $c_3<0$, so the circular relative equilibrium is spectrally unstable.
\end{enumerate}
\end{proposition}

\begin{proof}
Set $d=(1+\rho)^{-1/3}>19/21$ for $\rho\le1/3$, and order the three angular
gaps at $q_0$ as $A\ge B\ge C$, so that $A\ge2\pi/3$, $B>\pi/2$, and
$A+2B\ge2\pi$. When $\rho\le10^{-3}$ we have $d>0.999$, whence the chords
across $A$ and $B$ are at least $0.999\sqrt3$ and $0.999\sqrt2$, giving
$z>0.8$ and $bz>0.64$; since $\beta_1d\le1-\beta_1$ implies
$0.49<1-\beta_1\le S_\beta\le1/b$, the mass ratio $M_o/m_0=\rho S_\beta/z$
yields the two mass inequalities in~(1).

For an angular gap $\theta$ between rays $i$ and $j$, set
$v_\theta=1-D_{ij}^{-3}$, $s_\theta=v_\theta\sin\theta$,
$f_\theta=d_i d_j s_\theta$, and
$H_\theta=3d_i d_j\sin\theta/[D_{ij}^2(D_{ij}^3-1)]$, so that the barycentric
area and mass formulas express the opposite outer mass as
$M_o f_\theta/\sum f$. Suppose $A$ lies between rays $i,j$ and $B$ between
rays $i,k$, and project the unit $i$th tangential vector orthogonally off the
null rotation $(\sqrt{m_l}d_l)_l$ of $B_0$. By \eqref{eq:B0-form}, its energy
is $(B_0)_{ii}=M_o f_A f_B(\cot A+H_A+\cot B+H_B)/(d_i^2\sum f)$ and its
squared norm is $(m_jd_j^2+m_kd_k^2)/\sum_l m_ld_l^2$, so the negative of its
Rayleigh quotient, divided by $M_o$, takes the factored form
\[
 \frac{\sum_l m_ld_l^2/M_o}{d_i\widetilde d}\,
 \frac{-\cot A-H_A-\cot B-H_B}{1/s_A+1/s_B},\qquad
 \widetilde d=\frac{d_k s_A+d_j s_B}{s_A+s_B}.
\]
Splitting the mass average between index $i$ and the pair $j,k$ writes the
first factor as a convex combination of $d_i/\widetilde d$ and
$d_jd_k(s_A+s_B)/[d_i(d_j s_A+d_k s_B)]$, both of which are at least $d$.

For $\theta\ge\pi/2$, put $D(\theta)=8d^3\sin^3(\theta/2)$, $V=1-1/D$, and
$H=3\cot(\theta/2)/[2(D-1)]$; the cosine law $D_{ij}^2\ge4d_i d_j\sin^2(\theta/2)$
gives $v_\theta\ge V$ and $H_\theta\le H$. Setting $t=5/28$ and
$F(\theta)=-\cot\theta-H-t/(V\sin\theta)$, we see that $F$ is increasing
because $V$ increases, $H$ decreases, and the derivative of
$-\cot\theta-t/(V\sin\theta)$ is at least $(1-t/V)/\sin^2\theta>0$. Taking
$k=35/9<3\sqrt3\,d^3$ and $p=k-1$ gives $t=(2k-5)/(4k)$ and $F(2\pi/3)\ge0$, so
to prove $F(A)+F(B)\ge0$ only $B<2\pi/3$ remains. Writing
$x=-\cos B\in(0,1/2)$, monotonicity reduces the test to $A=2\pi-2B$, and
multiplying by $2x\sin B$ converts the desired inequality into
\[
 t(1+2x)+\frac{3x^2+t}{D(2\pi-2B)-1}
 +\frac{3x(1-x)+2tx}{D(B)-1}\le1 .
\]
The two denominators are bounded below by $p$ and $b_x=k(1/2+x)-1$,
respectively (the latter by the tangent to $(1+x)^{3/2}$ at $1/2$), and after
these replacements, multiplying one minus the left-hand side by $pb_x$ yields
$y[(2tp+3)b_x+2pt-(3/4+t)k+3ky^2]\ge0$ for $y=1/2-x$, since $b_x\ge k/2-1$.
Hence the second Rayleigh factor is at least $t$; because centering preserves
the negative energy while subtracting $|\sum_l m_l u_l|^2$ from the squared
kinetic norm ($u_0=0$), and rotation and dilation have stiffnesses $0$ and $3$,
we obtain $-\lambda_{\min}(B_0)/M_o>95/588$ (proving \eqref{eq:B0-neg}) and
$\eta/M_o>95/588$ for $\eta=-\lambda_{\min}(R_{\rm ess})$.

Next, put $U=\beta_1+a\beta_2+ab\beta_3$. Since $d\beta_1\le\beta_2+\beta_3$
and $S_\beta-a\ge(1-a)(\beta_2+\beta_3)$, we have
$U-S_\beta\le(1-a)(\beta_1-\beta_2-\beta_3)\le(d^{-1}-1)(S_\beta-a)$, and as
$z(d^{-1}-1)<\rho$, \eqref{eq:g-identities} yields
$g/M_o=(a\rho+zU)/S_\beta\le\rho+z$.

Suppose now that $c_3,c_4\ge0$. Then the ordered Takagi factorization
$T=V_0\diag(s_1,s_2)V_0^T$ in Corollary~\ref{cor:pockets} satisfies $s_1>1$
and $s_2\ge1$ by the negative direction and determinant sign. Put
$q=|(V_0)_{11}|^2$, $p_j=s_j^2-1$, and $w(x)=h_1^2x+(1-g)h_2^2(1-x)$, where
$h_1=(3+g)/2$ and $h_2=3/2$. Because $|T_{12}|\le(s_1+s_2)\sqrt{q(1-q)}$ and
$p_1>0$ forces $0<q<1$, the identity for $c_3$ in \eqref{eq:pocket-identities}
yields
\[
 w(q)p_1+w(1-q)p_2\le g^2|T_{12}|^2
 \le 4g^2s_1^2q(1-q).
\]
Using $w(q)\ge D_g^2 q(1-q)$ with $D_g=h_1+h_2\sqrt{1-g}$ gives
$p_1/s_1^2\le4g^2/D_g^2$; as $g\le\rho\le1/3$, $D_g$ decreases to
$D_{1/3}>277/96>43/15$ (since $\sqrt{2/3}>13/16$), whence $s_1^2<18/17$.
Consequently $w(1-q)\ge(1-g)h_2^2\ge3/2>w(q)p_1$ (as $w(q)\le25/9$ and
$p_1<1/17$), which implies $w(q)p_1+w(1-q)p_2\ge w(q)p_1s_2^2$. Since
$s_1+s_2\le(s_1+1)s_2$, it follows that $(s_1-1)/(s_1+1)\le g^2/D_g^2$ and
therefore $\eta\le h_1(s_1-1)\le2h_1g^2/(D_g^2-g^2)<13g^2/32$ (using
$D_{1/3}>277/96$). On the other hand, $D_{12}<d_1+d_2<d+1$ gives
$z<1-(1+d)^{-3}$, and because $\rho+1-(1+d)^{-3}$ has derivative
$1-[d/(1+d)]^4>0$, evaluating at $\rho=1/3$ (where $d<10/11$ and
$(21/11)^3<7$) yields $g/M_o\le\rho+z<1/3+6/7=25/21$. Combining the two bounds
gives $\eta/M_o<(13/32)(1/3)(25/21)=325/2016<95/588$, a contradiction.
\end{proof}

\subsection{Two-zone geometric bounds}
\label{subsec:two-zone}

The geometric estimates below hold on $0<\rho\le4$ and $4\le\rho\le7973/27$.
The interval calculations use $1/3\le\rho\le4$ and $4\le\rho\le124$, respectively.

\begin{proposition}[Two-zone geometric and trace bounds]\label{prop:collars}
Let $q$ be a positive-mass strictly concave planar four-body central
configuration with $0<\rho\le7973/27$.
\begin{enumerate}
\item \emph{Zone~I ($\rho\in(0,4]$):} necessarily
$z\ge1-5/(3\sqrt3)$ (equivalently $D_{12}^2\ge(27/25)^{1/3}$, with equality
only at the centered equilateral configuration $\rho=4$, $a=b=1$, which has
$g=4>2$) and $b>2/15$.
\item \emph{Zone~II ($\rho\in[4,7973/27]$):} necessarily $b>3/56$. If
$g\le2$, then $z>1/200$ (equivalently $D_{12}^2>(200/199)^{2/3}$).
\end{enumerate}
\end{proposition}

\begin{proof}
Put $D=D_{12}$ and $d=d_1$. Since at least one angle at $q_0$ is at least
$2\pi/3$, we have $D^2\ge3d^2$, which for $\rho\le4$ implies
$1-z\le(1+\rho)/(3\sqrt3)\le5/(3\sqrt3)$, with equality only when $\rho=4$,
all three angles equal $2\pi/3$, and all three radii equal $d$ (so $a=b=1$ and
$g=4$).

Suppose next that $d\ge3/20$ and $z\le1/200$, so that $D<21/20$ and
$s=D^2-1<1/294$. Set $p=\sum_{i<j}\beta_i\beta_j$, $P=\beta_1\beta_2\beta_3$,
and $M=\max_i\beta_i$. Because $d_i=|\sum_j\beta_j(q_i-q_j)|\le(1-\beta_i)D$,
we obtain $p=(1-\sum_i\beta_i^2)/2\ge(1-M)/2\ge d/(2D)>1/14$, while the
barycentric variance identity gives
\[
 d_i^2=\sum_j\beta_jD_{ij}^2-\sum_{j<k}\beta_j\beta_kD_{jk}^2
 \le(1-\beta_i)(1+s)-p
 \qquad(D_{ii}=0),
\]
whence $1-d_i^2\ge\beta_i+p-s>20(\beta_i+p)/21$. Because $3P\le p^2$ and
$p>1/15$, we have $4P\le p^2+5p^3$, or equivalently
\[
 \sum_i\frac{\beta_i}{\beta_i+p}
 =\frac{3(P+p^2)}{P+2p^2+p^3}\le\frac53 .
\]
Convexity yields $u_i=d_i^{-3}-1\ge\frac32(d_i^{-2}-1)$, so
$\sum_i\beta_i/u_i<\frac23[(21/20)(5/3)-1]=1/2$, and the
arithmetic--harmonic mean inequality in \eqref{eq:g-identities} forces $g>2$;
thus $g\le2$ implies $z>1/200$ throughout Zone~II.

Finally, write $A_{ij}=\theta_{ij}$. Because $A_{13}+A_{23}>\pi$, we have
$\cos A_{13}+\cos A_{23}<0$, and applying the cosine law together with
$D_{23}\le D_{13}$ gives $0>d_1+d_2+(d_3^2-D_{13}^2)(d_1^{-1}+d_2^{-1})$, or
\begin{equation}\label{eq:b-nec}
 D_{13}^2-d_3^2>d_1d_2 .
\end{equation}
For $\rho\le4$, $b\le2/15$ is ruled out directly since
$D_{13}^2\le(53/60)^{-2/3}<1.09<5^{-2/3}+(23/15)^{-2/3}\le d_1d_2+d_3^2$.
For the remaining bound let $x=d_2$: since $d\le x$ and $d+x>D>1$, we have
$x>1/2$ and $d>1-x$. If $b\le3/56$, then $(1-bz)^{-5/3}\le(64/61)^{5/3}<11/10$
(using $z<7/8$), so integration yields
\[
 D_{13}^2-d_3^2=(1-bz)^{-2/3}-(1+bu_2)^{-2/3}
 \le(2b/3)(u_2+11z/10).
\]
Here $(1+x+x^2)/x^4\le28$ implies $u_2\le28x(1-x)$, while
$z<1-(d+x)^{-3}\le3(d+x-1)$ gives $11z/10\le28x(d+x-1)$; adding these two
bounds yields $D_{13}^2-d_3^2\le(56b/3)dx\le dx$, contradicting
\eqref{eq:b-nec} and proving $b>3/56$.
\end{proof}

\subsection{Angle closure and the essential circular coefficients}\label{subsec:falg-s6}

Fix $(\rho,a,b)$ and write $A_{ij}$ for the angle at $q_0$ between $q_i$ and
$q_j$. The radii $d_i$ are fixed, while the chords $D_{ij}$ depend on $z$
through \eqref{eq:concave-R-and-m}. Set
$c_{ij}=(d_i^2+d_j^2-D_{ij}^2)/(2d_id_j)$ and let $\widehat c_{ij}$ be its
projection onto $[-1,1]$. The three angles must add to $2\pi$, which gives
\begin{equation}\label{eq:Falg-def}
 F=\sqrt{2(1+\widehat c_{12})}
  +\sqrt{(1+\widehat c_{13})(1+\widehat c_{23})}
  -\sqrt{(1-\widehat c_{13})(1-\widehat c_{23})}=0.
\end{equation}

\begin{proposition}[Angle closure]\label{prop:falg-s6}
For $\rho>0$ and $a,b>0$, a root with $z>0$, $D_{ij}>1$ and all three
$c_{ij}\in(-1,1)$ determines a strictly concave central configuration, up
to rigid motion, with masses given by \eqref{eq:concave-R-and-m}. Each fixed
triple $(\rho,a,b)$ has at most one such root. The extended function $F$ is
nonincreasing in $z$ throughout the interval where the chords are defined.
\end{proposition}
\begin{proof}
On the strict triangle domain, $F=2\cos(A_{12}/2)+2\cos((A_{13}+A_{23})/2)$,
so a zero enforces $A_{12}+A_{13}+A_{23}=2\pi$; laying out the three rays at
these angles places $q_0$ in the interior of the outer triangle, and
substituting its positive barycentric coordinates into
\eqref{eq:concave-R-and-m} satisfies \eqref{eq:cc-basic}. Because each chord
increases in $z$, each $\widehat c_{ij}$ decreases weakly and the right-hand
expression for $F$ in \eqref{eq:Falg-def} increases weakly in each argument,
with its first term strictly decreasing on the strict domain (equivalently, in
$t=\cos(A_{12}/2)$ the first term is $2t$ while the remaining terms are
nondecreasing, giving $\partial_t F\ge2$).
\end{proof}

To express $c_2$ directly in terms of triangle areas, write $r_{ij}=|q_i-q_j|$,
$n_{ij}=(q_i-q_j)/r_{ij}$, $T_i=\sum_{j\ne i}m_jR_{ij}n_{ij}n_{ij}^T$, and
let $\Delta_{ijk}$ denote the area of triangle $ijk$; then
\begin{equation}\label{eq:circ-area-c2}
 c_2=1-4g-2g^2+9\sum_i\det T_i,\qquad
 \det T_i=4\!\sum_{\substack{j<k\\j,k\ne i}}
 \frac{m_jm_k\Delta_{ijk}^2}{r_{ij}^5 r_{ik}^5}.
\end{equation}
Here Cauchy--Binet gives the second formula, while in mass-isometric
coordinates the diagonal blocks of $K$ are $(1-\tr T_i)I+3T_i$; squaring the
blocks in \eqref{eq:K-def} and taking the trace yields
$\tr K^2=8+2\tr L+5\tr L^2-18\sum_i\det T_i$, from which the spectrum
$\{0,1,1,1+g\}$ of $L$ and the circular quartic give the first identity.

For $C_3=c_3/\delta_0$ and $C_4=c_4/\delta_0^2$, we pass to the quotient by
homographic motion. In relative displacements $x_i=X_i-X_0$, \eqref{eq:K-def}
becomes (with $j$ ranging over the outer bodies)
\begin{equation}\label{eq:Krel}
 (K_{\rm rel}x)_i=(I+m_0E_{0i})x_i+
   \sum_{j\ne i}m_jE_{ij}(x_i-x_j)+\sum_jm_jE_{0j}x_j.
\end{equation}
In the radial and tangential bases $(q_i/d_i,Jq_i/d_i)$, ordered by sector,
this operator has block form $[E_0,\delta f_0;\delta l_0,\delta h_0]$ with
$\delta=\delta_0$, since the tangential diagonal of $I+m_0E_{0i}$ equals
$\delta(S_\beta-z u_i/\rho)$ (with $u_i/\rho=1,a,ab$) and the remaining terms
involving tangential entries carry $m_j=\delta h_j$. Because the radial and
tangential vectors with coordinates $d=(d_1,d_2,d_3)^T$ span an invariant plane
of stiffnesses $3$ and $0$, applying the quotient map
$x\mapsto(x_1-d_1x_3/d_3,x_2-d_2x_3/d_3)$ on each sector reduces each block
$B_0$ to the $2\times2$ matrix $B_{ij}=(B_0)_{ij}-(d_i/d_3)(B_0)_{3j}$
($i,j=1,2$); denoting these four reduced blocks by $E,f,l,h$ and writing
$B^\#$ for the adjugate gives
\begin{align}
 C_4={}&\det E\det h-\delta\tr(E^\# f h^\# l)+\delta^2\det f\det l,
 \label{eq:C3C4-div}\\
 C_3={}&4\tr(E^\#h^\#)-\det E\tr h
 \notag\\
 &+\delta\{4(\det f+\det l-\tr f\tr l)-\tr E\det h+\tr(E^\# f l)\}
 +\delta^2\tr(fh^\#l).\notag
\end{align}
Indeed, setting $s=\sqrt\delta\,v$ in the essential pencil and dividing its two
tangential rows and columns by $\sqrt\delta$ yields
\[
 \delta^{-2}P_{\rm ess}(\delta v^2)=
 \det\begin{pmatrix}\delta v^2I-E&-2vI-\sqrt\delta f\\
                    2vI-\sqrt\delta l&v^2I-h\end{pmatrix},
\]
whose constant and quadratic coefficients are $C_4$ and $C_3$ by the block
determinant identity
$\det[A,B;C,D]=\det A\det D+\det B\det C-\tr(A^\#BD^\#C)$ (which follows from
the Schur complement and polynomial continuity), so both formulas extend
smoothly to $\delta=0$ wherever the geometric inputs remain regular.

\begin{proposition}[Residual compact set]\label{prop:circ-residual}
Every remaining candidate for spectral stability lies in
\[
 K_{\rm I}=[1/3,4]\times[0,1]\times[2/15,1],\qquad
 K_{\rm II}=[4,124]\times[0,1]\times[3/56,1]
\]
in $(\rho,a,b)$, at a physical root of \eqref{eq:Falg-def} satisfying the corresponding
chord bound of Proposition~\ref{prop:collars}. Each of the following conditions
excludes circular spectral stability:
\begin{equation}\label{eq:seven-predicates}
\begin{gathered}
 g>2,\quad c_2<0,\quad 3c_1^2<8c_2,\quad C_4<0,\quad C_3<0,\\
 c_1>0,\ C_3\ge0,\ 4c_2^2<9c_1\delta C_3,\qquad\text{or}\qquad
 c_2\ge0,\ C_4\ge0,\ 3C_3^2<8c_2 C_4.
\end{gathered}
\end{equation}
\end{proposition}
\begin{proof}
For $0<\rho\le1/3$, Proposition~\ref{prop:small-rho} yields $c_4<0$ or $c_3<0$
(including at the endpoint), and hence $C_4<0$ or $C_3<0$ since $\delta>0$,
whereas Propositions~\ref{prop:binary-cutoff} and~\ref{prop:collars} give the
remaining parameter bounds (with $\max\{g-2,-c_2\}>3/8$ already established
for $\rho\ge124$). Substituting $c_1=2-g$, $c_3=\delta C_3$, and
$c_4=\delta^2C_4$ with $\delta>0$ into the sign conditions and Newton
inequalities of Proposition~\ref{prop:normal-form} yields all seven exclusion
tests in \eqref{eq:seven-predicates}.
\end{proof}

\section{Interval verification on the residual compact set}\label{sec:circ-cert}

\begin{proposition}[Circular instability on the compact set]\label{prop:circ-cap}
Every physical root in Proposition~\ref{prop:circ-residual} satisfies at least
one condition in \eqref{eq:seven-predicates}. Every positive-mass strictly
concave configuration with $\rho\ge4$ satisfies $\max\{g-2,-c_2\}>3/8$.
\end{proposition}
\begin{proof}
On their respective parameter domains, both programs enclose every physical
root in the scalar variable $z$, starting from
$z\le\min\{7/8,1-(d_1+d_2)^{-3}\}$ with lower endpoints $1-5/(3\sqrt3)$ in
Zone~I and $0$ in Zone~II. By Proposition~\ref{prop:falg-s6}, one may discard
the subinterval to the left of any point where $\inf F>0$ and to the right of
any point where $\sup F<0$ across the entire parameter box, using the fact that
for positive radii at most one and a chord at least one, the cosine increases
in either radius and decreases in the chord.

In Zone~I, the independent variables are $(\rho,a,b)$; the first closed
$\rho$-interval starts at $1/3$ rounded downward to binary64, while every
internal subdivision boundary among the fifteen initial $\rho$-intervals is an
exact dyadic rational. To bound any witness $H$ in
\eqref{eq:seven-predicates}, put $w=D_{12}^2$, $v=D_{13}^2$,
$U=w+v-D_{23}^2$, $P=w+d_1^2-d_2^2$, and $Q=v+d_1^2-d_3^2$. Since the Gram
equations for the outer triangle read $2w\beta_2+U\beta_3=P$ and
$U\beta_2+2v\beta_3=Q$, the residual $B=d_1^2-(P\beta_2+Q\beta_3)/2$ vanishes
at every physical root, allowing the program to evaluate $H-\lambda B$ for a
fixed finite multiplier $\lambda$ chosen from $H_z/B_z$ at the box center and
to intersect each intermediate range with its centered mean-value bound in
$(\rho,a,b,z)$ via interval partial derivatives \cite{Tucker2011} (acting on
the Gram formulas and coefficient identities above, with clipped cosines
entering only the root test).

In Zone~II, the independent variables are $(d_1,d_2,b)$, enlarged with
outward-rounded endpoints to $[1/5,5^{-1/3}]\times[1/2,1]\times[3/56,1]$.
Letting $A_i$ be twice the area of the central triangle opposite outer vertex
$i$ and setting $A_0=\sum_iA_i$, the mass ratios from
\eqref{eq:concave-R-and-m} become $(bzA_0/\rho,abA_1,bA_2,A_3)$; after
normalization, the program bounds $g$ via \eqref{eq:g-identities} and $c_2$
via \eqref{eq:circ-area-c2}, accepting a box whenever $g>2+3/8$ or
$c_2<-3/8$, while Proposition~\ref{prop:binary-cutoff} supplies the same bound
for $\rho\ge124$.

\begin{center}\small
\begin{tabular}{lrrrrr}\toprule
Zone & Initial boxes & Empty leaves & Spectral leaves & Unresolved & Maximum depth\\\midrule
I  &15&1,003&223,459&0&21\\
II &1&2,090&231,358&0&34\\\bottomrule
\end{tabular}
\end{center}
Every subdivision retains both closed halves, and all root and witness bounds
use outward-rounded IEEE binary64 arithmetic with gradual underflow and
floating-point contraction disabled: the first program verifies its inverse
cube roots by cubing both bounding endpoints, whereas the second verifies the
cube-root endpoints before taking reciprocals. Both standalone programs, their
build commands, and the per-zone ledgers are archived in \path{anc/circular/}.
\end{proof}

\begin{proof}[Proof of Theorem~A]
Proposition~\ref{prop:circ-residual} reduces every remaining candidate to a
physical root covered by Proposition~\ref{prop:circ-cap}.
\end{proof}

\input{dominant-mass}

\section{Elliptic instability for a heavy interior mass}
\label{sec:nonsym-elliptic}

In this section we prove Theorem~B for $0\le e<1$ without assuming reflection
symmetry. Passing to the heliocentric quotient frame removes translations and
site-constant homographic motions, leaving an eight-dimensional return governed
by $\delta=1-m_0$: according to how quickly the near-collision scale vanishes
relative to $\delta$, instability follows either from a direct secular
expansion or from a two-ended matching and connection estimate.
Remark~\ref{rem:parity-limits} explains why odd-index parity criteria remain
inconclusive here even as $m_0\uparrow1$.

We normalize the total mass to $1$, write $\delta=1-m_0=m_1+m_2+m_3\in(0,1)$,
and keep the unit-multiplier scaling $\lambda_c=1$ of
Section~\ref{subsec:concave-coords}. With heliocentric satellite positions
$X_j=q_j-q_0$ ($j=1,2,3$), the relative acceleration field $f_j$ satisfies the
central configuration balance
\[
 f_j=-m_0\frac{X_j}{|X_j|^3}-\sum_{l=1}^3 m_l\frac{X_l}{|X_l|^3}
     +\sum_{l\ne j}m_l\frac{X_l-X_j}{|X_l-X_j|^3}=-X_j.
\]
In the local configuration bases $(X_j,JX_j)$ at each site, the
rotating--pulsating stiffness is $I+Df$ conjugated by the basis change. By
homogeneity of degree $-2$ and rotational equivariance, the two-dimensional
subspace of site-constant pairs is invariant (with radial stiffness $3$ and
tangential stiffness $0$). Passing to the quotient by site-constant pairs gives
a four-dimensional configuration space consisting of two copies (radial and
tangential) of $\mathcal P=\R^3/\R\mathbf 1$, endowed with the fixed complex
structure $J(x,y)=(-y,x)$; in particular, no individual satellite mass appears
in a denominator. Since the invariant homographic plane contributes a
separate four-dimensional factor to the full monodromy, spectral instability of
the eight-dimensional quotient return implies spectral instability of the
physical relative equilibrium.

\emph{Step 1: Compactness, limiting angles, and smooth heavy charts.}
Along any sequence of strictly concave positive-mass configurations with
$\delta=1-m_0\downarrow0$ under this normalization, set $d=d_1$. Barycentricity
gives $d\beta_1\le1-\beta_1$, hence $S_\beta\ge1-\beta_1\ge d/(1+d)$. Using
$\rho=d^{-3}-1$ and $z<1$ in \eqref{eq:concave-R-and-m}, we obtain
\[
 \frac{\delta}{1-\delta}=\frac{\rho S_\beta}{z}
 \ge\frac{1-d^3}{d^2(1+d)}\ge\frac{1-d^3}{2},\qquad
 \rho\le\frac{2\delta}{1-3\delta}\quad(\delta<1/3).
\]
Consequently, all three inner radii $d_i=(1+u_i)^{-1/3}$ converge uniformly to
$1$ as $\delta\downarrow0$. Because every outer side satisfies $D_{ij}>1$, each
limiting cyclic gap between consecutive satellites is at least $\pi/3$, while
strict concavity bounds each gap above by $\pi$ with sum $2\pi$. Ordering the
limiting gaps $x_1\ge x_2\ge x_3$ (with $x_i$ opposite satellite $i$,
$c_i=\cos x_i$, $L(c)=\sqrt{2-2c}$, $L_i=L(c_i)$), all limit points lie in the
compact closed trapezoid
\[
 \mathcal T=\bigl\{(x_1,x_2,x_3):\ x_1\ge x_2\ge x_3\ge\pi/3,\ x_1+x_2+x_3=2\pi,\ x_1\le\pi\bigr\}.
\]
Writing $w_i=m_i/\delta$ for the normalized satellite weights ($\sum w_i=1$),
dividing the tangential force balances by $\delta$ and passing to $\delta=0$
yields the rank-two skew $3\times3$ system
$\sum_{l\ne j}w_l\sin(\theta_l-\theta_j)(L_{jl}^{-3}-1)=0$ ($j=1,2,3$), whose
unique normalized kernel has components proportional to
$\sin x_i(1-L_i^{-3})\ge0$. Throughout $\mathcal T$ we have
$\pi/2\le x_2\le 5\pi/6$, so $\sin x_2(1-L_2^{-3})$ is uniformly bounded away
from zero. Row~$1$ couples only $(w_2,w_3)$ and row~$3$ couples only $(w_1,w_2)$, each
with coefficient $\pm\sin x_2(1-L_2^{-3})$ on $w_3$ and $w_1$, so combining
them with $\sum_{i=1}^3 w_i=1$ and the three radial equations (whose $\delta=0$
Jacobian in $(d_1,d_2,d_3)$ is $3I_3$) makes the full Jacobian in
$(d_1,d_2,d_3,w_1,w_2,w_3)$ invertible across all of $\mathcal T$, including
the zero-weight faces $w_1=0$ ($x_1=\pi$) and $w_3=0$ ($x_3=\pi/3$). By the implicit function theorem, a neighborhood of $\mathcal T$
is covered by finitely many smooth charts (parametrizing all physical
configurations for small $\delta>0$) in which the quotient stiffness expands as
$R=R_0+\delta R_1+O(\delta^2)$ with uniform remainders and two bounded
$\delta$-derivatives. Here $R_0=\diag(3I_2,0I_2)$, and the radial and tangential
diagonal blocks of $R_1$ are the quotient Laplacian matrices $A=M_F$ and
$G=M_G$ (off-diagonal entries $+w_l F(c_{jl})$ and $+w_l G(c_{jl})$, zero row
sums), with
\begin{equation}\label{eq:heavy-FGS}
 F(c)=2c+\frac{3-c}{2L(c)^3},\qquad
 G(c)=-c-\frac{3+c}{2L(c)^3},\qquad
 S(c)=c+\frac{2+c}{L(c)^3},\qquad F+5G=-3S.
\end{equation}
On any compact subset of $\mathcal T\setminus\Gamma_0$, where
$\Gamma_0:=\{x_1=\pi\}\cup\{x_3=\pi/3\}$ denotes the zero-weight locus in
$\mathcal T$, the exact relative kinetic metric
$(m_j\mathbf 1_{j=l}-m_jm_l)I_2$ divided by $\delta$ induces a uniformly
positive-definite symmetrizer on the quotient limiting to two copies of the
weighted quotient metric $W_q$. Near $\Gamma_0$, Step~2 provides a uniform
spectral gap for $A$ on a relative neighborhood $\mathcal U_\partial$ in
$\mathcal T$, allowing Step~4 to work directly in the fixed Euclidean quotient
frame and its transpose system without weighted projections.

\emph{Step 2: Uniform pairing dichotomy and boundary spectral gap on $\mathcal T$.}
Put $B=\frac13(A+5G)$ on $\mathcal P$. At positive weights, conjugating by
$W^{1/2}$ on $\sqrt w^\perp$ and setting $C_i=b_ib_i^T$ with
$b_i=\sqrt{w_l}e_j-\sqrt{w_j}e_l$ (for $\{i,j,l\}=\{1,2,3\}$) gives
$\sum C_i=I_2$, $A=-\sum F_iC_i$, $G=-\sum G_iC_i$, and $B=\sum S_iC_i$ (since
$F+5G=-3S$), with $\tr C_i=1-w_i$ and $\tr(C_iC_j)=w_iw_j$ ($i\ne j$). Let
$U=-(C_1)_0$ and $V=(C_3)_0$ denote their traceless parts. On $\mathcal T$, the
ordering $\pi/2\le x_2\le x_1\le\pi$ with $x_2\le 5\pi/6$ implies
$\sin x_1\le\sin x_2$, $1-L_1^{-3}\le 7/8$, and $1-L_2^{-3}\ge 1-2^{-3/2}$.
Comparing the kernel weights $w_i\propto \sin x_i(1-L_i^{-3})$ therefore gives
$w_1/w_2\le(7/8)/(1-2^{-3/2})<1.36$, while $1-L_3^{-3}\le 1-L_2^{-3}$ and
$\sin x_2\ge1/2$ yield $w_3/w_2\le2$, hence $w_3\le2/3$ and
$2\tr(UV)=w_2-w_1w_3\ge0$. Differentiating \eqref{eq:heavy-FGS} on $[-1,1/2]$
gives $S'=1+L^{-3}+3(2+c)L^{-5}$ and $F'=2-\frac12 L^{-3}+\frac32(3-c)L^{-5}$,
so $F'-S'/2>0$ and $2S'-F'>0$. Writing $s=S_2-S_1$, $t=S_3-S_2$, $f=F_2-F_1$,
and $k=F_3-F_2$, we obtain $s,t\ge0$, $s/2\le f\le 2s$, and $t/2\le k\le 2t$.
Expanding $B_0=sU+tV$ and $(-A)_0=fU+kV$ in Hilbert--Schmidt inner products
(where every coefficient of $\tr U^2$, $\tr(UV)$, and $\tr V^2$ is nonnegative)
yields, for the spectral gaps $g_A$ of $A$ and $g_B$ of $B$,
\begin{equation}\label{eq:heavy-gap-bounds}
 \frac12 g_B\le g_A\le 2g_B,\qquad
 2\tr(AB)-\tr A\tr B=2\tr(A_0B_0)\le -\frac{g_B^2}{2}.
\end{equation}

We next establish a uniform spectral gap along the zero-weight faces
$\Gamma_0:=\{x_1=\pi\}\cup\{x_3=\pi/3\}$ in $\mathcal T$ (where $w_1=0$ or
$w_3=0$, since $w_2>0$ everywhere on $\mathcal T$) by passing to the limit in
the $C_i$-representation on $\sqrt w^\perp$. Along $w_1=0$ ($x_1=\pi$), $C_1$
is a rank-one orthogonal projection while $C_2,C_3$ are multiples of its
complementary projection summing to it; thus the eigenvalues of $B$ are
$S(-1)=-7/8$ and a convex combination of $S_2,S_3\ge S(-1/2)>-0.212$ (as
$x_2\le 2\pi/3$ on $x_1=\pi$), giving $g_B>0.66$ and hence $g_A>0.33$ by
\eqref{eq:heavy-gap-bounds}. Along $w_3=0$ ($x_3=\pi/3$), the isolated
eigenvalue of $B$ is $S(1/2)=3$ and the remaining eigenvalue is a convex
combination of $S_1,S_2\le S(0)=1/\sqrt2$ (as $x_2\ge\pi/2$), giving
$g_B>2.2$ and hence $g_A>1.1$. By continuity, $g_A\ge0.30$ throughout a
relative open neighborhood $\mathcal U_{\partial}$ of $\Gamma_0$ in $\mathcal T$,
whereas on the complementary compact subset $\mathcal T\setminus\mathcal U_{\partial}$
all three weights $w_1,w_2,w_3$ remain uniformly bounded away from zero.

We also bound the lowest eigenvalue of $B$ uniformly below zero. Testing the
quotient vector equal at sites $1,2$ and distinct at $3$ gives the Rayleigh
quotient $b=(w_2S_1+w_1S_2)/(w_1+w_2)$, where $S_1\le S(-1/2)<-0.211$. If
$S_2\le0$, then $b\le -0.211/2.36<-0.08$. Otherwise $S_2>0$, so $x_2<2\pi/3$;
setting $u=-\cos x_2\in[0,1/2]$ gives $x_1\ge 2\pi-2x_2$, $\cos x_1\le 2u^2-1$,
$\sin x_1\le 2u\sin x_2$, and $r:=w_1/w_2\le 2.72u$. Elementary bounds yield
$S_1\le -0.71+2u^2$ and $S_2\le 0.71-1.8u$, whence
$S_1+rS_2\le -0.71+1.9312u-2.896u^2<-0.38$, and dividing by $1+r\le2.36$ again
gives $b<-0.08$.

Fix $c_1=0.002$. Whenever $|\det B|\le c_1$, the lower eigenvalue of $B$ is at
most $-0.08$, so its upper eigenvalue has magnitude at most $0.025$; hence
$g_B\ge 0.055$, $\tr B\le -0.055$, and $g_A\ge 0.0275$ by
\eqref{eq:heavy-gap-bounds}. In the decreasing eigenbasis of $A$, the diagonal
entries $D_{11},D_{22}$ of $B$ satisfy $D_{11}+D_{22}=\tr B\le-0.055<0$ and
$D_{11}-D_{22}=(2\tr(AB)-\tr A\tr B)/g_A\le -g_B/4\le -0.055/4<0$, which imply
$D_{11}<0$ and
\begin{equation}\label{eq:heavy-diag-margin}
 |D_{11}|-|D_{22}|=\min\!\bigl\{-\tr B,\,-(D_{11}-D_{22})\bigr\}
 \ge\frac{0.055}{4}.
\end{equation}
Because the characteristic polynomials of $A$ and $B$ vary continuously across
$\mathcal T$ in the fixed Euclidean quotient frame, the spectral inequalities
derived in the weighted realization at positive weights extend by continuity
to $\Gamma_0$. Consequently, \eqref{eq:heavy-gap-bounds}, the bound
$\lambda_{\min}(B)<-0.08$, and the alternative
$\{|\det B|\ge c_1\}\cup\{g_A\ge 0.0275\text{ and \eqref{eq:heavy-diag-margin}}\}$
hold across the entire closed trapezoid $\mathcal T$, together with $g_A\ge0.30$
on $\mathcal U_\partial$.

\emph{Step 3: Joint-scale exclusion ($\delta L^5\to0$).}
Placing the near-collision pericenter at $t=0$, set $s(t)=1-e\cos t$,
$q=\sqrt s$, $h=\sqrt{1-e}$, $\dd\tau=\dd t/q$, and
$L=\int_0^\pi\dd t/q=\sqrt2\log(1/h)+O(1)$. In balanced variables
$(q^{-1/2}y,q^{1/2}y')$, the $\tau$-generator is
\[
 \mathcal H(\tau)=\begin{pmatrix}-\tfrac12 q'I&I\\ R&\tfrac12 q'I-2qJ\end{pmatrix}.
\]
Comparing on each half-flight with the constant reference $q=0$,
$q'=\pm1/\sqrt2$, $R=R_0$ (whose propagator obeys $C\exp(\mu|\Delta\tau|)$ with
$\mu=5/(2\sqrt2)$) and using $\int_0^L q\,\dd\tau=\pi$ and
$\int_0^L(1/\sqrt2-|q'|)\,\dd\tau=O(1)$, Gronwall's inequality gives the
propagator bound $C\exp((\mu+C\delta)|\Delta\tau|)$ in either time direction.
Let $M$ denote the period return in balanced endpoint coordinates at $t=0$
(conjugate to the physical return and hence sharing its characteristic
polynomial), and set $E=2I_8-M-M^{-1}$. Applying variation of constants once
and twice in $\delta$ (where each half-flight contributes
$\exp(\mu L)\le C h^{-5/2}$) yields uniformly in $e\in[0,1)$
\begin{equation}\label{eq:heavy-duhamel}
 \|\partial_\delta^k E\|\le C h^{-5}L^k e^{C\delta L}\qquad(k=1,2).
\end{equation}

At $\delta=0$, it is convenient to compute the secular eigenvalues in ordinary
endpoint coordinates; since the conjugation $D_h=\diag(h^{-1/2}I,h^{1/2}I)$
relating balanced and ordinary coordinates at $t=0$ is independent of $\delta$,
$\partial_\delta E|_{\delta=0}$ is conjugate to $\partial_\delta E_{\mathrm{ord}}|_{\delta=0}$
and has the same eigenvalues, while \eqref{eq:heavy-duhamel} remains available
in balanced norms. Each decoupled Kepler plane $(x,y)$ solves $d'=0$ and
$x''+(4-3/s)x=2d$ for $d=y'+2x$, with conserved bilinear form
$\mathcal W(X,Z)=X^TZ'-X'^TZ+2X^TJZ$. The periodic shear solution
$n(t)=(es\sin t,-s^2)$ (whose ordinary state vector at $t=0$ is
$n_{\mathrm{st}}(0)=(n(0),n'(0))$) spans the form-orthogonal complement of the
three independent periodic solutions. Reducing order from $u=s\sin t$ yields the
nonperiodic companion via the finite-part integral
$\operatorname{fp}\int_0^{2\pi}\dd t/(s^2\sin^2 t)=-2e\int_0^{2\pi}\cos t\,\dd t/s^3=-6\pi e^2/(1-e^2)^{5/2}$,
producing the unperturbed ordinary monodromy increment
\[
 N_{\mathrm{ord}}=M_{0,\mathrm{ord}}-I
 =-\frac{6\pi}{(1-e^2)^{5/2}}\,n_{\mathrm{st}}(0)\,\mathcal W(n,\cdot)(0)
\]
(which extends continuously to $e=0$, where $d=y'+2x$ is constant and the
tangential increment over one period equals $-6\pi d$), so
$N_{\mathrm{ord}}^2=0$ and $E|_{\delta=0}=0$. Setting
$K_1=M_{0,\mathrm{ord}}^{-1}\partial_\delta M_{\mathrm{ord}}|_{\delta=0}$, we
have $\partial_\delta E_{\mathrm{ord}}|_{\delta=0}=-N_{\mathrm{ord}}K_1-K_1N_{\mathrm{ord}}$.
Because $\operatorname{im}N_{\mathrm{ord}}\subset\ker N_{\mathrm{ord}}$ is
two-dimensional (spanned by the two periodic shear states $n_1,n_2$), choosing
a basis adapted to the flag
$\operatorname{im}N_{\mathrm{ord}}\subset\ker N_{\mathrm{ord}}\subset\R^8$ puts
$-N_{\mathrm{ord}}K_1-K_1N_{\mathrm{ord}}$ in block-triangular form whose
nonzero eigenvalues consist of two copies of the $2\times2$ action of
$-N_{\mathrm{ord}}K_1$ on $\operatorname{im}N_{\mathrm{ord}}$ (namely
$\frac{6\pi}{(1-e^2)^{5/2}}[\mathcal W(n_i,K_1n_j)]_{i,j=1}^2$),
together with four zero eigenvalues. By conservation of $\mathcal W$, pairing
$K_1 n_j$ with $n_i$ yields $\int_0^{2\pi}n_i^T R_1 n_j\,\dd t/s$, where
$e^2\int_0^{2\pi}s\sin^2 t\,\dd t=\pi e^2$,
$\int_0^{2\pi}s^3\,\dd t=\pi(2+3e^2)$, and the mixed integral vanishes by
oddness. Since $D_h$ is independent of $\delta$ and
$(1-e^2)^{-5/2}=(1+e)^{-5/2}h^{-5}$, the eigenvalues of
$P:=h^5\partial_\delta E|_{\delta=0}$ consist of four zeros and two copies of
the spectrum of
\begin{equation}\label{eq:heavy-secular}
 6\pi^2(1+e)^{-5/2}\bigl[\eta A+(2+3\eta)G\bigr],\qquad \eta=e^2.
\end{equation}
At $\eta=1$, we have $\eta A+(2+3\eta)G=A+5G=3B$; at $\eta=0$, since
$-2G(c)=2c+(3+c)L(c)^{-3}\le 2c+(4+2c)L(c)^{-3}=2S(c)$ (as $1+c\ge0$) and each
$C_i\succeq0$, we obtain $2G=\sum(-2G_i)C_i\preceq 2B$. Affine interpolation in
$\eta\in[0,1]$ therefore yields
$\eta A+(2+3\eta)G\preceq(2+\eta)B$ in quadratic form, so by Step~2 the matrix
$P$ has a negative real eigenvalue $-d_0$ uniformly bounded away from zero and
infinity across $\mathcal T\times[0,1)$.

For $\delta>0$, put $P_\delta=h^5 E/\delta$. By Taylor's remainder and
\eqref{eq:heavy-duhamel}, $\|P_\delta-P\|\le C\delta L^2 e^{C\delta L}$, while
$\|P\|=O(L)$ and the eigenvalues of $P$ are uniformly bounded. Along any
sequence with $\delta L^5\to0$, expanding principal $k$-minors shows that the
first four nonleading coefficients of the monic characteristic polynomials of
$P_\delta$ and $P$ differ by $O(\delta L^{k+1})=o(1)$ ($k\le4$). Because the
physical return is symplectic in the relative kinetic form, the characteristic
polynomial of $P_\delta$ is the square of a monic quartic $q_\delta$, as is
that of $P$ (say $q_0^2$). Since the recursive square-root formulas determine
the coefficients of $q_\delta$ continuously from the first four coefficients of
$P_\delta$, we obtain $q_\delta-q_0\to0$ coefficientwise. Spectral stability
would force every root of $q_\delta$ to be real and nonnegative (as
$2-\lambda-\lambda^{-1}=2-2\cos\theta\ge0$ on $|\lambda|=1$), giving
$|q_\delta(-d_0)|\ge d_0^4>0$ and contradicting $q_0(-d_0)=0$. Thus no
spectrally stable sequence can satisfy $\delta L^5\to0$.

\emph{Step 4: Exceptional near-collision scale ($h^a=o(\delta^N)$ for all $a,N>0$).}
It remains to exclude stable sequences with $\delta\to0$ and
$\delta L^5\ge c>0$, along which $h^a/\delta^N\to0$ for every $a,N>0$. Let
$r_1\ge r_2$ be the two high eigenvalues of $R$ near $3$, with
$\kappa_i=\sqrt{1/4+2r_i}\in[2.49,2.51]$ and $p_i=1/2+\kappa_i\in[2.99,3.01]$.
The corresponding spectral subspace of $R$ is an $O(\delta)$-graph over the
radial coordinates on which the induced matrix is $3I_2+\delta A+O(\delta^2)$.
On the compact positive-weight subset $\mathcal T\setminus\mathcal U_\partial$
of Step~2, the exact relative kinetic metric divided by $\delta$ is uniformly
positive definite, so we pick high right columns $v_1,v_2$ orthonormal in this
metric together with their metric duals $l_1,l_2$, which stay uniformly bounded
even across eigenvalue ties $r_1=r_2$. On the boundary neighborhood
$\mathcal U_\partial$ (as well as on the strip $|\det B|\le c_1$), Step~2
provides the uniform spectral gap $g_A\ge0.0275$, separating the eigenvalues of
$3I_2+\delta A+O(\delta^2)$ uniformly at scale $\delta$; the associated
spectral projections therefore remain uniformly bounded in the fixed Euclidean
quotient frame, again yielding uniformly bounded dual pairs $(v_i,l_i)$
satisfying $l_i^Tv_j=\delta_{ij}$ with no inverse mass weights.

Let $F_\sigma$ ($\sigma=\pm$) propagate balanced initial data
$(\sqrt h X,U/\sqrt h)$ at $t=0$ to ordinary phase $(Y,Y')$ at $t=\pi$ for
$y''+2\sigma Jy'=Ry/s$, and let $F_{*,-}$ be the negative-sign propagation for
the transpose stiffness $R^T$. Putting $T=\diag(I_4,-I_4)$ and
$\Omega_{\sigma,h}=\bigl(\begin{smallmatrix}2h\sigma J&I\\-I&0\end{smallmatrix}\bigr)$,
bilinear conservation between the ordinary and transpose equations gives the
metric-free return identity
\begin{equation}\label{eq:heavy-transpose-return}
 M_c=T F_-^{-1}T F_+
    =T\Omega_{-,h}^{-1}F_{*,-}^T\Omega_- T F_+.
\end{equation}
To obtain a uniform two-mode expansion of $F_+$ and $F_{*,-}$, pass to Euler
variables $u=(y,ty')$. At $e=1$, the equation $tu'=(H_{\mathcal R}+B(t))u$
($\mathcal R\in\{R,R^T\}$, $\|B(t)\|\le Ct$) splits uniformly into the high
block (with eigenvalues $p_1,p_2,1-p_2,1-p_1$ and uniformly bounded spectral
projections from the choice of $(v_i,l_i)$ above) and the complementary low
block (whose eigenvalues lie in $[-0.1,1.1]$). Because $|p_1-p_2|\le0.02<1/2$,
the Volterra operator
$(\mathcal V u)(t)=t^{p_i}d_i+\int_0^t(t/b)^{H_{\mathcal R}}B(b)u(b)\,\dd b/b$
($d_i=(v_i,p_iv_i)$ for $\mathcal R=R$, and $(l_i,p_il_i)$ for $\mathcal R=R^T$)
satisfies
$\|\int_0^t(t/b)^{H_{\mathcal R}}B(b)u(b)\,\dd b/b\|\le Ct^{p_i+1}/(1-(p_1-p_2))$
in the norm $\sup_{(0,t_0]}t^{-p_i}\|u(t)\|$ and is therefore a uniform
contraction for small $t_0>0$. Its fixed points define the canonical collision
columns $Y_{+,i}$ and $Y_{*,-,j}$ satisfying $\|u(t)-t^{p_i}d_i\|=O(t^{p_i+1})$
(preventing any admixture of the faster-growing solution into the slower one);
at $t=\pi$, they differ by $O(\delta)$ from the unperturbed radial columns
\[
 y_\sigma^0(v,t)=2(1-\cos t)\sin t\,v-2\sigma(1-\cos t)^2Jv\qquad(\sigma=\pm1),
\]
for which the reflection of $y_-^0$ across $\pi$ equals $-y_+^0$.

On the inner scale $z=t/h$ with $y(t)=\sqrt h\,w(z)$, the exact equation
$w''+2h\sigma Jw'=\mathcal Rw/[1+z^2/2+O(h^2z^2+h^2z^4)]$ differs on $[0,1]$ from the limiting
equation $w_0''=\mathcal Rw_0/(1+z^2/2)$ by an $O(h)$ perturbation (including
$2h\sigma Jw'$), so ordinary finite-interval Duhamel yields an $O(h)$ data
error at $z=1$ (dominated after propagation by the matching error below). In
Euler variables $(w,zw')$ on $[1,z_m]$, where $z_m=h^{-1/2}$ ($t_m=\sqrt h$),
the perturbation has norm $O(hz+h^2z^2)$. Along the high eigendirections, the
scalar solutions of $f''=r_i f/(1+z^2/2)$ from $(1,0)$ and $(0,1)$ have
continuous, strictly positive leading coefficients $c(r_i),d(r_i)$ of $z^{p_i}$
with remainder $O(z^{p_i-2})$, while the low block has Euler propagator bounded
by $C(z/z')^{1.2}$ without dividing by any low eigenvalue gap. Together with
the bounded high projections, this yields the uniform inner Euler propagator
bound $C(z/z')^{p_1}$ on $1\le z'\le z\le z_m$. Integrating the
$O(hz+h^2z^2)$ inner perturbation by Duhamel's formula against
$(z_m/z)^{p_1}z^{p_1}\dd z/z$ costs $O(z_m^{p_1}(hz_m+h^2z_m^2))=O(z_m^{p_1}h^{1/2})$,
and the $O(h)$ data error at $z=1$ together with the subleading high and low
terms at $z_m$ cost $O(z_m^{p_1}h+z_m^{p_1-2}+z_m^{1.2})=O(z_m^{p_1}h^{1/2})$.
Restoring $\sqrt h\,z_m^{p_i}=h^{-\kappa_i}t_m^{p_i}$ gives the matching-point
Euler data
\[
 u(t_m)=\sum_{i=1}^2 h^{-\kappa_i}t_m^{p_i}d_i(b_i\cdot(X,U))
       +O(h^{-\kappa_1+1/2}t_m^{p_1}),
\]
with $b_i=(c(r_i)l_i^T,d(r_i)l_i^T)$. On the outer interval $[t_m,\pi]$, the
finite-$e$ Euler equation differs from the $e=1$ equation by $O(h^2/t^2)$ and
both propagators obey $C(t/t')^{p_1}$ by the same bounded high-projection and
low-cluster Gronwall estimate. Propagating the matching error to $t=\pi$
multiplies by $O(t_m^{-p_1})$, replacing $t_m^{p_i}d_i$ by $Y_{+,i}(t_m)$ costs
$O(h^{-\kappa_i}t_m^{1+p_i-p_1})=O(h^{-\kappa_1+1/2+(\kappa_1-\kappa_i)/2})=O(h^{-\kappa_1+1/2})$,
and Duhamel integration of $O(h^2/t^2)$ against $(\pi/t)^{p_1}t^{p_i}\dd t/t$
costs $O(h^{-\kappa_i}h^2 t_m^{-2-(p_1-p_2)})=O(h^{-\kappa_1+1/2})$. The
identical estimate holds for $R^T$ with $b_{*,j}=(c(r_j)v_j^T,d(r_j)v_j^T)$.
Since $\kappa_1\le2.51$ gives $h^{-\kappa_1+1/2}=O(h^{-2.05})$, we obtain the
uniform simultaneous expansions
\begin{equation}\label{eq:heavy-two-mode}
 F_+=\sum_{i=1}^2 h^{-\kappa_i}Y_{+,i}(\pi)b_i+O(h^{-2.05}),\qquad
 F_{*,-}=\sum_{j=1}^2 h^{-\kappa_j}Y_{*,-,j}(\pi)b_{*,j}+O(h^{-2.05}),
\end{equation}
holding across $\mathcal T$ even along eigenvalue ties $\kappa_1=\kappa_2$.

Define the connection pairing $C_{ji}=Y_{*,-,j}(\pi)^T\Omega_- T Y_{+,i}(\pi)$.
Reflecting $Y_{*,-,j}$ across $\pi$ produces a transpose positive-sign solution
$Z_j(t)$ with $C_{ji}=-\mathcal W(Z_j,Y_{+,i})(\pi)$. To isolate the
$O(\delta^2)$ remainder uniformly across ties, we compare $Y_{+,i}$ with the
unperturbed radial column $Y_i^0=y_+^0(v_i^r,t)$ (where $v_i^r$ is the radial
projection of $v_i$) by subtracting their Volterra equations on $(0,t_0]$ in
the $t^{-2.9}$-weighted norm. Because the leading-power difference
$t^{p_i}d_i-t^3d_i^0$ has norm $O(\delta t^{2.99}|\log t|)$ and $2.9+1>p_1$, the
uniform contraction yields $\|u_i(t)-u_i^0(t)\|\le C\delta t^{2.9}$ on
$(0,\pi]$, and analogously for $Z_j$ against $Z_j^0=-y_+^0(l_j^r,t)$ on
$[\pi,2\pi)$ in reflected Euler variables. Expanding at $t=\pi$ gives
$\mathcal W(Z_j,Y_{+,i})(\pi)=\mathcal W(Z_j^0,Y_{+,i})(\pi)+\mathcal W(Z_j,Y_i^0)(\pi)-\mathcal W(Z_j^0,Y_i^0)(\pi)+\mathcal W(Z_j-Z_j^0,Y_{+,i}-Y_i^0)(\pi)$,
where $\mathcal W(Z_j^0,Y_i^0)\equiv0$ by endpoint decay and the final difference
pairing is $O(\delta^2)$. Integrating $\frac{\dd}{\dd t}\mathcal W(Z_j^0,Y_{+,i})$
over $[0,\pi]$ and $\frac{\dd}{\dd t}\mathcal W(Z_j,Y_i^0)$ over $[\pi,2\pi]$
(by vanishing at $t=0$ and $t=2\pi$, with $Y_{+,i}=Y_i^0+O(\delta)$ and
$Z_j=Z_j^0+O(\delta)$) yields
\begin{equation}\label{eq:heavy-C-var}
 C_{ji}=\delta\int_0^{2\pi}y_+^0(l_j^r,t)^T R_1 y_+^0(v_i^r,t)\,\frac{\dd t}{1-\cos t}+O(\delta^2)
       =12\pi\delta\,(l_j^r)^T B v_i^r+O(\delta^2),
\end{equation}
using $\int_0^{2\pi}4(1-\cos t)\sin^2 t\,\dd t=4\pi$,
$\int_0^{2\pi}4(1-\cos t)^3\,\dd t=20\pi$, and $A+5G=3B$ (with signs
canceling from $-Z_j^0$ and the Wronskian conversion). Substituting
\eqref{eq:heavy-two-mode} into \eqref{eq:heavy-transpose-return} and noting
that $K_{ij}=b_i T\Omega_{-,h}^{-1}b_{*,j}^T=-2c(r_i)d(r_i)\delta_{ij}+O(h)$
produces the uniform trace formulas
\begin{equation}\label{eq:heavy-traces}
 \begin{aligned}
  \tr M_c&=-\sum_{i=1}^2 2c(r_i)d(r_i)h^{-2\kappa_i}C_{ii}+h^{-2\kappa_1}O(h^{1/4}),\\
  \tr(\wedge^2 M_c)&=h^{-2(\kappa_1+\kappa_2)}\bigl[4c(r_1)d(r_1)c(r_2)d(r_2)\det C+O(h^{1/4})\bigr].
 \end{aligned}
\end{equation}
Along a putative spectrally stable sequence with $h^a=o(\delta^N)$, pass to a
limiting angle triple in $\mathcal T$. If $|\det B|\ge c_1$, then
$|\det C|\ge c\delta^2$ by \eqref{eq:heavy-C-var}, so $|\tr(\wedge^2 M_c)|\to\infty$,
contradicting the unit-circle bound $|\tr(\wedge^2 M_c)|\le\binom82=28$. If
instead $|\det B|<c_1$, then Step~2 gives $g_A\ge0.0275$ and
\eqref{eq:heavy-diag-margin}, so the ordered spectral projections of
$3I_2+\delta A+O(\delta^2)$ agree with those of $A$ to $O(\delta)$ and
$(l_i^r)^TBv_i^r=D_{ii}+O(\delta)$. Since $c(r_i)d(r_i)=c(3)d(3)+o(1)>0$,
it follows from \eqref{eq:heavy-diag-margin} and \eqref{eq:heavy-C-var} that
$2c(r_1)d(r_1)|C_{11}|-2c(r_2)d(r_2)|C_{22}|\ge c\delta>0$. Because
$h^{2(\kappa_1-\kappa_2)}\le1$, the triangle inequality in the first formula of
\eqref{eq:heavy-traces} forces $|\tr M_c|\to\infty$, contradicting
$|\tr M_c|\le8$. Hence no spectrally stable sequence can occur in the
near-collision regime either, completing the proof of Theorem~B. \hfill$\square$

\begin{remark}[Limits of odd-index criteria]\label{rem:parity-limits}
Odd negative index cannot exclude stability across the entire strictly concave
domain, even in the heavy-interior-mass regime $m_0\uparrow1$ of Theorem~B.
Starting at the limit $d_i=1$ with $a=1$, $\cos\theta_{13}=\cos\theta_{23}=-1/3$,
and $\cos\theta_{12}=-7/9$, one has
$b=[1-(3/8)^{3/2}]/[1-(9/32)^{3/2}]\approx 0.9054<0.92$ and $k_{ij}<0$ for all
three outer pairs. Increasing $\rho>0$ slightly at fixed $(a,b)$ and perturbing
$a<1$ yields reflection-free positive-mass strictly concave central
configurations arbitrarily close to $m_0=1$ with $g\le\rho<2$, $B_0\prec0$ on
the complement of rotation, and hence $n_-(R_{\mathrm{ess}})=2$ and
$\det R_{\mathrm{ess}}>0$. Likewise, strictly concave configurations with
positive-definite stiffness $R_{\mathrm{ess}}\succ0$ (so
$n_-(R_{\mathrm{ess}})=0$) can still be spectrally unstable across all
$0\le e<1$: for each $e\in[0,1)$, the centered equilateral configurations with
$0<m<m_c(e)$ in Section~\ref{sec:equilateral} (and in particular every fixed
mass $0<m\le1/5$ uniformly in $0\le e<1$) satisfy $R_{\mathrm{ess}}\succ0$ yet
are completely hyperbolic.
\end{remark}

\section{Uniform elliptic instability on the reflection locus}
\label{sec:kite}

We now specialize to the reflection locus of strictly concave axisymmetric
four-body kites and prove Theorem~C(1). In the general concave coordinates of
Section~\ref{subsec:concave-coords}, this locus consists of the reflection
faces $a=1$ (two equal closer outer bodies) and $b=1$ (two equal farther outer
bodies), together with their join $a=b=1$. To exploit reflection symmetry
directly, throughout this section (and Appendix~\ref{app:kite-circ}) we switch
to the standard axisymmetric normalization: place the two equal outer wing
masses of mass $1$ at $(0,\pm1)$, the inner axial mass $m>0$ at $(x,0)$, and
the outer axial mass $n>0$ at $(b,0)$ with $0<x<b$ (reusing the letter $b$
locally for the outer axial coordinate; the normalized interior mass of
Section~\ref{sec:concave-setup} and Theorem~B is $m_0=m/(m+n+2)$, and
normalizing both total mass and multiplier to $1$ rescales lengths by
$(\nu/(2+m+n))^{1/3}$). Let $k=\sqrt3$,
$r=\sqrt{1+x^2}$, $h=\sqrt{1+b^2}$, and $d=b-x$. The two axial force balances read
\begin{equation}\label{eq:kite-masses}
 m(1-d^3/r^3)=2bd^2(1/8-h^{-3}),\qquad
 n(1-d^3/h^3)=2xd^2(r^{-3}-1/8),
\end{equation}
with central configuration multiplier $\nu=m/r^3+n/h^3+1/4$. Since $h>d$, the
second equation forces $0<x<k$, while the first places $b$ strictly between $k$
and $x+r$ whenever $x\ne1/k$; every physical branch therefore lies in the chart
\begin{equation}\label{eq:kite-chart}
 x=kf,\qquad b=k+t(x+r-k),\qquad 0<f,t<1.
\end{equation}
At $x=1/k$ (the centered equilateral join), canceling the common factor
$x+r-k$ gives $m=t/[2k(1-t)]$ and $n=1$. The corner $f>1/3$, $d\le1/8$ is
covered separately by $x=k-dy$, $b=k+d(1-y)$ for $0\le d\le1/8$, $0\le y\le1$.
In mass-orthonormal reflection coordinates with involution $Q=\diag(I_2,-I_2)$
anticommuting with $J=\bigl(\begin{smallmatrix}0&I_2\\-I_2&0\end{smallmatrix}\bigr)$,
the essential stiffness block-diagonalizes as $R=\diag(R_+,R_-)$ (also written
$\diag(A,B)$).

\subsection{Negative shape determinant on the outer strips}
\label{subsec:kite-outer}

\begin{proposition}[Negative shape determinant at small outer mass and on the outer chart]\label{prop:kite-outer}
For every strictly concave axisymmetric four-body central configuration in the
chart \eqref{eq:kite-chart} satisfying
\[
 0<n\le\frac14,\qquad\text{or}\qquad 0<x\le\frac14,\qquad\text{or}\qquad 1\le x<\sqrt3,
\]
one has $\det R<0$, so the essential return admits a positive real multiplier
greater than one for every $0\le e<1$. In particular, this holds throughout the
chart strips $0<f\le1/(4\sqrt3)$ (including $0<f\le1/8$) and
$1/\sqrt3\le f<1$ (including $5/8\le f<1$ and the entire corner chart
$0<b-x\le1/8$, $f>1/3$).
\end{proposition}
\begin{proof}
Work in the chart \eqref{eq:kite-chart} with $s=b-x$, $k=\sqrt3$, and fixed
$m$, using the elementary rational bounds $12/7<k<7/4$. The two axial balances
are $E_1=E_2=0$, where
\[
 E_1=2b(h^{-3}-1/8)-m(s/r^3-s^{-2}),\qquad
 E_2=2x(r^{-3}-1/8)-n(s^{-2}-s/h^3).
\]
At fixed $x$, the outer mass $N(x,b)=2x(r^{-3}-1/8)s^2/[1-(s/h)^3]$ increases
strictly with $b$ because both $s^2$ and $s/h$ increase strictly, the latter
since $\partial_b(s/h)=(1+bx)/h^3>0$.

We first verify that $0<n\le1/4$ forces the configuration into one of the two
outer regions $0<x\le1/4$ or $1\le x<k$. On $1/4\le x\le1/k$ we have
$s\ge r$, $r^2\le4/3$, and $1-(s/h)^3<1$, whence
\[
 n=N(x,b)>x(2/r-r^2/4)\ge x(k-1/3)>1/4,
\]
since $k-1/3>12/7-1/3>1$. On $1/k<x\le1$, monotonicity in $b$ gives
$n=N(x,b)>N(x,k)$; at $b=k$ we have $s=k-x<2x$ (as $3x>k$), so every term of
\[
 \partial_x\log N(x,b)
 =\frac1x-\frac{3x}{r^2(1-r^3/8)}-\frac2s-\frac{3s^2}{h^3-s^3}
\]
is negative (as $1/x-2/s<0$), showing that $N(x,k)$ decreases strictly in $x$.
Since $s^2/(1-s^3/8)$ increases on $(0,2)$, evaluating at $x=1$, $b=k$ with
$k-1>8/11$ (as $(19/11)^2=361/121<3$) and $1/\sqrt2>7/10$ yields
\[
 n>N(1,k)>\frac{(9/20)(8/11)^2}{1-(8/11)^3/8}
  =\frac{6336}{4\cdot6335}>\frac14.
\]
It therefore suffices to prove $\det R<0$ on the two outer regions
$0<x\le1/4$ and $1\le x<k$ without any mass restriction.

Let $A$ and $B$ denote the even and odd essential stiffness blocks. For the even
block, subtracting the wing-midpoint acceleration from the axial accelerations
and subtracting $x,b$ times the acceleration of the wing half-height yields the
two reduced acceleration components $(-E_2,-E_1)$, whose $(x,b)$-derivative at
fixed masses equals the quotient stiffness up to the positive factor $1/\nu$.
Throughout both outer regions we have $b>1$ and $0<s<b<h$, so
$s^{-2}-s/h^3>0$ and
\[
 E_{1,b}=2[(1-2b^2)/h^5-1/8]-m(r^{-3}+2s^{-3})<0.
\]
Hence the local fixed-$m$ graph $b=b_m(x)$ exists; writing
$E_2=(s^{-2}-s/h^3)(N-n)$, the determinant of this derivative equals
\[
 E_{1,b}(s^{-2}-s/h^3)\,\frac{d}{dx}N(x,b_m(x)).
\]
For the odd block, set
\[
 a=br^2(1-r^3/8)/(3s),\qquad c=xh^2(h^3-s^3)/(3s^4),\qquad \eta=ms/(2b).
\]
We claim that $\det B$ carries the sign of $1-a+\eta(1-c)$. Ordering the bodies
as wing, wing, inner, outer gives the affine dependence $D=(s/2,s/2,-b,x)$;
writing $M$ for the total mass, the symmetric stress matrix with off-diagonal
weights $m_im_j(r_{ij}^{-3}-\nu/M)$ and zero row sums annihilates both
coordinate vectors by force balance, so its image lies in $\operatorname{span}(D)$
and those off-diagonal entries equal $\sigma D_iD_j$. Dividing by the masses
and subtracting the wing--wing identity from the wing--inner identity (and
likewise the wing--outer from the inner--outer identity) gives
\[
 -\sigma=\frac{2m(r^{-3}-1/8)}{sb(1+\eta)}
 =\frac{mn(s^{-3}-h^{-3})}{bx(1+\eta)}.
\]
Modulo translation and infinitesimal rotation, taking an odd displacement that
fixes both wings and shifts the axial bodies vertically by $u$ and $w$ gives
the augmented Newton Hessian $6mu^2/r^5+6nw^2/h^5+\sigma(-bu+xw)^2$ (where
the first two terms are squared edge-direction projections and the rank-one
term uses $\sum D_i=0$), whose determinant carries the claimed sign. Note also
the elementary identity
\begin{equation}\label{eq:kite-cubic-factor}
 \frac{h^3-s^3}{h^2-s^2}=\frac34(h+s)+\frac{(h-s)^2}{4(h+s)}.
\end{equation}

\emph{Left region ($0<x\le1/4$).}
Here $x+r<b<k$, so $1<r<s<k$ and $h<2$. We have
$E_{1,x}=m(r^{-3}+3sxr^{-5}+2s^{-3})>0$, whence $b_m'=-E_{1,x}/E_{1,b}>0$ and
$N_b>0$. To show $N_x>0$ at fixed $b$, set $q=x/r$, $w=s/r\in(1,k)$, and
$h^2-s^2=r^2+2xs=r^2(1+2qw)$. Because $(h/s)^2>1+s^{-2}>4/3>(8/7)^2$,
\eqref{eq:kite-cubic-factor} yields $(h^3-s^3)/(h^2-s^2)>(45/28)s$, and hence
\[
 \frac{2x}{s}+\frac{3xs^2}{h^3-s^3}
 <\frac{2q}{w}+\frac{28}{15}\frac{qw}{1+2qw}.
\]
Here $q^2\le1/17<(9/37)^2$, so replacing $q$ by $Q=9/37$ increases the right
side. For $1\le w<k$ we have $(1-2Q)w<(19/37)(7/4)<1$, hence $w<1+2Qw$, so the
$w$-derivative $-2Q/w^2+(28Q/15)/(1+2Qw)^2$ is negative and the expression is
maximized at $w=1$. Since $r^6\le(17/16)^3<(8/7)^2$ gives $r^3<8/7$ and
$3q^2/(1-r^3/8)<7/34$, evaluating at $(Q,1)$ yields
\[
 x\,\partial_x\log N
 =1-\frac{3q^2}{1-r^3/8}-\frac{2x}{s}-\frac{3xs^2}{h^3-s^3}
 >1-\frac7{34}-\frac{18}{37}-\frac{84}{275}
 =\frac{753}{345950}>0.
\]
Thus $dN/dx=N_x+N_bb_m'>0$, giving $\det A<0$. For the odd block,
$b/s=1+x/s<1+x$ gives $a<(5/4)(17/16)/3<1$; moreover,
$(h/s)^2=1+r^2/s^2+2x/s<2+2x/r<5/2$, so $(5/2)^3<16$ yields $(h/s)^3<4$ and
therefore $c=xh^2[(h/s)^3-1]/(3s)<(1/4)\cdot4\cdot3/3=1$. Hence
$1-a+\eta(1-c)>0$, giving $\det B>0$.

\emph{Right region ($1\le x<k$).}
Here $k<b<x+r$, so $h>2$ and $0<s<r<2$. Setting $v=s/r\in(0,1)$ yields
\[
 N=\frac{v^2x(2/r-r^2/4)}{1-[v/(1+2vx/r+v^2)^{1/2}]^3},\qquad
 m=2b(1/8-h^{-3})r^2\frac{v^2}{1-v^3}.
\]
At fixed $v$, $N$ decreases strictly in $x$ because the positive factor
$x(2/r-r^2/4)$ has derivative $2/r^3-(1+3x^2)/4\le1/\sqrt2-1<0$ while $x/r$
increases; at fixed $x$, $N$ increases strictly in $v$ because the derivative
of $v(1+2qv+v^2)^{-1/2}$ is $(1+qv)(1+2qv+v^2)^{-3/2}>0$ (with $q=x/r$).
Moreover $b=x+vr$ increases strictly in both $x$ and $v$, so both positive
factors in $b(1/8-h^{-3})$ increase with $b$, $r^2$ increases with $x$, and
$v^2/(1-v^3)$ increases with $v$, giving $m_x,m_v>0$. Hence at fixed $m$ we
obtain $dv/dx=-m_x/m_v<0$, so $dN/dx<0$ and $\det A>0$.

For the odd block, \eqref{eq:kite-cubic-factor} gives $h^3-s^3\ge(3/2)s(h^2-s^2)$,
and since $x\ge1$, $h^2> (1+s)^2$, and $h^2-s^2=1+x^2+2xs\ge2(1+s)$, we obtain
\[
 c\ge\frac{xh^2(1+x^2+2xs)}{2s^3}\ge\frac{(1+s)^3}{s^3}>1.
\]
From the first axial balance we have
$\eta=s^3(1/8-h^{-3})/(1-v^3)>s^3(1/8-h^{-3})$; multiplying by $c-1>0$ yields
\[
 3s[a-1+\eta(c-1)]>br^2(1-r^3/8)-3s+(h^3-8)H/8,
 \qquad H=xh^2[1-(s/h)^3]-3s(s/h)^3.
\]
If $s\le1$, then $s/h<1/2$ gives $H>4(7/8)-3/8=25/8$. If $1\le s<2$, then
$h>1+s$ gives $s/h<s/(1+s)\le2/3$ and
\[
 H>\frac{19[1+(1+s)^2]-24s}{27}=\frac{38+14s+19s^2}{27}\ge\frac{71}{27}.
\]
Both bounds exceed $4/k$ (as $4/k<7/3=63/27$). Putting $d=k-x>0$ and
$z=b-k=s-d>0$, convexity of $(1+b^2)^{3/2}$ gives $(h^3-8)/8\ge3kz/4$ via its
tangent at $b=k$, so $(h^3-8)H/8>3z$. Since $b>k$ and $s-z=d$, it remains to
verify $kr^2(1-r^3/8)>3d$. Writing $F(r)=r+4/(r+2)$, the ratio
\[
 \frac{kr^2(1-r^3/8)}{d}=\frac{kr^2(k+x)F(r)}{8}
\]
increases strictly in $x$ because $F'(r)=1-4/(r+2)^2>0$; at $x=1$ the
difference before division equals $3-k-\sqrt6/2>0$ (using $k<7/4$ and
$\sqrt6<5/2$). Hence $a-1+\eta(c-1)>0$, forcing $\det B<0$.

In both outer regions $\det A$ and $\det B$ have opposite signs, so $\det R<0$,
and the periodic parity theorem \cite[Theorem~A]{HWmultiplicity} yields a
positive real multiplier greater than one for every $0\le e<1$, including at
periodic resonances. Finally, in the corner chart $0<b-x\le1/8$, $f>1/3$, we
have $b>k$ and hence $x=b-(b-x)>k-1/8>1$, placing the entire corner chart
inside the right region.
\end{proof}

\subsection{Asymptotic regimes at extreme inner mass}
\label{subsec:kite-extremes}

Proposition~\ref{prop:kite-outer} settles all eccentricities $0\le e<1$ outside
the middle strip $1/4<x<1$. To compactify the mass parameter $m$ on this strip,
we combine a purely analytic small-inner-mass bound with Theorem~B for large
inner mass.

\begin{proposition}[Uniform instability at small inner mass]\label{prop:kite-small-inner}
There exist $m_->0$ and $g_0>0$, independent of $n$ and the configuration
branch, such that every strictly concave axisymmetric four-body central
configuration with $0<m\le m_-$ has an essential Floquet multiplier of modulus
strictly greater than one for every $0\le e<1$ (with at least two multipliers
of modulus at least $1+g_0$ whenever $1/4\le x\le1$, and a positive real
multiplier above one whenever $0<x\le1/4$ or $1\le x<\sqrt3$).
\end{proposition}

\begin{proof}
By Proposition~\ref{prop:kite-outer}, every configuration with
$0<x\le1/4$ or $1\le x<k$ already admits a positive real multiplier greater
than one for every $0\le e<1$. It therefore suffices to treat the compact
middle strip $1/4\le x\le1$. We first describe all limiting configurations as
$m\downarrow0$ on $[1/4,1]$ and establish a uniform near-collision bound, then
cover the complementary compact eccentricity range.

\emph{Step 1: Compactification and limiting shape blocks.}
Writing $h_b=\sqrt{1+b^2}$, the axial force balance of Section~\ref{sec:kite} reads
\[
 m(1-d^3/r^3)=2bd^2(1/8-h_b^{-3}),\qquad
 n(1-d^3/h_b^3)=2xd^2(r^{-3}-1/8),
\]
with $1/4\le x\le1$ and $b$ lying between $k$ and $x+r$. Thus $d=b-x\ge\min(r,k-x)\ge k-1>7/10$, so all pairwise distances remain uniformly bounded away from zero. Along any sequence with $m\downarrow0$, passing to a subsequence gives $x\to x_*\in[1/4,1]$, and the first balance forces $h_b\to2$, hence $b\to k$ and $d\to d_*=k-x_*$. Writing $x$ for $x_*$ and $d=k-x$, the limiting outer mass satisfies
\[
 n_*=\frac{2xd^2(r^{-3}-1/8)}{1-d^3/8}\in(0,4),
\]
where positivity is immediate from $x\in[1/4,1]$ and $r^3<8$, and the upper bound follows from $\max_{[0,k]}x(k-x)^2=4k/9$ and $(7k/9)/(1-3k/8)<4$. Since $4(1+2n_*)-(2+n_*)^2=n_*(4-n_*)>0$ and $(2+n_*)^2-3(1+2n_*)=(n_*-1)^2\ge0$, the outer equilateral Lagrange mass parameter $\beta=27(1+2n_*)/(2+n_*)^2$ satisfies $\beta\in(27/4,9]$.

For positive masses, pass to Cartesian mass-isometric coordinates
$Y_i=\sqrt{m_i}\,y_i$. Each edge $ij$ contributes
$\nu^{-1}\bigl(\begin{smallmatrix}m_j&-\sqrt{m_im_j}\\-\sqrt{m_im_j}&m_i\end{smallmatrix}\bigr)\otimes T(q_i-q_j)$
to $R=I+\nu^{-1}\mathcal M^{-1/2}D^2U\,\mathcal M^{-1/2}$, where
$T(v)=(3vv^T/|v|^2-I)/|v|^3$, and the simultaneous planar gyroscope is the
fixed skew structure $J$. Because all edges stay uniformly bounded away from
zero, $\nu\to(2+n_*)/8$, the off-diagonal mass-isometric couplings of the test
body vanish, and every subsequential limit of the essential stiffness $R$ in a
$J$-adapted orthonormal frame splits orthogonally into the outer equilateral
Lagrange block $L$ (with mass parameter $\beta\in(27/4,9]$, whose eigenvalues
sum to $3$ and lie in $(3/4,9/4)$) and the diagonal test-particle block
$\diag(A,B)$, where with $u=n_*/d^3=2x(r^{-3}-1/8)/[d(1-d^3/8)]$,
\[
 A=1+\frac{2(2x^2-1)r^{-5}+2u}{\nu},\qquad
 B=1+\frac{2(2-x^2)r^{-5}-u}{\nu}.
\]

\emph{Step 2: Nonvanishing exterior pairings and uniform near-collision escape.}
At every limiting shape in $[1/4,1]$, we have
$A+B-3=[2(r^{-3}-1/8)+u(1-d^3/8)]/\nu>0$. Moreover, we prove purely
analytically that $A+B>6$ throughout $[1/4,1]$, so $\min(A,B)\le0$ forces
$\max(A,B)\ge A+B>6$. Put
\[
 \tau=\frac{d^3}{8},\qquad F(r)=r+\frac{4}{r+2},\qquad
 W=\frac{x(k+x)F(r)}{4}.
\]
Because $8-r^3=(4-r^2)F(r)=d(k+x)F(r)$, we have
$u=W/[r^3(1-\tau)]$ and $\nu=\tfrac14+\tau u$, where
$12/7<k<26/15<7/4$ by squaring and $F'(r)=1-4/(r+2)^2>0$. Adding the formulas for $A$ and $B$ yields
\[
 r^3\nu(A+B-6)=2-r^3+WQ,\qquad Q=\frac{1-4\tau}{1-\tau}=4-\frac{3}{1-\tau}.
\]
On $[1/4,1/2]$, convexity of $4\tau-1$ and its endpoint bounds (using $k<7/4$)
give $4\tau-1\le3(1/2-x)$, while $1-\tau>1/2$, $r<9/8$, and
$F(r)<9/8+4/3$ yield $W/x<3/2$; hence
$-WQ\le9x(1/2-x)\le9/16<2-(9/8)^3<2-r^3$. On $[1/2,1]$, put $z=x-1/2$.
Because $\tau$ is convex and $v\mapsto(1-v)^{-1}$ is increasing and convex, $Q$
is concave with endpoint values exceeding $0$ and $3/4$ (using $k<7/4$), so
$Q>3z/2$; monotonicity gives $F(r)\ge F(1)=7/3$ and hence
$W\ge\frac{7}{12}(k+1)x^2>\frac32 x^2$, while concavity and endpoint checks
give $2-r^3>\frac12-3z$. Using $x^2\ge2z$ therefore yields
\[
 2-r^3+WQ>\tfrac12-3z+\tfrac92 z^2=\tfrac12(1-3z)^2\ge0.
\]
This proves $A+B>6$ on $[1/4,1]$.

Work in the collision convention $q_e(t)=1-e\cos t$. For any real diagonal
two-position block with positive stiffnesses $a,b$ satisfying $a+b\ge3$,
concavity of $r\mapsto\kappa(r)=\sqrt{1/4+2r}$ yields
$\kappa(a)+\kappa(b)>\frac12+\sqrt{1/4+6}=3$, so the explicit two-ended zero
loci of \cite[Section~3]{HWasymptotics} exclude a collision Friedrichs kernel, and
\cite[Corollary~9.2]{HWasymptotics} gives a nonzero degree-two pairing $E_2$. This
applies to $L$ at every limit, and to $\diag(A,B)$ whenever $A,B>0$, yielding
$C_4\ne0$ in \cite[Theorem~9.1]{HWasymptotics} with all four stiffnesses positive. When
instead $\min(A,B)\le0$, put $a_s=\max(A,B)>6$ and $b_w=\min(A,B)\le0$, so that
$\Delta=a_s-b_w\ge a_s>6$. The three largest stiffnesses are $a_s$ and the two
eigenvalues of $L$, separated strictly above $b_w$. By
\cite[Proposition~3.1 and Theorem~1.2]{HWasymptotics}, the strongest
pairing of the test block is a nonzero multiple of $c_s(1-p)/c_s(p)$, where
\[
 c_s(1-p)c_s(p)=\bigl[\Delta^2-(a_s+b_w)\bigr]\bigl[\Delta^2-9(a_s+b_w)+18\bigr]
 \ge(a_s^2-a_s)(a_s-3)(a_s-6)>0,
\]
and $c_s(p)>0$, valid even when $b_w\in\{0,-1/8\}$ because only the strongest
column is formed. In the orthogonal direct sum, the degree-three pairing
factors as $E_2(L)E_1(\text{test})\ne0$, and all three inner Gamma factors are
nonzero because the three selected stiffnesses are positive, giving $C_3\ne0$.

The strict top-group separation (for $k=3$), positivity of the selected
stiffnesses, and $C_k\ne0$ ($k\in\{3,4\}$) persist on a small closed
neighborhood of each limiting four-position matrix. By compactness of the
limiting matrix set, finitely many such neighborhoods cover all physical
configurations in $[1/4,1]$ with $0<m\le m_1$, and \cite[Theorem~9.1]{HWasymptotics} gives
uniform constants $c>0$ and $e_0<1$ such that
$|\mu_3(e)|\ge c(1-e)^{-1/2}\ge2$ for all $e_0<e<1$ and $0<m\le m_1$ (after
increasing $e_0$ if needed).

\emph{Step 3: Compact eccentricity range $[0,e_0]$.}
To avoid metric degeneracy at $m=0$, write the full $8$-position variational
equation in unweighted Cartesian coordinates,
$y''+2Jy'=(I+\nu^{-1}Dg)y/(1+e\cos t)$. Along any sequence $m_j\downarrow0$,
$x_j\in[1/4,1]$, and $e_j\in[0,e_0]$ with convergent shapes and $e_j\to e_*$,
every coefficient matrix converges uniformly over one period, and the three
outer bodies form a closed subsystem whose $4$-dimensional essential block is
the Lagrange system at $\beta\in[27/4,9]$. Its last unit-circle boundary
is at most $b_-(e)=5+e^2-2\sqrt{2(1-e^2)(2+e^2)}<6<27/4$
by \cite[Theorem~1.2]{HWcurves}, so reciprocity gives two
multipliers outside the unit circle. Hence every limiting $16$-state period
matrix has at least two multipliers of modulus strictly greater than $1$, with
a uniform gap $g_1>0$ by compactness. For every positive-mass configuration,
the eight trivial multipliers coming from translations and homographic Kepler
variations equal $+1$, so the two expanding multipliers belong to the
$8$-dimensional essential return. A contradicting sequence $m_j\downarrow0$
with $|\mu_2(e_j)|<1+g_1/2$ would yield a limit whose second largest essential
multiplier modulus is at most $1+g_1/2$, contradicting the uniform lower bound
$1+g_1$. Taking $g_0=\min(g_1/2,1)$ and shrinking $m_-$
completes the proof.
\end{proof}

For large inner mass on the middle strip $1/4\le x\le1$, the axial balance
\eqref{eq:kite-masses} forces $d/r\to1$ as $m\to\infty$, so
$b\to x+r$ and $h\to\sqrt{1+(x+r)^2}>r$ uniformly on $[1/4,1]$. Hence
$1-(d/h)^3$ stays bounded strictly away from zero and
$n=2xd^2(r^{-3}-1/8)/[1-(d/h)^3]$ is uniformly bounded above on $[1/4,1]$.
Consequently, the normalized interior mass $m_0=m/(m+n+2)$ exceeds the uniform
threshold $m_0^*$ of Theorem~B for all $m\ge m_+$ (with $m_+<\infty$
independent of $n$ and the branch), so Theorem~B yields spectral instability
for every $0\le e<1$ whenever $m\ge m_+$.

\subsection{Instability for \texorpdfstring{$0\le e\le 7/8$}{0 <= e <= 7/8} and near collision}
\label{subsec:kite-proof}

By \cite[Theorem~9.1]{HWasymptotics}, any compact family of stiffnesses $R$
whose $j$ largest eigenvalues are positive and separated from the remaining
spectrum (when $j<4$), with nonzero degree-$j$ exterior Green pairing $E_j$,
admits a uniform near-collision escape bound
$|\mu_j(e)|\ge c(1-e)^{-\kappa_j}$ (ties within the selected top group are
permitted); for $R\succ0$, a strictly positive collision Friedrichs form
directly implies $E_4\ne0$ by \cite[Corollary~9.2]{HWasymptotics}.

In common orthonormal reflection coordinates $R=\diag(A,B)$, the even block of
$R+J^TRJ$ is $A+B$. In the normal form of Proposition~\ref{prop:normal-form}
the antilinear parts cancel in this sum, leaving $2H=3I+g\Pi_{\mathcal D}$,
where $\Pi_{\mathcal D}$ denotes the orthogonal projection onto the Dziobek
line; projecting its even part onto the unit direction $w$ of mass-scaled
affine dependence yields the rank-one edge-sum identity of
\cite[Corollary~3.4]{HWmultiplicity}:
\begin{equation}\label{eq:kite-rank-one}
 A+B=3I+gww^T,\qquad \|w\|=1,\quad g>0 .
\end{equation}
To cover the remaining compact interior of the $(x,t)$ kite chart near
collision, we combine four complementary mechanisms: an ordering of the static
singular curves paired with a reduced third exterior pairing $E_3$, finite
Fourier comparisons in the positive-stiffness region
(Appendix~\ref{app:kite-fourier}), a shifted-cone stiffness criterion valid at
all eccentricities, and a complete-hyperbolicity comparison rectangle.

\paragraph{Ordering the static singularities.}
Put $D_M=\det M/\alpha$ for $M=A,B$, with $\alpha=1/\nu$. Throughout
$1/4\le x\le1$, both blocks have positive trace and both $D_M$ decrease
strictly in $t$, with the smaller determinant given by $D_A$ for
$x<1/\sqrt3$ and by $D_B$ for $x>1/\sqrt3$ (agreeing on the equilateral axis).
Indeed, passing to the rational coordinates $(u,z)$ defined by
$u=x+\sqrt{1+x^2}$ and $V=2+u+z(u^2-3)$, where
$2\partial_z t=(1+V^{-2})(u+\sqrt3)>0$, a single coefficient test yields
$\partial_z D_A,\partial_z D_B<0$ and $(D_A-D_B)/(u^2-3)>0$ after
cancellation. Each block therefore has at most one zero on each vertical line,
that zero is transverse, the periodic parity law applies between any two
distinct zeros, and on each singular arm the complementary block is positive
definite.

\paragraph{A third exterior pairing at simple static singularities.}
At a simple static singularity, let $Av=0$ and $Au=au$ with orthonormal $v,u$,
$a>0$, and $B>0$ (interchanging the reflection blocks if necessary). The
constant solution $v$ supplies the first integral $\langle v,y'+2Jy\rangle$,
which vanishes on the three strong endpoint solutions; decomposing $y=zv+x$
with $x\perp v$ gives $z'=2\langle Jv,x\rangle$ and the reduced Dirichlet
operator
\[
 -\partial_\theta^2-2(P_{v^\perp}J)|_{v^\perp}\partial_\theta+
 R|_{v^\perp}/(1-\cos\theta)-4(Jv)(Jv)^T.
\]
Because the three strong powers exceed one while the three complementary
reduced powers are negative, the endpoint strong planes project bijectively
onto its Friedrichs planes: lifting a projected Friedrichs solution by
integrating $z'$ with $z=0$ at the appropriate endpoint leaves only a constant
multiple of $v$ between the two lifts, which pairs to zero on this level and
cancels in the Green form, so invertibility of the reduced operator is
equivalent to $E_3\ne0$.

For the reduced form, work in the real reflection sectors with basis functions
$\cos(j\theta)-\cos((j-1)\theta)$ in even slots and
$\sin(j\theta)-\sin((j-1)\theta)$ in odd slots ($j\ge1$), which become
half-integer Fourier bases after dividing by $\sqrt{1-\cos\theta}$ so that
Parseval assigns one edge to each consecutive difference of coefficients. For
the two-frequency bounds of Appendix~\ref{app:kite-fourier}, the reduced
frequency matrix in the basis $(Jv,Ju,u)$ is
$M_j=\operatorname{diag}(j^2-4,\left(\begin{smallmatrix}j^2&-2j\\-2j&j^2\end{smallmatrix}\right))$,
which is nonnegative for $j\ge2$ with $M_2$ of rank one; for either parity,
the lower and upper finite forms $L$ and $U$ therefore differ by a positive
rank-one update, so by rank-one interlacing the inequality $\det L\,\det U>0$
forces equal negative indices and excludes a kernel of the reduced form via
min--max. To evaluate both determinants along $\det A=0$, set $h=g(w^Tv)^2$
and $j=g(w^Tu)^2$ in the eigenbasis $(v,u)$: by \eqref{eq:kite-rank-one}, $B$
has diagonal entries $3+h$ and $3+j-a$ with squared off-diagonal entry $hj$
(so $a h=3(\operatorname{tr}B-3)-\det B$ and $h+j=\operatorname{tr}(A+B)-6$),
expressing both determinants as polynomials in $a,h,j$ whose coefficient signs
are certified on enclosures of the singular graph.

The same sign test also detects a zero of $E_3$ on each singular arm. Along
$[.285,.290]$ and $[.974,.981]$, the singular graph exists throughout because
the corresponding $D_M$ takes opposite strict signs at $t=.001$ and $t=.1$,
while in the sector with even first component both finite determinants have
signs $(+,-)$ at the endpoints of the left arm and $(-,+)$ on the right. Since
the reduced Dirichlet forms vary continuously on the common $H^1_0$ domain by
Hardy's inequality (choosing a continuous unit kernel vector along each
graph), their negative index changes parity and forces a kernel at an interior
point of each graph.

\paragraph{Covering the compact interior strip.}
On $[1/4,1]\times[0,1]$, the initial shape cover comprises $58$ leaves with
$\det R<0$, $19$ leaves lying in the central or ray strips, and $43$ leaves
carrying a positive block determinant together with $\Delta/\alpha^2>0$
(Appendix~\ref{app:kite-fourier}); on the last group, positive stiffness
implies $E_4\ne0$, opposite determinant signs yield immediate instability, and
all singular points lie on the two arms, while Proposition~\ref{prop:kite-outer}
closes the outer strips and $n\le1/4$. The remaining interior regions split
into three strips:
\begin{itemize}
\item On $[.40,.77]\times[.39,.73]$, $55$ subrectangles are assigned to $26$
exact Fourier comparisons, $8$ direct first pairings, $6$ applications of the
all-eccentricity stiffness criterion below, $13$ negative-determinant cells,
and two rectangles split at $t=.70$ between the Fourier and middle-strip tests.
Seven of the eight first-pairing leaves contain positive-stiffness vertical
segments whose endpoints carry half-line indices $0$ and $1$; since positivity
throughout each segment follows by monotonicity from the upper endpoint, each
segment intersects $E_4=0$ by \cite[Corollary~9.2]{HWasymptotics}.
\item On the two singular-arm strips $[.27,.41]\times(0,.46]$ and
$[.74,1]\times(0,.43]$, each arm is covered by four regular pieces, seven
enclosures with $E_3\ne0$ along the singular graph, one piece inside the
central strip, and one direct $E_1$ rectangle in $(x,\sqrt t)$.
\item On $[.30,.89]\times[.70,.99]$, $29$ rectangles satisfy a static ray
envelope and $23$ have negative determinant, while three panels suffice on
$[.30,.89]\times[.99,1)$; Appendix~\ref{app:kite-cert} separates the top
stiffnesses off the equilateral axis and verifies $E_2\ne0$ at the tie.
\end{itemize}
Every ray envelope certifies either a negative determinant or a nonzero
pairing in a separated positive group, and the direct pairings likewise select
separated positive stiffnesses (including at singular $R$), ensuring that
their inner factors do not vanish.

\paragraph{A stiffness criterion at all eccentricities.}
In the common orthonormal reflection frame with $A+B=3I+gww^T$, choose a unit
vector $v\perp w$ and set $D=(A-B)/2$, $d_1=w^TDw$, $d_2=v^TDv$,
$c=|w^TDv|$, and $k=c+g/3$; picking $\varepsilon\in\{-1,1\}$ so that
$\varepsilon d_1\ge0$, write $d=\varepsilon d_1$ and $\eta=\varepsilon d_2$.
Whenever $(g,k,d,\eta)$ belongs to one of the three boxes
\[
\begin{array}{c|cccc}
 &g&k&d&\eta\\\hline
 \mathrm{I}&[2.45,2.87]&[2.57,2.65]&[0,.80]&[-.04,.04]\\
 \mathrm{II}&[2.14,3.08]&[2.56,2.63]&[.245,.50]&[-.04,.02]\\
 \mathrm{III}&[2.70,3.02]&[2.585,2.625]&[0,.515]&[-.012,.012],
\end{array}
\]
the second largest multiplier modulus obeys $|\mu_2|>\exp(33\pi/20)$ for
every $0\le e<1$. In the $(x,t)$ chart this criterion holds across the six
rectangles
\[
\begin{array}{@{}c|l@{}}
 \mathrm{I}&[.488,.540]\times[.494,.589],\quad
   [.540,.627]\times[.488,.577],\quad [.627,.678]\times[.471,.565]\\
 \mathrm{conv}(\mathrm{I}\cup\mathrm{II})&[.520,.550]\times[.440,.645],\quad [.605,.650]\times[.439,.637]\\
 \mathrm{III}&[.520,.630]\times[.450,.510],
\end{array}
\]
whose union contains all six cone leaves of the central partition.

To verify the criterion, exchange the reflection sectors when $\varepsilon=-1$,
choose the sign of $v$, and reverse the second imaginary coordinate as in
Section~\ref{sec:equilateral}, so that the modal stiffness blocks have common
off-diagonal entry $c$ and diagonal pairs $((3+g)/2\pm d,3/2\pm\eta)$. For the
real generator $L$ of \eqref{eq:eq-A-matrix} built from these blocks, set
$P=C_0+rC_1$, $\alpha=11/8-11r^2/20$, and $Q=\dot P+L^TP+PL-2\alpha P$. The
matrix $Q$ is affine in $(g,k,d,\eta)$ with $Q(0,0)\succ0$ at every vertex of
the three boxes; to certify positivity across the half-disk of radius
$99/70>\sqrt2$, parametrize its vertical chords for $X,Y\ge0$ by
\[
 H=70(1+X)(1+2Y+2Y^2),\qquad
 r=99(1+X)(1+2Y)/H,\qquad h=198Y(1+Y)(1-X)/H,
\]
so that $r$ decreases from $99/70$ to $0$ as $Y$ increases from $0$ to
$\infty$ while $X$ sweeps each vertical chord. At each of the $48$ box
vertices, every coefficient of $H^{24}\det(6000 Q)$ in the $25\cdot49$
monomials $X^iY^j$ ($0\le i\le24$, $0\le j\le48$) is strictly positive, so the
leading faces preserve strict positivity at the infinite endpoints after
dividing by $(1+X)^{24}(1+Y)^{48}$ (where the normalized denominator remains
positive); connectedness from the origin then gives $Q\succ0$ throughout the
half-disk at every vertex, and affine interpolation extends this to all three
boxes and their convex hulls, while the same exact arithmetic certifies
inertia $(2,6)$ for $P(1,0)$ (see \path{anc/family/high_e/verify_central_cone.py}).
In the rational chart $u=x+\sqrt{1+x^2}$ and $b+\sqrt{1+b^2}=2+u+z(u^2-3)$,
coefficient sign tests on the six $(u,z)$ rectangles verify the box
enclosures (as well as the divided determinants, traces, and $\Delta/\alpha^2$
of the localization cover), with a common interpolation weight existing on
each convex-hull rectangle because every lower weight bound lies strictly
below every upper bound. By the shifted-cone argument of
Proposition~\ref{prop:eq-all}, exactly two multipliers exceed
$\exp(\int\alpha\,\dd\tau)$ in modulus, and since
$\int r^2\,\dd\tau=\int_0^{2\pi}\sqrt{q_e}\,\dd t\le2\pi\le T_e$, this
exponent is at least $33T_e/40\ge33\pi/20$ and diverges uniformly as
$e\uparrow1$.

\paragraph{Complete hyperbolicity on a kite rectangle.}
On $1/2\le x\le2/3$ and $0<t\le7/20$, four essential multipliers lie inside
and four outside the unit circle for every $0\le e<1$. Setting $s=5/14$,
$\eta=(d_1+d_2)/g$, and $z=d_2+2s\eta$, define
\[
 X=\diag(s+g/2,s),\qquad
 F=\begin{pmatrix}-z&c/2\\c/2&z\end{pmatrix},
\]
and choose the sign of $v$ so that $D_{12}=c$, whence $A=8I/7+X+D$ and
$B=8I/7+X-D$. On the single $(u,z_{\rm chart})$ rectangle
$[1.61803,1.86852]\times[-0.29851,-0.09605]$, the rational coefficient test
verifies both
\[
 z^2+c^2/4<4/7,\qquad
 s(s+g/2)(1-4\eta^2)>c^2/4 .
\]
By the first inequality, the commuting reference blocks $8I/7\pm F$ yield two
planar systems with stiffness sum $16/7$ and difference norm
$2\|F\|<\sqrt{16/7}$, to both of which Wang and Zhou's all-twist positivity
theorem \cite[Theorem~1.3]{WZ} applies. Because $X^{-1/2}(D-F)X^{-1/2}$ has
diagonal entries $\pm2\eta$ and operator norm strictly less than one by the
second inequality, the physical blocks dominate their respective references;
form comparison therefore rules out every unit-circle multiplier, and
symplectic reciprocity gives the $(4,4)$ count.

\begin{proof}[Proof of Theorem~C(1)]
For the finite-eccentricity interval $[0,7/8]$, Proposition~\ref{prop:kite-outer}
closes the outer regions $0<n\le1/4$, $0<x\le1/4$, and $1\le x<\sqrt3$, while
Appendix~\ref{app:kite-cert} certifies spectral instability across the
remaining compact interior cover on $[0,7/8]$ via reversible half-period
spectral tests and projected Fourier positivity.

For the uniform near-collision interval $(e_H,1)$, combining
Propositions~\ref{prop:kite-outer} and \ref{prop:kite-small-inner} with the
large-inner-mass bound $m\ge m_+$ from Theorem~B leaves only the compact
subset $1/4\le x\le1$, $m_-\le m\le m_+$. On $[1/4,1]$, canceling the common
factor in \eqref{eq:kite-masses} writes $m=F(x,t)t/(1-t)$ with $F$ bounded
above and below by positive constants, confining $t$ to a compact subinterval
of $(0,1)$. Every point in this strip lies in a neighborhood certified by a
strict instability test: $\det R<0$ yields all-eccentricity instability via
\cite[Theorem~A]{HWmultiplicity}, a trivial Friedrichs kernel when $R\succ0$
gives $E_4\ne0$ via \cite[Corollary~9.2]{HWasymptotics}, the direct and ray
tests give $E_j\ne0$ on a separated positive group with $j\in\{1,2,3\}$, and
the strict cone inequalities persist on neighborhoods of their rectangles.
Extracting a finite subcover of the compact strip and applying
\cite[Theorem~9.1]{HWasymptotics} produces a common threshold
$e_H\in(7/8,1)$, leaving only $(7/8,e_H]$ open inside this compact strip
(with the centered equilateral axis closed in Section~\ref{sec:equilateral}).
\end{proof}

\section{The centered equilateral axis}
\label{sec:equilateral}

\begin{figure}[htbp]
\centering
\includegraphics[width=\linewidth]{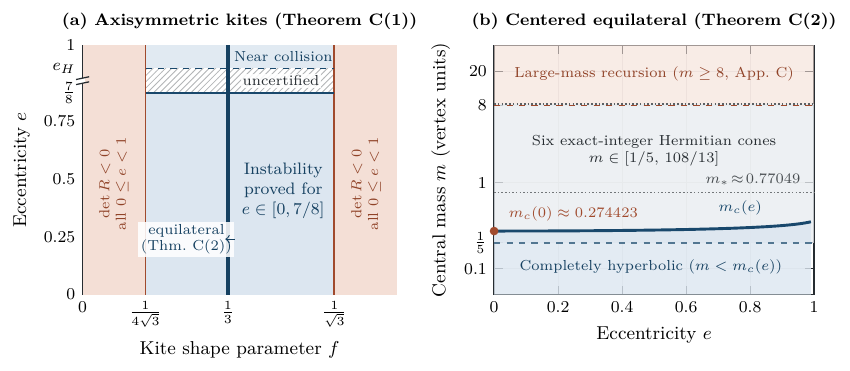}
\caption{(a)~Elliptic instability regions on the admissible positive-mass
axisymmetric kite chart (Theorem~C(1)) in $(f,e)$, where $f$ is the kite shape
parameter of Section~\ref{sec:kite}. The outer strips $f\le1/(4\sqrt3)$ and
$f\ge1/\sqrt3$ have $\det R<0$ for all $0\le e<1$. Instability is proved in the
interior for $e\in[0,7/8]$ and $e\in(e_H,1)$, with the top scale above $7/8$
drawn symbolically. The line $f=1/3$ marks the centered equilateral
axis. Theorem~C(2) also covers an open neighborhood of that line, and
Section~\ref{subsec:kite-proof} gives further all-eccentricity
rectangles in the full $(x,t)$ chart.
(b)~Numerically computed estimates of the unit-circle transition on
$0\le e\le0.99$, compared at two integration resolutions for $e>0$.
The scan locates the first detected transition on each sampled positive
eccentricity slice. Masses are in units of one outer vertex mass, and the
circular value is $m_c(0)\approx0.274423$ in $(3/14,m_*)$. The three analytic and
certified regimes of Theorem~C(2) establish instability for all $m>0$ and
$0\le e<1$.}
\label{fig:elliptic-regimes}
\end{figure}

On the centered equilateral join $x=1/\sqrt3$, $n=1$ of Section~\ref{sec:kite}
(the $1+3$-gon case of the centered regular polygon family \cite{Rob2000,HLO2020},
corresponding in Section~\ref{subsec:concave-coords} to the line $a=b=1$ with
normalized interior mass $m_0=m/(m+3)$ and excess
$g=\rho=(3\sqrt3-1)/(1+\sqrt3\,m)$, written $\sigma u$ below), the
intermediate gap $(7/8,e_H]$ closes completely across all positive central
masses. Earlier, Hu and Ou \cite[Corollary~1.5]{HuOu2016} established
all-eccentricity complete hyperbolicity for $m<\sqrt3/24$ together with
near-collision hyperbolicity for $0\le m<m_*=(81+64\sqrt3)/249$ under a
collision-nondegeneracy hypothesis (see also \cite[\S7.3]{RobK} at $e=0$).
The first-contact mass $m_c(e)>3/14$ is real analytic for $0\le e<1$
and its collision limit lies in $(3/14,3/8)$. Complete hyperbolicity below
$m_c(e)$, six exact Hermitian cone certificates on $[1/5,108/13]$ and a
positive-tensor recursion for $m\ge8$ give spectral instability at every
mass and eccentricity (Figure~\ref{fig:elliptic-regimes}).

Assign unit mass to the three vertices of an equilateral triangle and place a
mass $m>0$ at its center (reusing $a,b$ locally below for the diagonal entries
of the reduced $2\times2$ stiffness block $H(u)$). Setting $\sigma=3\sqrt3-1$,
$u=(1+\sqrt3m)^{-1}$, and $q_e=1-e\cos t$, the two conjugate triangular Fourier modes of the
essential equation give the realification of
\[
 \begin{gathered}w''=2iZw'+H(u)w/q_e,\qquad
 Z=\diag(1,-1),\quad H=\begin{pmatrix}a&c\\c&b\end{pmatrix},
 \\ a=(3+\sigma u)/2,\quad b=3/2,\quad
 c=\tfrac32\sqrt{(1-u)(1+\sigma u)} ,\end{gathered}
\]
where the sign of the second coordinate fixes $c>0$; this is the equilateral
essential block of \cite[Prop.~4.3]{MeyerSchmidt}, whose full real return $M$
has dimension eight.

\begin{proposition}[First loss of complete hyperbolicity on the centered equilateral branch]\label{prop:eq-threshold}
The first mass $m_c(e)$ at which the essential return has a unit-circle
multiplier satisfies $3/14<m_c(e)<m_*=(81+64\sqrt3)/249$ and extends to
an even real-analytic function of $-1<e<1$. For each $0\le e<1$, the
return has four multipliers inside and four outside the unit circle below
$m_c(e)$. At $m_c(e)$ it has two nonreal conjugate unit multipliers, each
in one Jordan block of size two. For all masses sufficiently close above
$m_c(e)$ there are four simple unit multipliers. In both cases two other
multipliers lie inside and two outside the circle.
The limit $m_c(1)=\lim_{e\uparrow1}m_c(e)$ lies in $(3/14,3/8)$, and the
collision Friedrichs form at this mass has lowest eigenvalue zero.
\end{proposition}

\begin{proof}
\emph{The circular collision of multipliers.}
Meyer and Schmidt determined the circular transition at $m\simeq0.274423$ in
units of one outer vertex mass (corresponding to normalized interior mass
fraction $m_0=m/(m+3)\simeq0.0838$), with double exponents $\pm0.813956i$
\cite[pp.~290--292, (39)--(41)]{MeyerSchmidt}. To verify mass transversality,
put $g=\sigma u$; substituting $w=e^{-i\omega t}v$ produces
\[
 Q(\omega,g)=\omega^4+(g/2-1)\omega^2-g\omega
              -3g/2+9g(1+g)/(4\sigma),
\]
so that the full generator determinant at $i\omega$ equals
$Q(\omega,g)Q(-\omega,g)$. For every $g>2$ we have
$Q_{\omega\omega}=12\omega^2+g-2>0$ and
$Q_g=\omega^2/2-\omega-3/2+9(1+2g)/(4\sigma)>1/4$ (since
$\omega^2/2-\omega\ge-1/2$ and $\sigma<5$), while the $\omega$-derivatives at
$1/2$ and $1$ are $-(1+g)/2$ and $2$, respectively; hence the unique minimum in
$\omega$ increases strictly with $g$. Because $Q(1,2)<0$ whereas at $g=3$ the
curvature is at least one and $\sigma<21/5$ yields
$Q(3/4,3)-Q_\omega(3/4,3)^2/2>423/3584$, there is a unique zero minimum
$(\omega_0,g_0)$ with $1/2<\omega_0<1$ and $Q_m=Q_g g'(m)<0$, so the sole
imaginary exponents are $\pm i\omega_0$ (each double, with distinct period
exponentials).

Near $\theta_0=2\pi\omega_0$, the real phase determinant
$F=e^{-4i\theta}\det(e^{i\theta}I-M)$ at $e=0$ equals a nonvanishing analytic
factor times $Q(\theta/(2\pi),g)$ because no other generator exponent differs
from $i\omega_0$ by a nonzero integer multiple of $i$, leaving the divided
difference of the exponential invertible there. Consequently $F=F_\theta=0$
and $F_m/F_{\theta\theta}<0$, so applying the implicit function theorem to
$(F,F_\theta)$ yields an analytic double-root curve, even in $e$ by
half-period translation; increasing $m$ across this curve splits each contact
into two simple unit phases, while at contact $F_m\ne0$ forces a
one-dimensional eigenspace and the remaining four real-return multipliers stay
off the unit circle.

\emph{A common monotone form.}
Write $V_e[f]=\int |f|^2/q_e$, let $K_\pm$ be the forms of
$-\partial_t^2\pm2i\partial_t$ at unit twist $\tau$, and change variables to
$z=(w_1,c(u)w_2)$, in which the modal form reads
\[
 \widetilde{\mathcal Q}_{u,e}[z]
 = K_+[z_1]+aV_e[z_1]+2\Re\int\bar z_1z_2/q_e
   +c^{-2}(K_-[z_2]+bV_e[z_2]).
\]
Here $K_-+V_e\ge0$: a periodic phase gauge reduces this form to
$\int(|f'|^2+(q_e^{-1}-1)|f|^2)=\int q_e^2|(f/q_e)'|^2$ via $q_e''=1-q_e$,
and at $e=1$ the same identity on compact supports extends to $H^1_0$ by
Hardy's inequality. At $u_*=(2\sigma-3)/(3\sigma)$ (corresponding to $m_*$) we
have $\det H=0$, while $H>0$ for $u>u_*$; because $u_*>(\sigma-1)/(2\sigma)$
ensures $(c^{-2})'>0$ on $[u_*,1)$, we obtain
\begin{equation*}
 \partial_u\widetilde{\mathcal Q}_{u,e}[z]\ge
 (\sigma/2)V_e[z_1]+(c^{-2})'(b-1)V_e[z_2].
\end{equation*}
Since $q_e\le2$ and $b=3/2$, the right-hand side dominates a positive multiple
of $\|z\|_2^2$ locally uniformly in $u$; for $e<1$, a local phase gauge fixes
the form domain, so the minimum of the lowest eigenvalue over the compact
twist circle is continuous in $(u,e)$ and strictly increasing in $u$.

At $m=3/14$, put $g=\sigma u$, $s_0=5/14$, and $\gamma=151/200$: using
$\sqrt3>265/153$ yields $g=14(3\sqrt3-1)/(14+3\sqrt3)>153/50$ and
$c^2=3645/[4(14+3\sqrt3)^2]<(63/40)^2$. Since
$(c-\gamma)^2\le(63/40-\gamma)^2<s_0(s_0+153/100)$, the reflection blocks
$H$ and $ZHZ$ strictly dominate the commuting reference blocks with diagonal
$8/7$ and off-diagonals $\pm\gamma$, each of which has stiffness sum $16/7$
and difference modulus $2\gamma<\sqrt{16/7}$; all twists are therefore
positive by \cite[Theorem~1.3]{WZ}, and strict domination persists on a mass
neighborhood independent of $e$. At $u_*$, testing with $e^{i\omega t}v$ for
$v=(\sqrt b,-\sqrt a)^T\in\ker H$ gives form value
$2\pi(\omega^2|v|^2-2\omega v^*Zv)<0$ for small $\omega$ of the sign of
$b-a$. Hence the unique first zero $m_c(e)\in(3/14,m_*)$ is continuous, with
all twists positive below it and nonnegative at contact; for $e$ near zero,
$m_c(e)$ agrees with the analytic double-root curve issuing from the circular
contact.

\emph{The collision endpoint.}
For any cluster value $v$ of $u(m_c(e_j))$ as $e_j\to1$, compactly supported
tests give $\mathcal Q_{v,1}\ge0$, and since $q_1$ is comparable to squared
endpoint distance with $H(v)\ge0$, Hardy's inequality identifies the
Friedrichs domain as $H^1_0(0,2\pi;\C^2)$ (with equivalent shifted form norm).
If $v>u_*$, then $H(u_j)\ge hI$ eventually for $u_j=u(m_c(e_j))$ and some
$h>0$, so unit-$L^2$ null vectors $w_j$ at minimizing twists obey
$x_j^2-2x_j+hV_{e_j}[w_j]\le0$ with $x_j=\|w_j'\|_2$; passing to a subsequence
converging weakly in $H^1$ and uniformly to a unit vector $w$, Fatou's lemma
forces zero endpoint values and lower semicontinuity of the potential energy,
while the gyroscopic term converges by strong--weak pairing to give
$\mathcal Q_{v,1}[w]\le0$, making $w$ a ground null vector. Two distinct
cluster values are impossible, since the larger would carry both a ground null
vector and a strictly positive form by the monotone estimate applied from the
smaller; thus $m_c(1)$ exists and exceeds $3/14$ by the uniform reference
comparison.

At $m=3/8$, put $h=a-1=c=27\sqrt3/(16+6\sqrt3)$. On the trial space
$w=(e^{-it}-1)v+(e^{-2it}-1)z$ (using $|e^{-it}-1|^2=2q_1$ and
$e^{-2it}-1=(e^{-it}-1)(1+e^{-it})$), the collision form divided by $2\pi$ has
matrix
\[
 K=\begin{pmatrix}\diag(3,-1)+2H&2H\\2H&\diag(8,0)+4H\end{pmatrix},
 \qquad \det K=4(1+h)(4h^3-12h^2-15h+42).
\]
The positive root $h$ of $P(h)=148h^2+972h-2187$ lies in $(101/57,2)$ since
$P(101/57)=-11/57^2$ and $P(2)>0$, where the cubic factor decreases and takes
the value $-409/57^3$ at $101/57$. This strict negative direction at $3/8$
contradicts nonnegativity at any limiting mass $m_c(1)\ge3/8$ by monotonicity
in $u$, forcing $m_c(1)<3/8<m_*$; its Friedrichs form therefore has a ground
null vector with $H>0$, whence \cite[Corollary~9.2]{HWasymptotics} gives
$E_4=0$.

\emph{Analyticity and multiplicity at finite eccentricity.}
Fix $0<e<1$ and $m=m_c(e)$. The complex modal return $M_{\C}$ preserves the
Hermitian current and has determinant one
\cite[Proposition~6.1]{HWmultiplicity}; write $\tr M_{\C}=U+iV$ and
$s_2=\tr(\bigwedge^2 M_{\C})\in\R$. Half-period translation converts $q_e$ to
the convention $1+e\cos t$ of \cite[Lemma~2.5]{HWmaxwell}, where the trace
criterion has scalar
\[
 3(a-b)^2+6(a+b)-4c^2-9
 =\tfrac34\sigma(\sigma+12)u\bigl(u-12u_* /(\sigma+12)\bigr)>0
\]
because $u>u_*$ and $c(a-b)>0$, which forces $V\ne0$. In the coordinates
$(x,y)=(\cos\theta,\sin\theta)$, conjugate reciprocity gives the real phase
determinant
\[
 D=e^{-2i\theta}\det(e^{i\theta}I-M_{\C})=4x^2-2Ux+2Vy+s_2-2 ,
\]
which is strictly positive below first contact by \cite[(B.1)]{HWmaxwell} and
nonnegative with a zero at contact. Its minimum over $y$ is attained at
$y=-\sgn(V)\sqrt{1-x^2}$, yielding a function with second derivative
$8+2|V|(1-x^2)^{-3/2}$ whose first derivative tends to opposite infinities at
$\pm1$; hence the zero occurs at a unique nonreal phase with
$D_{\theta\theta}>0$, and its eigenspace is one-dimensional by
\cite[Theorem~C]{HWmultiplicity}.

On the contact kernel, the derivative of the coordinate change contributes
zero, so the monotone form estimate together with $u'(m)<0$ gives a strictly
negative mass derivative, whereas the shift $H\mapsto H+sI$ has derivative
$V_e[w]>0$; the simple form eigenvalue therefore vanishes along a curve $s(m)$
with $s'(m_c)\ne0$. By the relative Hill formula
\cite[Propositions~2.1 and~2.2]{HWmultiplicity}, $D_s\ne0$ at a simple form
eigenvalue and hence $D_m=-D_s s'(m_c)\ne0$, so applying the implicit function
theorem to $(D,D_\theta)$ produces an analytic contact curve and phase locally
at each $e$, which continuity of $m_c$ and uniqueness of the phase identify
with the global branch. Increasing $m$ splits the double root into two simple
unit roots (since none exist on the lower-mass side), and realification with
reciprocity yields the conjugate phase cluster and stated multiplier counts.
\end{proof}

\begin{proposition}[Instability at large central mass]\label{prop:eq-large}
On the centered equilateral branch, for every central mass $m\ge8$
and every $0\le e<1$ the essential return has an expanding multiplier.
\end{proposition}
Appendix~\ref{app:eq-tail} establishes Proposition~\ref{prop:eq-large} by
placing the transported logarithm in a fixed two-sided positive cone at order
twelve, simultaneously covering the joint large-mass and collision limit.

\begin{proposition}[Invariant Hermitian cones on the Kepler half-disk and all-mass instability]\label{prop:eq-all}
On the centered equilateral branch, for every central mass $m>0$ and every
eccentricity $0\le e<1$, the eight-dimensional real essential return $M(m,e)$
is spectrally unstable. More precisely, for every $m\in[1/5,108/13]$ and every
$0\le e<1$, the four-dimensional complex modal monodromy has exactly one
eigenvalue, counted with multiplicity, of modulus greater than $e^{A_e}$ and
three of modulus less than $e^{A_e}$. Here $A_e$ is the integral over one
rescaled period of the weight chosen below for the mass subinterval, and
$A_e\ge2\pi/3$. In particular, $M(m,e)$ has a pair of expanding multipliers
outside the circle of radius $e^{2\pi/3}$.
\end{proposition}

\begin{proof}
For $0<m\le1/5$, Proposition~\ref{prop:eq-threshold} shows that $M(m,e)$ is
completely hyperbolic for every $0\le e<1$, with four multipliers outside and
four inside the unit circle. For $m\ge8$, Proposition~\ref{prop:eq-large}
produces an expanding multiplier for every $0\le e<1$. Since $108/13>8$, it
remains to prove the quantitative assertion on $m\in[1/5,108/13]$.

\emph{Half-disk Liouville reduction and rational mass parametrization.}
Fix $0\le e<1$ and set $r=\sqrt{q_e}>0$ and $h=q_e'/\sqrt{q_e}$, where
$q_e(t)=1-e\cos t$. In the rescaled time $\dd\tau=\dd t/r$, the base orbit
$(r(\tau),h(\tau))$ is periodic of period
$T_e=\int_0^{2\pi}q_e(t)^{-1/2}\,\dd t$ and satisfies the polynomial Kepler flow
\begin{equation}\label{eq:eq-kepler-flow}
 \dot r=\tfrac12 rh,\qquad \dot h=1-r^2-\tfrac12 h^2,
\end{equation}
together with the exact invariant $r^2(2-r^2-h^2)=1-e^2>0$. Hence every
elliptic orbit $\Gamma_e$ ($0\le e<1$) lies inside the compact closed half-disk
$D_0=\{(r,h)\in\R^2 : r\ge0,\ r^2+h^2\le2\}$, passing through the apocenter
base point $b_e=(\sqrt{1+e},0)$ at $t=\pi$. Substituting $w=r^{1/2}y$ and
$p=\dot y-irZy$ into $w''=2iZw'+H(u)w/q_e$ transforms the modal equation into
the first-order system $\dot X=A(r,h,s)X$ for $X=(y,p)^T\in\C^4$, where
\begin{equation}\label{eq:eq-A-matrix}
 A(r,h,s)=\begin{pmatrix}irZ & I_2\\ H(s)+c_0(r,h)I_2 & irZ\end{pmatrix},
 \qquad c_0(r,h)=\tfrac3{16}h^2-\tfrac14-\tfrac34 r^2,
\end{equation}
whose period monodromy $\Phi_{e,s}(T_e)$ starting at $b_e$ is conjugate to the
true-anomaly modal monodromy because the coordinate map
$X=\bigl(r^{-1/2}w,\ r^{1/2}w'+(-\tfrac14 h-irZ)r^{-1/2}w\bigr)^T$ is
$2\pi$-periodic in $t$.

Introduce the mass parameter $s=\sqrt{1+3/m}$, so $m=3/(s^2-1)$ maps
$m\in[1/5,108/13]$ bijectively onto $s\in[7/6,4]$. With
$\tau=\sqrt3$ and $D(s)=s^2-1+3\tau>0$, we have $u=(s^2-1)/D(s)$,
$1-u=3\tau/D(s)$, and $1+\sigma u=3\tau s^2/D(s)$ (where $\sigma=3\tau-1$),
eliminating the square root in $c$:
\begin{equation}\label{eq:eq-DH-poly}
 D(s)a(s)=(s^2-1)\bigl(1+\tfrac32\tau\bigr)+\tfrac92\tau,\qquad
 D(s)b(s)=\tfrac32 D(s),\qquad
 D(s)c(s)=\tfrac92\tau s.
\end{equation}

\emph{Cone and determinant test.}
For a Hermitian matrix $P$ and real weight $\alpha$, set
$Q=\dot P+A^*P+PA-2\alpha P$ and $A_e=\int_0^{T_e}\alpha\,\dd\tau$. Whenever
$Q\succ0$, the fundamental solution $\Psi$ of the shifted system with
generator $A-\alpha I$ and period return $N=e^{-A_e}\Phi_{e,s}(T_e)$ obeys
\[
 N^*P(b_e,s)N-P(b_e,s)=\int_0^{T_e}\Psi^*Q\Psi\,\dd\tau\succ0 ,
\]
which excludes unit-circle eigenvalues of $N$: forward iteration on its stable
space and backward iteration on its unstable space force opposite definite
signs on $P$ (negative and positive, respectively), and because these two
spaces span $\C^4$, $P(b_e,s)$ is nonsingular with positive inertia equal to
the number of expanding eigenvalues of $N$. Since this inertia is constant on
each connected $(e,s)$ slab, it may be evaluated at $(r,h,s)=(1,0,s_{\rm mid})$.

The six witnesses partition the $s$-interval at $6/5$, $5/4$, $4/3$, $8/5$,
and $12/5$, using the weight $1/3+(1-r^2)/5+\dot h/5$ on the first two slabs
and $a_0+a_1(2-r^2)$ with $(a_0,a_1)=(11/100,1/4)$, $(7/50,1/4)$, $(1/4,1/4)$,
and $(9/20,1/5)$ on the remaining four; since the period averages satisfy
$\langle\dot h\rangle=0$ and $1-\langle r^2\rangle=\langle h^2\rangle/2\ge0$,
Jensen's inequality yields $A_e\ge T_e/3\ge2\pi/3$.

By \eqref{eq:eq-DH-poly}, $M=D(s)Q$ is affine in $\tau=\sqrt3$, so by
convexity it suffices to certify $M\succ0$ at the rational endpoints
$\tau=265/153$ and $97/56$ bracketing $\sqrt3$. On each slab $[l,b]$, apply
the vertical chord coordinates $(X,Y)$ of Section~\ref{subsec:kite-proof}
together with $s=(l+bZ)/(1+Z)$ ($Z\ge0$), clear the positive denominators in
$\det M$, and multiply by $(1+X)^{36}(1+Y)^{80}$; for all twelve resulting
polynomials, every coefficient through the full tridegree is strictly positive
(including the leading faces controlling the limits at infinity), keeping $M$
nonsingular throughout the half-disk times the closed slab. The exact integer
verifier \path{anc/equilateral-bridge/verify_equilateral_bridge.py} checks
these coefficient signs, $M(0,0,s_{\rm mid})\succ0$, and inertia $(1,3)$ for
$P(1,0,s_{\rm mid})$, whence connectedness yields $Q\succ0$ and the stated
multiplier count on every slab.
\end{proof}

An independent two-pole complex-trace argument in Appendix~\ref{app:eq-tail}
(Corollary~\ref{cor:eq-trace-bridge}) also proves $|\tr M_{\C}|>8$ and hence
$\rho(M_{\C})>2+\sqrt3$ throughout $1/(3\sqrt3)\le m\le5\sqrt3$ and
$0\le e<1$ without parameter subdivision, complementing the stronger
multiplier count and $e^{2\pi/3}$ escape rate of Proposition~\ref{prop:eq-all}.

\begin{proof}[Proof of Theorem~C(2)]
The all-mass equilateral assertion is Proposition~\ref{prop:eq-all}, combining
Propositions~\ref{prop:eq-threshold} and \ref{prop:eq-large} with the six-slab
half-disk certificate on $[1/5,108/13]$. To obtain the uniform shape
neighborhood, restrict to $1/4\le x\le1$: Proposition~\ref{prop:kite-small-inner}
and Theorem~B exclude small and large inner masses uniformly, while
Theorem~C(1) leaves only $e\in[7/8,e_H]$ and confines $t$ to a compact
subinterval of $(0,1)$. Any sequence of spectrally stable kites with
$x\to1/\sqrt3$ would therefore admit a subsequence converging to a spectrally
stable positive-mass equilateral return by continuity, contradicting
Proposition~\ref{prop:eq-all}.
\end{proof}

\appendix
\section{An independent computer-free circular proof on the reflection locus}
\label{app:kite-circ}

The circular assertion for strictly concave axisymmetric kites already follows
from Theorem~A. After the analytic reductions, the closed boxes of
Section~\ref{sec:circ-cert} include the reflection faces $a=1$ and $b=1$.
On the reflection locus, the following two-case determinant argument gives an
independent computer-free proof of circular spectral instability (cf.\
\cite{RobK}); its two branches (Cases~A and~B below) cover the remaining
reflection-symmetric candidates directly by the signs of the two $2\times2$
block determinants $D_A=\det A$ and $D_B=\det B$.

\begin{proposition}[Circular instability of strictly concave kites]
\label{prop:kite-circ-analytic}
For every realizable pair of positive axial masses $m,n>0$ and every strictly
concave axisymmetric Newtonian four-body central configuration, the circular
($e=0$) essential Floquet return has spectral radius strictly greater than one.
\end{proposition}

\begin{proof}
By Proposition~\ref{prop:kite-outer}, it suffices to treat the middle
strip $1/4<x<1$ in the chart \eqref{eq:kite-chart}. Keep $k=\sqrt3$,
$r=\sqrt{1+x^2}$, $h=\sqrt{1+b^2}$, $s=b-x$, $y=x/r$, $\nu=1/4+mr^{-3}+nh^{-3}$,
and $\alpha=1/\nu$. Set
\begin{align*}
 R_r&=r^{-3},\qquad H_b=h^{-3},\qquad S_s=s^{-3},\qquad C=\tfrac18,\\
 W&=\frac{2bR_r-2xH_b}{s}-\frac14,\qquad F=6(r^{-5}+h^{-5})-\frac34,
\end{align*}
and write $\delta_0=F/W-3/2$, $P=|\delta_0|$, and
$E=18h^{-5}+\frac94 y^2+18ns^2/(r^2h^5)$. Note that $b$ lies between $k$ and
$x+r$ ($x+r<b<k$ with $h<2$ and $s>r$ on the left branch $x<1/k$; $k<b<x+r$
with $h>2$ and $s<r$ on the right branch $x>1/k$; and $b=k$, $h=2$, $s=r$,
$n=1$ at the equilateral join $x=1/k$).

\emph{Step 1: Universal circular quartic algebra and noncommutation.}
In the rotating frame at $e=0$, the essential system $Y''+2JY'=RY$ has
characteristic polynomial in $z=\lambda^2$ given by
$P_{\mathrm c}(z)=\det\bigl((zI-A)(zI-B)+4zI\bigr)=z^4+c_3z^3+c_2z^2+c_1z+c_0$,
where $A,B$ are the even and odd symmetric $2\times2$ reflection blocks.
Circular spectral stability requires all four roots of $P_{\mathrm c}$ to be
real and nonpositive, hence $c_j\ge0$ ($j=0,1,2,3$) together with Newton's
inequalities $3c_3^2\ge8c_2$ and $4c_2^2\ge9c_3c_1$ (and if $c_3=0$, all roots
must vanish so $c_2=c_1=c_0=0$).

Because the isotropic part of the augmented Newton Hessian on the reduced
two-plane has a single scalar-stress eigenvalue $-g$ (along the unit mass
covector $w$ corresponding to $D=(s/2,s/2,-b,x)$ of
Proposition~\ref{prop:kite-outer}), we have $A+B=3I_2+gww^T$ with
$g>0$. Explicitly, taking the odd quotient representative with fixed wings and
vertical axial shifts $(y_1,y_2)$ gives dual mass Gram matrix $G$ (inverse
weights $1/2,1/2,1/m,1/n$ for wing half-shift, wing midpoint, $y_1,y_2$) and
$B=D_{\mathrm o}-gww^T$, where
$D_{\mathrm o}=6\alpha G^{1/2}\diag(mr^{-5},nh^{-5})G^{1/2}$ and
$w=G^{1/2}l/\sqrt{l^TGl}$ with $l=(b,-x)^T$. From the axial balances
$m(S_s-R_r)=2b(C-H_b)/s$ and $n(S_s-H_b)=2x(R_r-C)/s$, summing the two
diagonal traces yields
\[
 g=\alpha W,\qquad
 \tr D_{\mathrm o}=3+\alpha F,\qquad
 u:=\tr A-3=\alpha(2W-F),\qquad
 v:=\tr B-3=\alpha(F-W),
\]
so $u+v=g$ and $P=|u-v|/(2g)$. Moreover, $A$ and $B$ never commute on any
strictly concave kite (including the equilateral line): commutation would make
$D_{\mathrm o}w$ parallel to $w$, hence $\diag(mr^{-5},nh^{-5})Gl$ parallel to
$l$; since $Gl=(b/m+s/2,-x/n+s/2)^T$, equality of component ratios would force
$(1+ms/(2b))/r^5=(1-ns/(2x))/h^5$, impossible because the left side exceeds
$r^{-5}>h^{-5}$ while the right is less than $h^{-5}$.

Put $D_A=\det A$ and $D_B=\det B$. Working in the orthonormal basis
$(w,w^\perp)$, where $A=\bigl(\begin{smallmatrix}a_1&c_0'\\c_0'&d_1\end{smallmatrix}\bigr)$
and $B=\diag(3+g,3)-A$, we have $c_3=2-g$, $c_0=D_AD_B$, and
$D_B=3v-gd_1+D_A$; expressing $X=a_1(3+g-a_1)-(c_0')^2=va_1+D_A$ and
$Y=d_1(3-d_1)-(c_0')^2=-ud_1+D_A$ yields the exact identities
\begin{equation}\label{eq:circ-c2c1}
 c_2=(1-u)(1-v)+D_A+D_B,\qquad
 c_1=4uv+(1-v)D_A+(1-u)D_B.
\end{equation}
If $D_AD_B<0$, then $c_0<0$ and $M_0$ is unstable. Two cases remain:
\begin{itemize}
\item \emph{Case~A ($D_A,D_B\ge0$):} instability holds whenever $g>2$ (as
$c_3<0$), or whenever $1\le g\le2$ and $P\le1/4$. Indeed, $P\le1/4$ means
$u,v\in[g/4,3g/4]$, so $uv\ge3g^2/16$. Under stability, $3c_3^2\ge8c_2$ and
\eqref{eq:circ-c2c1} give
$D_A+D_B\le\tfrac38(2-g)^2+g-1-uv\le2-g+g-1=1$, whence $u,v\le g$ yields
$c_1\ge4uv-(g-1)(D_A+D_B)\ge\tfrac34 g^2-(g-1)\ge\tfrac34$; on the other hand
$3c_3^2\ge8c_2$ and $4c_2^2\ge9c_3c_1$ force $c_1\le c_3^3/16\le1/16$ (and
$c_1=0$ when $c_3=0$), a contradiction.
\item \emph{Case~B ($D_A,D_B\le0$):} we claim stability forces $0<g<1$,
$P<1/2$, and
\begin{equation}\label{eq:circ-upper-bound}
 \frac{U}{g}\le\sqrt{\bigl(1-g(\tfrac12-P)\bigr)(1-4P^2)},\qquad
 U:=-(D_A+D_B)\ge0.
\end{equation}
From $c_2\ge0$ and $g\le2$, \eqref{eq:circ-c2c1} gives $(1-u)(1-v)\ge0$, so
$u,v\le1$. If $uv\le0$, then $c_1\le4uv\le0$ forces $uv=0$ and $D_A=D_B=0$
(when $g<1$, both $1-u,1-v>0$; when $g\ge1$, $\{u,v\}=\{0,1\}$ and $c_2\ge0$
still forces $D_A=D_B=0$); thus $A,B$ are rank-one positive semidefinite with
$\tr(AB)=uv+D_A+D_B=0$, contradicting noncommutation. Hence $u,v>0$, i.e.\
$P<1/2$. If $g\ge1$, then $0<u,v\le1$ and $c_2\ge0$ yield
$U\le(1-u)(1-v)=1-g+uv\le uv$, so $c_1\ge4uv-U\ge3uv>0$ (ruling out $g=2$),
while $0\le c_2\le uv$ and $c_2\le(2-g)^2/4$ give $4c_2^2\le uv(2-g)^2$,
contradicting $4c_2^2\ge9c_3c_1\ge27(2-g)uv$. Thus $0<g<1$. Writing
$q_0=1-g/2$ and $\delta=(u-v)/2$, \eqref{eq:circ-c2c1} reads
$c_2=q_0^2-\delta^2-U\ge0$ and $c_1=g^2-4\delta^2-(q_0+\delta)|D_A|-(q_0-\delta)|D_B|\ge0$,
so $U\le(q_0-|\delta|)(q_0+|\delta|)$ and $(q_0-|\delta|)U\le g^2(1-4P^2)$.
Multiplying these two inequalities and canceling $q_0-|\delta|$ (when
$q_0=|\delta|$, the first inequality gives $U=0$) yields
\eqref{eq:circ-upper-bound}.
\end{itemize}

\emph{Step 2: Three exact block identities in regularized quotient coordinates.}
In the reduced even coordinates of Proposition~\ref{prop:kite-outer}
(with Jacobian $\nu^{-1}\partial(-E_2,-E_1)/\partial(x,b)$) and the matching
odd quotient coordinates with fixed wings, eliminating $mR_r=\nu-V$ and
$m(S_s-R_r)=J$ writes the similar blocks in affine form
$A=A_0+\alpha A_1$, $B=B_0+\alpha B_1$, where $Q=nH_b$, $N=nS_s$,
$V=Q+1/4$, $J=2b(C-H_b)/s$, $K=-3(1+bx)/r^2$,
$X_j=(2x^2-1)r^{-5}$, $Y_j=(2-x^2)r^{-5}$,
$X_k=(2b^2-1)h^{-5}$, $Y_k=(2-b^2)h^{-5}$, $Z_k=-3bh^{-5}$, and
\[
 A_0=\begin{pmatrix}0&0\\K&3\end{pmatrix},\quad
 B_0=\begin{pmatrix}3&0\\-K&0\end{pmatrix},\quad
 A_1=\begin{pmatrix}2X_j+2N+V&-2N+n(X_k+xZ_k)\\-2J-VK&2X_k-2V+2J-Q\end{pmatrix},
\]
with $B_1=\bigl(\begin{smallmatrix}2Y_j-N-2V&N+n(Y_k-xZ_k)\\J+VK&2Y_k+V-J+2Q\end{smallmatrix}\bigr)$.
Define the shape functions
$WF_{0,A}=-(3A_{1,11}-KA_{1,12})$, $WF_{0,B}=-(3B_{1,22}+KB_{1,12})$,
$F_0=F_{0,A}+F_{0,B}$, and $F_1=F_0-(\det A_1+\det B_1)/W^2$, so that
$D_A=-\alpha WF_{0,A}+\alpha^2\det A_1$,
$D_B=-\alpha WF_{0,B}+\alpha^2\det B_1$, and
$U/g=F_0+g(F_1-F_0)$. Direct expansion using $1-(1+bx)/r^2=-xs/r^2$,
$X_k+xZ_k=-H_b+3bs/h^5$, $N-Q=2x(R_r-C)/s$, and
$1+bx+2xs-r^2=3xs$ (so $3xs h^2-3bs(1+bx)=-3s^2$) yields
\begin{equation}\label{eq:circ-F0A}
 WF_{0,A}=\frac{6}{r^5}-\frac34-\frac32 y^2-\frac{9Qs^2}{r^2h^2},
 \qquad
 WF_0=3W-E.
\end{equation}
Adding $E/2=9h^{-5}+\frac98 y^2+9Qs^2/(r^2h^2)$ cancels the $Q$-term
identically: $WF_{0,A}+E/2=F+\frac38(8h^{-5}-y^2)$. Doubling and subtracting
$WF_{0,A}+WF_{0,B}=3W-E$ gives the exact linear excess
\begin{equation}\label{eq:circ-I3}
 (WF_{0,A}-WF_{0,B})-(2F-3W)=\frac34\left(\frac{8}{h^5}-y^2\right),
\end{equation}
which has the sign of $1/k-x$ (positive on the left where $h<2$ and $y^2<1/4$,
negative on the right where $h>2$ and $y^2>1/4$, and zero at $x=1/k$).

Next, substituting $N-Q=2x(R_r-C)/s$ and $J=2b(C-H_b)/s$ gives the rank-one sum
$A_1+B_1=\frac2s\binom{R_r-C}{H_b-C}\bigl(\begin{smallmatrix}b&-x\end{smallmatrix}\bigr)$,
which annihilates $z_0=(x,b)^T$. Setting $A_r=R_r-C>0$ and $B_h=H_b-C$, direct
evaluation yields
\[
 A_0z_0=\begin{pmatrix}0\\3s/r^2\end{pmatrix},\qquad
 A_1z_0=\begin{pmatrix}-6xr^{-5}+3x/4-3snh^{-5}\\-6bh^{-5}+3b/4-3Vs/r^2\end{pmatrix}.
\]
Applying the $2\times2$ parallelogram identity
$\det(X+Y)+\det(X-Y)=2(\det X+\det Y)$ at $X=A_0-A_1/W$, $Y=B_0-B_1/W$ (where
$X+Y=3I_2-(A_1+B_1)/W$ has eigenvalues $2,3$ and determinant $6$) yields
$F_1-(2F_0-3)=-\frac12\det M$ with $M=(A_0-B_0)-(A_1-B_1)/W$. Put
$\mathcal M=WM$, whose trace is $2F-3W$, and $d_0=(r^2,h^2)^T$. Because
$(A_1+B_1)z_0=0$, the $2\times2$ adjugate identity gives
$\operatorname{adj}(\mathcal M)z_0=2Fz_0-2WA_0z_0+2A_1z_0=[6H_b(2x-sn)/(r^2h^2)]d_0$,
where the second entry uses $s(W+V)=2bR_r-2xH_b+sQ$. Evaluating the first
component of $\mathcal M d_0$ via $N=Q+2xA_r/s$ and $r^2-h^2=-s(b+x)$ gives
$-(\mathcal M d_0)_1/(6x)=\frac{r^2-s^2}{s}(R_r-H_b)+(b+x)(C-H_b)+H_b(2x-sn)$,
and comparing first components of $\mathcal M\operatorname{adj}(\mathcal M)z_0=(\det\mathcal M)z_0$
produces the exact factorization
\begin{equation}\label{eq:circ-I1}
 \det\mathcal M
 =-\frac{36H_b}{r^2h^2}(2x-sn)
  \left[\frac{r^2-s^2}{s}(R_r-H_b)+(b+x)(C-H_b)+H_b(2x-sn)\right]\le0,
\end{equation}
because $2x-sn=2x(S_s-R_r+C-H_b)/(S_s-H_b)$ has the same sign as each term in
brackets (negative on the left branch, positive on the right, zero at $x=1/k$).
Hence $\det A_1+\det B_1\le WE$ and $F_1\ge2F_0-3$ throughout the strip.

Similarly, since $B_1=(A_1+B_1)-A_1$ with $A_1+B_1$ of rank one, expanding
$\det A_1-\det B_1=\bigl(\begin{smallmatrix}b&-x\end{smallmatrix}\bigr)\operatorname{adj}(A_1)\frac2s\binom{A_r}{B_h}=\frac2s[A_r(A_1z_0)_2-B_h(A_1z_0)_1]$
and substituting $n=2xA_rs^2/(1-d_s)$ with $d_s=(s/h)^3$ gives
\begin{equation}\label{eq:circ-I2}
 \frac{s}{6A_r}(\det A_1-\det B_1)
 =2b\!\left(C-\frac{H_b}{h^2}\right)-\frac{s}{4r^2}
  +2x\frac{B_h}{A_r}\!\left(\frac{R_r}{r^2}-C\right)
  -2x\frac{d_s}{1-d_s}\!\left(\frac{A_r}{r^2}-\frac{B_h}{h^2}\right).
\end{equation}
On the left branch ($B_h>0$, $s>r$, $h<2$, $y^2<1/4$), we have
$(B_h/A_r)(R_r/r^2-C)<B_h/r^2$ and
$[d_s/(1-d_s)](A_r/r^2-B_h/h^2)>[H_b/(R_r-H_b)](A_r-B_h)/r^2=H_b/r^2$, so
\eqref{eq:circ-I2} is strictly less than
$2b(C-H_b/h^2)-(s+x)/(4r^2)=2b(Cy^2-H_b/h^2)<0$. On the right branch
($B_h<0$, $s<r$, $h>2$, $y^2>1/4$), every inequality reverses ($R_r/r^2-C<A_r/r^2$
multiplied by $B_h/A_r<0$ gives $>B_h/r^2$, while $d_s/(1-d_s)<H_b/(R_r-H_b)$
and $A_r/r^2-B_h/h^2<(A_r-B_h)/r^2$ are both positive so their product is
$<H_b/r^2$), making \eqref{eq:circ-I2} strictly greater than
$2b(Cy^2-H_b/h^2)>0$. At $x=1/k$, $\det A_1=\det B_1$. Combining with
\eqref{eq:circ-I1} yields $\min(\det A_1,\det B_1)\le\tfrac12 WE$, attained at
$A_1$ on the left and $B_1$ on the right.

\emph{Step 3: Sign and magnitude of $\delta_0=F/W-3/2$ on $1/4\le x\le1$.}
Writing $W=2R_r-\tfrac14+2(x/s)(R_r-H_b)$, on the left branch $x/s\le y$ and
$H_b\ge C$ give $W\le2(1+y)(R_r-C)$ and $F\ge6R_r(1-y^2)-9/16$, while on the
right both inequalities reverse. Their comparison difference factors exactly as
\[
 6R_r(1-y^2)-\frac{9}{16}-3(1+y)(R_r-C)
 =(1-2y)\!\left[3(1+y)R_r-\frac{3}{16}\right],
\]
whose bracket is positive since $R_r\ge2^{-3/2}$. Hence
$\operatorname{sgn}(\delta_0)=\operatorname{sgn}(1/k-x)$ throughout
$[1/4,1]$.

We next show $P=|\delta_0|\le7/6$, i.e.\ $F\le\frac83 W$ on the left and
$F\ge\frac13 W$ on the right. Set $u_r=H_b/R_r=(r/h)^3$. On the left, setting $h_0=\sqrt{1+(x+r)^2}$, the inequality $b\ge x+r$ gives
$h^2\ge h_0^2=2r^2(1+y)$; since $y\ge1/\sqrt{17}>6/25$, this yields
$r/h\le r/h_0<7/11$. Moreover $s>b/2$ (as $b\ge x+r>2x$) and $b>1$ give
$5bs>1+b^2$, so $(b-x)/(1+b^2)^{5/2}$ decreases in $b$; evaluating at the left
endpoint $b=x+r$ (where $s=r$, $h=h_0$, and $r>1$) gives
$sr^3/h^5\le r^4/h_0^5=(r/h_0)^5/r<(7/11)^5$.
Since $s\le k-1/4<3/2$ and $6/r^2-16/3-r^3/12\le96/17-16/3-1/12$, we obtain
\begin{align*}
 \frac{s(F-\frac83 W)}{R_r}
 &=s\!\left(\frac{6}{r^2}-\frac{16}{3}-\frac{r^3}{12}\right)
  +\frac{6sr^3}{h^5}-\frac{16}{3}x(1-u_r)\\
 &<\frac32\!\left(\frac{96}{17}-\frac{16}{3}-\frac{1}{12}\right)
  +6\!\left(\frac{7}{11}\right)^{\!5}
  -\frac{4}{3}\!\left(1-\left(\frac{7}{11}\right)^{\!3}\right)<0.
\end{align*}
On the right, set $\rho=b/x\in[k,3]$. Then $x\le1$ gives
$u_r\ge[2/(1+\rho^2)]^{3/2}$ and $h^2\le1+\rho^2$, while $6(\rho-1)\ge1+\rho^2$
(concave in $\rho$, positive at $k$ and $3$) and
$18/r^2-2-2r^3\ge7-4\sqrt2>4/3$, whence
\begin{align*}
 \frac{3(\rho-1)(F-\frac13 W)}{R_r}
 &=(\rho-1)\!\left(\frac{18}{r^2}-2-2r^3\right)-2
  +u_r\!\left(2+\frac{18(\rho-1)}{h^2}\right)\\
 &>\frac43(\rho-1)-2+5\!\left(\frac{2}{1+\rho^2}\right)^{\!3/2}.
\end{align*}
The convex function $(1+\rho^2)^{-3/2}$ lies above its tangent at $\rho=2$,
bounding the right-hand side below by the affine function
$\frac43(\rho-1)-2+\sqrt{8/5}\,[1-\frac65(\rho-2)]$, which is positive at
$\rho=1$ and $\rho=3$ (using $5/4<\sqrt{8/5}<4/3$). Thus $P\le7/6$ on $[1/4,1]$.

\emph{Step 4: The unified shape inequality by $b$-convexity.}
Partition $I=[0.24,0.708]\supset[1/\sqrt{17},1/\sqrt2]$ at
$(0.24,0.45,0.545,0.64,0.708)$ and assign on the four successive subintervals
the constant slopes $q\in\{17/40,0,-2/5,-4/5\}$, with
$A_*=\frac{35}{32}-\frac12 q^2-\frac32 q$ and $\mathcal H(x,b)=E-A_*W-qF$. Note
that $q=17/40$ is used only for $y\le0.45<1/2$ ($\beta\le3$), $q=0$ straddles
$y=1/2$, and $q\in\{-2/5,-4/5\}$ are used only for $y\ge0.545>1/2$ ($\beta\ge3$);
in every case $-1<q<6/5$ and $A_*>0$ (with $A_*\ge35/32$ on $\beta\ge3$). We
prove $\mathcal H(x,b)<0$ throughout $1/4\le x\le1$ and $b$ between $k$ and
$x+r$. Multiplying by $s=b-x>0$ and discarding terms affine in $b$ leaves
\[
 s\mathcal H(x,b)=(\text{affine in }b)+T_{34}(x,b)+\frac{36xA_r}{r^2}\phi(\xi),
\]
where $T_{34}(x,b)=2xA_*h^{-3}+(18-6q)(b-x)h^{-5}$, $\xi=(b-x)/h$, and
$\phi(\xi)=\xi^5/(1-\xi^3)$. We check that both terms are strictly convex in
$b$ at fixed $x\in[1/4,1]$. Put $\beta=b^2$ and $m_b=(\beta-1)/(2b)$, so the
two chart branches are $\beta\le3$, $x\le m_b$ and $\beta\ge3$, $x\ge m_b$,
with $1<\beta<6$ and $-1<q<6/5$. Direct differentiation gives
$\tfrac16 h^9\partial_b^2 T_{34}=xA_*(4\beta-1)(1+\beta)+5(3-q)L_1$ with
$L_1=b(4\beta-3)-x(6\beta-1)$. On $\beta\le3$, $x\le m_b$, we have
$L_1\ge b(4\beta-3)-m_b(6\beta-1)=(2\beta-1)(\beta+1)/(2b)$ and $A_*>0>-3/2$, so
$\tfrac32(\beta-1)(4\beta-1)/(2\beta-1)<\tfrac32\cdot2\cdot3=9<5(3-q)$ yields
$\partial_b^2 T_{34}>0$. On $\beta\ge3$, $x\ge1/k$ gives $q\le0$ and
$A_*\ge35/32$, while $6\beta-1-\sqrt\beta(4\beta-3)$ decreases for $\beta\ge3$
from $17-9\sqrt3<2$, giving $L_1>-2x$ (as $x\le1$) and
$\tfrac16 h^9\partial_b^2 T_{34}>44x-40x>0$.

For $\phi(\xi)$, set $t_0=\xi^3\in(0,1)$. Then $\phi'(\xi)>0$ and
$\xi\phi''(\xi)/\phi'(\xi)=4+6t_0(4-t_0)/[(1-t_0)(5-2t_0)]>4+\frac{18}{5}t_0$.
Since $\partial_b\xi=(1+bx)/h^3$ and
$\partial_b^2\xi=(x-3b-2b^2x)/h^5$, positivity of $\partial_b^2\phi(\xi)$
follows from positivity of
$Q_0+\frac{18}{5}\xi^3(1+bx)^2$, where
$Q_0=4-3\beta+(12-2\beta)bx+(6\beta-1)x^2$. Because $\beta<6$, $Q_0$ increases
in $x$; on $\beta\ge3$, $x\ge m_b$, $4\beta Q_0|_{x=m_b}=2\beta^3+3\beta^2-1>0$.
On $\beta\le3$, $Q_0|_{x=a}$ is concave in $b$ for $a\in\{1/4,1/3\}$, and
endpoint checks yield $Q_0|_{x=1/3}>0$ on $[1,k]$, $Q_0|_{x=1/4}>0$ on
$[1,3/2]$, and $Q_0|_{x=1/4}>-11/8$ on $[3/2,k]$. In the sole remaining region
$x\le1/3$, $b\ge3/2$, monotonicity of $\xi$ in $b$ gives
$\xi\ge(3/2-1/3)/\sqrt{13/4}>3/5$ and
$\frac{18}{5}\xi^3(1+bx)^2>\frac{18}{5}(\frac35)^3(\frac{11}{8})^2>\frac{11}{8}$.
Hence $\partial_b^2(s\mathcal H)>0$, so $\mathcal H(x,b)<0$ throughout the
strip reduces to its two one-dimensional boundary curves $b=k$ and $b=x+r$.

Pass to $y\in I=[0.24,0.708]$, with $p=\sqrt{1-y^2}>0.706$,
$\sigma=\sqrt{(1-y)/2}\in(0.38,0.617)$, and $v_2=\sqrt{2(1+y)}=p/\sigma$,
denoting $y$-derivatives by primes. Along $b=k$ (subscript $1$) and $b=x+r$
(subscript $2$), setting $z_1=k-y/p$, $g_1=y(p^4-p/8)$, and
$f_1(z_1)=z_1^4/(8-z_1^3)$, we have
\begin{align*}
 E_1&=\tfrac{9}{16}+\tfrac94 y^2+9g_1f_1(z_1),\qquad
 F_1=6p^5-\tfrac{9}{16},\\
 W_1&=\frac{2k(p^3-1/8)}{z_1}=\frac{k}{2}(kp+y)\!\left(p^2+\frac{p}{4p+2}\right),\\
 E_2&=18\sigma^5+\tfrac94 y^2+\frac{18y(1-y)(p^3-1/8)}{v_2^3-1},\\
 F_2&=6p^5+6\sigma^5-\tfrac34,\qquad
 W_2=2(1+y)p^3-\tfrac14-2y\sigma^3,
\end{align*}
and $\mathcal H_i=E_i-A_*W_i-qF_i$. We show that $\mathcal H_1$ is strictly
increasing on $[0.24,0.45]$ and strictly convex on each of the three right
subintervals $[0.45,0.545]$, $[0.545,0.64]$, and $[0.64,0.708]$, while
$\mathcal H_2$ is strictly convex on each of the four subintervals.

First, both weights are strictly concave throughout $I$. Expanding $W_1$, the
first two terms have combined second derivative
$\frac92(2y^2-1)/p-3ky<0$ (since $2y^2-1<0.003$ and $p>0.70$), while
$G(p)=p^2/(4p+2)$ satisfies $G''(p)=(2p+1)^{-3}$, giving
$G(p(y))''=[y^2-(p+1)(2p+1)]/[p^2(2p+1)^3]<0$, and $p/(4p+2)$ is decreasing
and concave in $y$, making $yp/(4p+2)$ strictly concave as well. Moreover,
logarithmic differentiation of $W_1=2k(p^3-1/8)/(k-t)$ in $t=y/p$ at $y=0.24$
($0.24<t<0.25$) has the sign of
$1-(1+t^2)^{3/2}/8-3t(k-t)/(1+t^2)<0$, so concavity gives $W_1'<0$ on $I$. For
$W_2$, direct differentiation gives
$W_2''=6(1+y)(2y^2-1)/p-12yp+3\sigma-3y/(8\sigma)<0$ (as $12yp>12(0.24)(0.70)$
and $\sigma<0.617$).

On $[0.45,0.708]$, we prove $E_1''>0$ and $E_2''>0$. For $E_1$, set
$\eta_1=z_1^3/(8-z_1^3)$, $M_1=4+3\eta_1$, and $w_1=1/(z_1p^3)$. Using
$z_1f_1'(z_1)/f_1=M_1$ and $z_1'=-p^{-3}$ yields
\[
 \frac{(g_1f_1)''}{f_1}
 =g_1''+(12+30\eta_1+18\eta_1^2)g_1w_1^2+M_1w_1B_1,
 \qquad B_1=p^2(7y^2-2)+\frac{2-y^2}{8p}.
\]
Here $g_1''=-12y+20y^3+y(3-2y^2)/(8p^3)>-3.6$,
$g_1w_1^2=y(1-\frac{1}{8}p^{-3})/(kp-y)^2$, and $(2-y^2)/(8p)\ge1/4$. On
$[0.45,0.5]$, monotonicity gives $g_1w_1^2>0.45(0.8)/1.1^2$, $B_1>-0.22$,
$0.23<\eta_1<0.31$, and $w_1\le w_1(1/2)=4/3$, so $(g_1f_1)''/f_1$ exceeds
$-3.6+(12+30\cdot0.23)\cdot0.45(0.8)/1.1^2-(4+3\cdot0.31)(4/3)(0.22)>0$. On
$[0.5,0.708]$, $B_1>0$ and $kp-y\le1$ give $g_1w_1^2\ge0.5(0.64)$ and hence
$(g_1f_1)''/f_1>-3.6+12(0.32)>0$, proving $E_1''>0$.

For $E_2$, using $p^3=\sigma^3v_2^3$ and setting $d_2=(v_2^3-1)^{-1}$,
$\psi_2=y(1-y)d_2$, and $u_2=\frac18-\sigma^3$ yields
\[
 E_2=18(1+2y)\sigma^5+\tfrac94 y^2-18\psi_2u_2,\qquad
 E_2''=\tfrac92+\tfrac98\sigma(70y-25)-18(\psi_2u_2)'',
\]
where $d_2'=-3v_2d_2^2<0$, $0<d_2''=18v_2^2d_2^3-3d_2^2/v_2$,
$u_2'=\frac34\sigma$, and $u_2''<0$. On $[0.45,0.708]$, monotonicity in $v_2$
gives $d_2<0.26$, $|d_2'|<0.39$, and $d_2''<1.2$, whence
$|\psi_2''|<2(0.26)+2(0.42)(0.39)+1.2/4<1.15$ and
$\psi_2'=(1-2y)d_2+y(1-y)d_2'<0.10(0.26)<0.0261$ (and $\psi_2'<0$ for
$y\ge1/2$). Since $|u_2|\le1/8$, $u_2'<0.4$, and $\psi_2u_2''<0$, we obtain
$(\psi_2u_2)''<1.15/8+2(0.0261)(0.4)<1/4$, so $E_2''>\frac98\sigma(70y-25)>0$.
Because $F_1''=30p(4y^2-1)$ and $F_2''=F_1''+\frac{45}{8}\sigma$ are
nonnegative for $y\ge1/2$, while $A_*>0$ and $q\le0$ on all three right pieces
(with $q<0$ only on $y\ge0.545>1/2$), every term of $\mathcal H_i''=E_i''-A_*W_i''-qF_i''$ is nonnegative on each of
the three right subintervals $[0.45,0.545]$, $[0.545,0.64]$, and
$[0.64,0.708]$ with $E_i''>0$, establishing strict convexity of $\mathcal H_1$
and $\mathcal H_2$ on each of the three right subintervals.

On $[0.24,0.45]$ ($q=17/40$), we have $d_2<0.35$, $|d_2'|<0.63$,
$\psi_2''>-2(0.35)-2(0.52)(0.63)>-1.4$, $\psi_2'<(1-2y)d_2<0.183$,
$2\psi_2'u_2'<2(0.183)(\frac34\cdot0.617)<0.17$, and $-0.11<u_2<0$, giving
$(\psi_2u_2)''<1.4(0.11)+0.17<0.33$. Since $p>0.89$ and $\sigma<0.617$ give
$-F_2''=30p(1-4y^2)-\frac{45}{8}\sigma>26.7(1-4y^2)-3.5$, and $-A_*W_2''>0$,
convexity of $\mathcal H_2$ on $[0.24,5/14]$ (where $70y-25\le0$) follows from
\[
 \tfrac92+\tfrac98(0.62)(70y-25)+q[26.7(1-4y^2)-3.5]>18(0.33)=5.94,
\]
whose left-hand side is concave in $y$ and exceeds $5.94$ at $0.24$ and $5/14$.
On $[5/14,0.45]$, $70y-25\ge0$ and $u_2>-0.058$, so
$\frac92+q[26.7(1-4\cdot0.45^2)-3.5]>18[1.4(0.058)+0.17]$ yields
$\mathcal H_2''>0$ there as well.

Finally, for $\mathcal H_1$ on $[0.24,0.45]$ ($q=17/40$), since $-A_*W_1'>0$ it
suffices to prove $E_1'-qF_1'>0$. Passing to $t=y/p\in(0.24,0.51)$ (with
$z_1=k-t$ and $X=8/z_1^3-1$), differentiating in $t$ and multiplying by
$(1+t^2)^{7/2}/(9t)$ turns $E_1'-qF_1'>0$ into positivity of
\[
 \tfrac12(1+t^2)^{3/2}+\tfrac{10}{3}q
 +\frac{1-4t^2-(1-t^2)(1+t^2)^{3/2}/8}{t}\,f_1
 -(1+t^2)\!\left[1-\frac{(1+t^2)^{3/2}}{8}\right]f_1'(z_1).
\]
Substituting $f_1=z_1/X$ and $Xf_1'(z_1)=4+3/X$, multiplying by $X$, and
applying Bernoulli's inequality $(1+t^2)^{3/2}\ge1+\frac32 t^2$ together with
$(1-a)(1+a)^{3/2}\le1+a/2$ bounds the expression below by
\[
 \left(\tfrac{23}{12}+0.75t^2\right)X
 +\left(\tfrac78-4.1t^2\right)\frac{z_1}{t}
 -(0.875+0.69t^2)\!\left(4+\frac{3}{X}\right).
\]
Since the minimum of $8/z_1^3+20z_1/3$ equals
$(80/9)(3.6)^{1/4}>(80/9)(11/8)>20k/3+2/3$, we have $X\ge L_t:=(20t-1)/3$.
Replacing $X$ by $L_t$ and using $0.875k>1.515$, $4.1k<7.11$, and the
polynomial division
$3(0.875+0.69t^2)/L_t<0.3105(t+0.05)+0.395/(t-0.05)\le0.3105(t+0.05)+0.5/t$
(as $t\ge0.24$) leaves the lower bound
$5t^3+1.09t^2+5.35t+1.015/t-5.03$. Replacing the convex sum $5t^3+1.09t^2$ by
its tangent at $t=3/8$ bounds this below by $8.27t+1.015/t-5.712>0$ (by
AM--GM), proving $\mathcal H_1'>0$ on $[0.24,0.45]$.

By monotonicity on the first boundary's left piece and strict convexity on
every other piece, $\mathcal H_1,\mathcal H_2<0$ throughout $I$ reduces to
checking the two endpoints of each of the four subintervals
$(0.24,0.45,0.545,0.64,0.708)$ (the check at $0.24$ is redundant for
$\mathcal H_1$). Setting $D=10^5$, enclosing each radical $r_a=\sqrt{a}$ for
$a\in\{3,1-y^2,(1-y)/2,2(1+y)\}$ between
$r_{a,-}=\lfloor\sqrt{\lfloor D^2a\rfloor}\rfloor/D$ and
$r_{a,+}=r_{a,-}+1/D$ (giving $k_\pm,p_\pm,\sigma_\pm,v_{2,\pm}$ and
$z_{1,+}=k_+-y/p_+$), and letting $c=-$ for $q\ge0$ and $c=+$ for $q<0$, direct
rational evaluation confirms at both endpoints of all four subintervals that
\begin{align*}
 &\tfrac{9}{16}+\tfrac94 y^2
  +\frac{9y(p_+^4-p_-/8)z_{1,+}^4}{8-z_{1,+}^3}
  -\frac{2A_*k_-(p_-^3-1/8)}{z_{1,+}}
  -q(6p_c^5-\tfrac{9}{16})<-0.006,\\
 &18\sigma_+^5+\tfrac94 y^2
  +\frac{18y(1-y)(p_+^3-1/8)}{v_{2,-}^3-1}
  -A_*\bigl(2(1+y)p_-^3-\tfrac14-2y\sigma_+^3\bigr)\\
 &\qquad\qquad\qquad\qquad\qquad\qquad\qquad\qquad
  -q(6p_c^5+6\sigma_c^5-\tfrac34)<-0.006.
\end{align*}
Therefore $\mathcal H(x,b)<0$ throughout $1/4\le x\le1$, which gives
\begin{equation}\label{eq:circ-S2}
 \frac{E}{W}<\frac{35}{32}+q\delta_0-\frac{q^2}{2}\le\frac{35}{32}+\frac12 P^2.
\end{equation}

\emph{Step 5: Unified conclusion for Cases~A and~B.}
In Case~B ($D_A,D_B\le0$, $0<g<1$, $P<1/2$), the right-hand side
$h_P(g)=\sqrt{(1-g(\tfrac12-P))(1-4P^2)}$ of \eqref{eq:circ-upper-bound} is
concave on $g\in[0,1]$, so it lies below its tangent line at $g=1$. At $g=0$
that tangent intercept equals
$(\tfrac32+P)\sqrt{\tfrac12-P}\le\frac{3\sqrt2}{4}<1.07$, whereas
\eqref{eq:circ-S2} gives $F_0=3-E/W>3-\frac{35}{32}-\frac18=\frac{57}{32}>1.07$.
At $g=1$, \eqref{eq:circ-I1} and \eqref{eq:circ-S2} give
\[
 F_1\ge2F_0-3=3-\frac{2E}{W}>\frac{13}{16}-P^2
 =(1+2P)(\tfrac34-P)+(P-\tfrac14)^2
 \ge(1+2P)\sqrt{\tfrac12-P}=h_P(1),
\]
using $\sqrt{\frac12-P}\le\frac34-P$. Because $U/g=F_0+g(F_1-F_0)$ is affine
in $g$, it strictly exceeds the tangent at both endpoints and hence exceeds
$h_P(g)$ on $(0,1)$, contradicting \eqref{eq:circ-upper-bound}.

In Case~A ($D_A,D_B\ge0$), choose the block $X\in\{A,B\}$ with smaller
quadratic determinant ($X=A$ on $x<1/k$, $X=B$ on $x>1/k$, either at $x=1/k$).
By Step~2 and Step~3, $\det X_1\le\tfrac12 WE$ and
$2WF_{0,X}=3W-E+|WF_{0,A}-WF_{0,B}|\ge3W-E+2WP>0$ (as $E/W<\frac{35}{32}+\frac12(\frac76)^2<3$).
Thus $D_X=\alpha(-WF_{0,X}+\alpha\det X_1)\ge0$ forces $\det X_1>0$ and
\[
 g=\alpha W\ge\frac{W^2F_{0,X}}{\det X_1}\ge\frac{2WF_{0,X}}{E}
  \ge\frac{W(3+2P)}{E}-1.
\]
If $0\le P\le1/4$, then \eqref{eq:circ-S2} gives
$E/W<\frac{35}{32}+\frac1{32}=\frac98<\frac32$, so $g>3/(9/8)-1=\frac53>1$,
forcing instability by Step~1. If $1/4<P\le7/6$, then
$(1+\tfrac23 P)-(\tfrac{35}{32}+\tfrac12 P^2)=\tfrac12(\tfrac43 P-P^2-\tfrac3{16})>0$
(positive at both endpoints $1/4,7/6$ and concave), so \eqref{eq:circ-S2} gives
$E/W<1+\frac23 P$ and hence $g>(3+2P)/(1+\frac23 P)-1=2$, again forcing
instability by Step~1. This completes the proof for all $1/4<x<1$, including
the equilateral line.
\end{proof}

\section{Interval verification and ray recurrence for axisymmetric kites}
\label{app:kite-cert}

This appendix records the exact reversible half-period tests, projected Fourier
inequality, and imaginary-time pole-square identity supporting the finite-$e$
and near-collision certificates of Section~\ref{sec:kite}.

\subsection{Finite-eccentricity verification on \texorpdfstring{$[0,7/8]$}{[0,7/8]}}
In position and half-velocity coordinates, let $H$ carry the state from $0$ to
$\pi$, set $K=H^{-1}$, and let $C=\operatorname{diag}(Q,-Q)$ where $Q$ is the
shape reflection of Section~\ref{sec:kite}. Reflection gives
$M_e=CKCH$ and $CM_eC=M_e^{-1}$; denoting the $+1$ and $-1$ eigenspaces of $C$
by $E$ and $O$, the identity $KH=I$ yields
\[
  X=\tfrac14(2I-M_e-M_e^{-1})|_E=K_{EO}H_{OE},
                  \qquad I-X=K_{EE}H_{EE},
\]
which is the forward half-period reduction of
\cite[Proposition~3.5]{HWmultiplicity}. Complete unit-circle spectrum would
force every eigenvalue $x_j$ of $X$ (counted with algebraic multiplicity) into
$[0,1]$. Since $\det H=1$, Jacobi's complementary-minor identity in these two
four-dimensional spaces gives
\[
  D_0=\det H_{EO}\det H_{OE}=\prod_j x_j,\qquad
  D_4=\det H_{EE}\det H_{OO}=\prod_j(1-x_j),
\]
whence $D_0,D_4\in[0,1]$ and $D_0^{1/4}+D_4^{1/4}\le1$ by H\"older's
inequality, while summing $p(x_j)^2$, $x_jp(x_j)^2$, and $(1-x_j)p(x_j)^2$ for
real polynomials $p$ supplies polynomial trace tests on $X$ valid even when its
Jordan form is defective. At the large-$m$ face where $\alpha=1/\nu\to0$, the
limiting Kepler return satisfies $(M_0-I)^2=0$ and hence $X_0=0$; propagating
the differential equations for $(H-H_0)/\alpha$ and $(K-K_0)/\alpha$ transfers
the same tests to $X/\alpha$ with admissible root interval $[0,1/\alpha]$ for
physical $\alpha>0$.

Two supplementary criteria reduce the extent of interval propagation. First,
$\det R<0$ forces a positive real multiplier greater than one even at periodic
resonances by the periodic parity theorem \cite[Theorem~A]{HWmultiplicity},
which by Proposition~\ref{prop:kite-outer} settles the entire range
$0<n\le1/4$. Second, strict positivity of the physical operator
$-\partial_\theta^2-2J\partial_\theta+R/q_e$ at every unit twist excludes all
unit-circle multipliers. In the projected version of this test on an
eccentricity cell $a\le e\le b_e$, one first verifies $R\succeq R_*>0$ in a
common mass-orthonormal frame and uses $q_e^{-1}\ge(1+a)q_a^{-1}/(1+b_e)$;
letting $P$ retain Fourier modes $|j|\le N$ and writing $Q_a$ for
multiplication by $q_a$, the variational inverse formula
$Q_a^{-1}\succeq P(PQ_aP|_{\operatorname{ran}P})^{-1}P$ applied after
$R_*^{1/2}$ bounds the full form below by a finite matrix plus the free tail.
For $N\ge2$ and twist $|\xi|\le1/2$, the tail satisfies
$(j+\xi)^2-2|j+\xi|\ge5/4$, whereas on the retained modes the twist enters
through $(j+\xi)^2\pm2(j+\xi)$, so certifying the finite matrix above $I/256$
on a grid of step $1/8$ proves positivity across the intervals between
consecutive grid points by quadratic interpolation; the projected finite
test is documented in \path{anc/family/middle_e/PROJECTED.txt}, while a second
variant using the positive continuous-frequency symbol of a constant lower
potential is documented in \path{anc/family/lower_e/QUARTER_PROOF.txt} and
the scripts indexed in \path{anc/family/README.txt}.

The five closed eccentricity intervals have endpoints $0,1/4,1/2,5/8,3/4,7/8$,
with $x=\sqrt3 f$ on the main chart. Proposition~\ref{prop:kite-outer} covers
$f\le1/8$, $f\ge5/8$, and the corner chart ($x\ge\sqrt3-1/8$).
Each slab thus needs only the twelve interior seed rectangles. The logs in
\path{anc/family/} list all time steps, Taylor orders, and subdivision counts. For the finite-eccentricity
assertion of \hyperref[thm:C]{Theorem~C}(1), the certificates bound the
half-flow jointly in the two shape variables and $e$ by propagating quadratic
Taylor polynomials in these three real variables with an absolute remainder
absorbing discarded monomials and roundoff, bounding each local time-step tail
by a Cauchy estimate on a complex-time circle where $q_e$ stays bounded away
from zero and subdividing unsuccessful boxes into two closed half-boxes. For
each initial subbox, the verification table checks the binary-partition
identity $2L=N_v+1$, where $L$ is the number of terminal subboxes and $N_v$
the number of partition nodes. The identity is a consistency check. The
exhaustive initial cover and the two retained closed half-boxes at every
split ensure that each physical point lies in a terminal subbox. The tables
record zero unprocessed subboxes, and each terminal subbox either passes a
strict spectral test above or is covered by a separate geometric criterion.
The spectral tests then give an expanding multiplier by reciprocity. The
tests, arithmetic error bounds, and verification tables are indexed in
\texttt{anc/family/README.txt}, which also documents the validated binary64
and Arb arithmetic used in this supplement.

\subsection{Finite Fourier comparisons at collision}\label{app:kite-fourier}
For $R>0$, expand $y=(1-e^{i\theta})\sum_{n\in\mathbb Z}c_ne^{in\theta}$ in
the complexified Friedrichs form with $G_n=n^2I-2inJ$; Hardy's inequality
ensures $(c_n)\in\ell^2$ for $y\in H^1_0$, and Parseval's identity writes the
form divided by $2\pi$ as
\[
 2\sum_n c_n^*Rc_n+
 \sum_n(c_n-c_{n-1})^*G_n(c_n-c_{n-1}).
\]
Because $G_0=0$, the form decouples into two conjugate half-lines interchanged
by $c_n\mapsto\overline{c_{-1-n}}$. On $n\ge0$, retain $c_0,\ldots,c_N$
($N\ge1$): deleting the edge at $N+1$ yields a lower comparison with a
strictly positive tail (since $G_j\ge0$ for $j\ge2$ and $R>0$), whereas
setting $c_j=0$ for $j>N$ yields an upper comparison by restriction. By the
min--max principle, if both finite forms are nonsingular with the same
negative index, then the full form carries this index on each half-line and
has trivial kernel; equivalently, it suffices that a lower form have at most
$k$ nonpositive directions while a $k$-dimensional negative trial space
exists, since the lower comparison bounds every nonpositive subspace and the
trial space supplies the reverse negative-index bound. The two Parseval
identities justify these transformations on $H^1_0$ (and finite trial
sequences correspond to smooth functions vanishing at both endpoints), and the
same comparison of finite negative and nonpositive dimensions applies to the
real reflection sectors of the three-position reduced form whenever its
discarded tail is nonnegative with trivial kernel.

For $R=\diag(A,B)>0$, pass to the constant unitary gauge in which $G_n$ has
diagonal blocks $n^2I$ and off-diagonal blocks $2nI$, and put $U=(I,I)^T$,
$L=A^{-1}+B^{-1}$, and
\[
 H_-=R+G_1,\qquad H(j)=H_-+U(I+jL)^{-1}U^T .
\]
At fixed $v=c_1-c_0$, the lower form for $N=1$, the upper form for $N=1$, and
the lower form for $N=2$ reduce to $H_-$, $H(1)$, and $H(3)$, respectively:
setting $z=c_0+c_1$ and $h=2c_2$, the correction to $v^*H_-v$ for $N=2$ is
the minimum of $z^*Rz+h^*Rh/2+\|U^T(v+z-h)\|^2$ (with $h=0$ giving the $N=1$
upper form), and completing the square produces $(I+jL)^{-1}$ in both cases.
Let $e_0$ be a unit eigenvector for $a_0=\lambda_{\min}(A)$. Testing
$A+B=3I+gww^T$ on $w^\perp$ shows $0<a_0<3$ (since $B>0$), so on the
three-dimensional subspace $y\in\C e_0$ of pairs $(x,y)$, $H_-$ decomposes
into the positive restriction of $I+A$ to $e_0^\perp$ and the $2\times2$ block
$\bigl(\begin{smallmatrix}1+a_0&2\\2&1+e_0^TBe_0\end{smallmatrix}\bigr)$,
whose determinant is at least $(1+a_0)(4-a_0)-4=a_0(3-a_0)>0$; hence $H_-$
has at most one nonpositive direction. Writing $u=\tr A-3$, $v=\tr B-3$,
$d_A=\det A$, and $d_B=\det B$, the rank-one relation $\det(A+B-3I)=0$ gives
$\tr(AB)=uv+d_A+d_B$, so $H_->0$ precisely when $\Delta>0$, where
\[
 \Delta=\det H_-=\det[(I+A)(I+B)-4I]=d_A d_B+u d_B+v d_A-3uv .
\]
Because $H(3)\succeq H_-$, the condition $\det H(3)>0$ likewise ensures
positivity, whereas any negative finite trial (in particular $\det H(1)<0$)
certifies an invertible Friedrichs operator of negative index one on each
half-line; all of these tests yield $E_4\ne0$ via the full-degree Friedrichs
criterion.

\subsection{The imaginary-time pole-square identity and ray recurrence}

For the rectangles requiring the ray test in Section~\ref{subsec:kite-proof}, define the
normalized midpoint pairings
$d_{ij}=\pi^{-\kappa_i-\kappa_j}U_i^T B_Q U_j$ ($i,j\in\{1,2\}$), with
$B_Q=\bigl(\begin{smallmatrix}2JQ&-Q\\-Q&0\end{smallmatrix}\bigr)$ and $U_j$
the midpoint states of the $e=1$ Frobenius columns for the two largest
stiffnesses $r_1\ge r_2$. For opposite top parities $\eta_1=-1$, $\eta_2=1$,
the second exterior pairing is
$E_2=-\pi^{2(\kappa_1+\kappa_2)}(d_{11}d_{22}-d_{12}^2)$.
When $r_1>r_2$, the first is $E_1=-\pi^{2\kappa_1}d_{11}$, so
$d_{12}\ne0$ guarantees that at least one pairing is nonzero. We detect
$d_{12}\ne0$ without computing $d_{11}$ by continuing the two collision
solutions to an imaginary-time ray.

\begin{lemma}[Imaginary-time pole-square identity]\label{lem:pole-square}
Let $R=\diag(R_+,R_-)$ be a reflection-symmetric four-position stiffness matrix
with $J=\bigl(\begin{smallmatrix}0&I_2\\-I_2&0\end{smallmatrix}\bigr)$ and
$Q=\diag(I_2,-I_2)$. Suppose the two largest stiffness eigenvalues $r_1\ge r_2>0$
have opposite $Q$-parities ($\eta_1=-1$, $\eta_2=1$) and $0\le p_1-p_2<1$. Set
$X=(R_++R_-)/2$, $Y=(R_+-R_-)/2$, and let $f$ be the scalar invariant of
\eqref{eq:pole-log-square}. Whenever $f[X,Y]_{12}\ne0$, the mixed midpoint
pairing satisfies $d_{12}\ne0$ if and only if the two real leading ray vectors
$g_1,g_2\in\R^2$ along $t=-\mathrm is$ ($w=1-e^{-s}\uparrow1$) are linearly
independent.
\end{lemma}

\begin{proof}
Let \(x=\cot(t/2)\), \(\zeta=(1+ix)/2\), and \(H=iJ\). The collision
equation in the \(x\)-coordinate and its equivalent equation in the
\(\zeta\)-coordinate are
\[
 (1+x^2)y_{xx}+(2xI-4J)y_x-2Ry=0,\qquad
 \zeta(1-\zeta)y_{\zeta\zeta}+(I+2H-2\zeta I)y_\zeta+2Ry=0.
\]
In particular, \(x=i\) is the pole \(\zeta=0\) and
\(\zeta_t=-i\zeta(1-\zeta)\). We use physical states \((y,y_t)\)
and the bilinear Green form \(\Omega=\left(\begin{smallmatrix}2J&I\\-I&0
\end{smallmatrix}\right)\).

Write \(P=\operatorname{diag}(Q,-Q)\) at the midpoint, so \(B_Q=\Omega P\).
Let \(M_i\) be the positive monodromy about \(x=i\), based at \(x=0\).
Represent its loop by the positive real segment from \(0\) to a large
\(A\), the upper semicircle from \(A\) to \(-A\), and the negative real
segment back to \(0\). On the semicircle the local variable
\(t\sim2/x\) makes a clockwise half-turn. In the canonical \(j\)-th
Frobenius column, the position coefficient of \(t^{p_j+n}\) has
\(Q\)-parity \(\eta_j(-1)^n\), since \(Q\) commutes with \(R\) and
anticommutes with \(J\). Continuing \(t^{p_j}\) along this half-turn
therefore gives
\[
 M_i U_j=\ell_j P U_j,\qquad \ell_j=\eta_j e^{-i\pi p_j}.
\]
The minus sign in the velocity block of \(P\) is from time reflection.
Symplecticity of \(M_i\) and symmetry of \(B_Q\) give
\[
 \Omega(U_1,M_i^{-1}U_2)=\Omega(M_iU_1,U_2)
                       =-\ell_1 U_1^T B_Q U_2 .
\]
The conserved mutual Green pairing \(\Omega(U_1,U_2)\) vanishes by
the collision-end limit. Once \((M_i-I)^3=0\), as shown below,
\(M_i+M_i^{-1}-2I=(M_i-I)^2\), and hence
\begin{equation}\label{eq:pole-square}
 (\ell_2-\ell_1)U_1^T B_Q U_2
 =\Omega\bigl(U_1,(M_i-I)^2 U_2\bigr).
\end{equation}

In the orthonormal Hermitian bases \((e_j,\mp i e_j)/\sqrt2\) for the
\(\pm1\) eigenspaces of \(H\), the stiffness takes the block form
\(\left(\begin{smallmatrix}X&Y\\Y&X\end{smallmatrix}\right)\) with
\(X=(R_++R_-)/2\) and \(Y=(R_+-R_-)/2\), and with \(\theta=\zeta\partial_\zeta\)
the pole equation reads
\[
 \bigl[\theta(\theta+2H)-\zeta\{\theta(\theta+1)-2R\}\bigr]y=0.
\]
Its indicial exponent spaces at \(-2\), \(0\), and \(2\) are respectively
\(H_+\), \(\mathbb C^4\), and \(H_-\), each semisimple in the first-order
indicial system; hence the only chain of two logarithm transitions runs from
\(-2\) through \(0\) to \(2\), while a direct transition from \(-2\) to \(2\)
contributes at most a single logarithm. In a Frobenius series with exponent
\(p\), the coefficient at level \(s=p+n\) has indicial matrix \(s(s+2H)\) and
is forced by \(\{(s-1)sI-2R\}\) acting on the preceding coefficient, while at a
resonance a leading logarithm contributes the derivative of the indicial matrix.
Computing at levels \(0\) and \(2\) therefore gives the two adjacent logarithm
maps
\[
 \begin{split}
 L_{0,-2}
  &=(2H)^{-1}(-2R)(I-2H)^{-1}(2I-2R)\big|_{H_+},\\
 L_{2,0}
  &=\tfrac12\Pi_{H_-}(2I-2R)(I+2H)^{-1}(-2R).
 \end{split}
\]
Setting \(S=X-X^2+Y^2/3\) and \(T=Y(I-X)+XY/3\), these maps take the block forms
\(2\binom{S}{-T}\) and \(2(T^T,S)\), respectively, so their composition is the
skew matrix
\begin{equation}\label{eq:pole-log-square}
 \begin{aligned}
 K&=4(T^TS-ST)=4f[X,Y],\\
 f&=-1+\frac{2\operatorname{tr}X+(\operatorname{tr}X)^2-4\det X
                 -(\operatorname{tr}Y)^2}{3}
       +\frac{4\det Y}{9}.
 \end{aligned}
\end{equation}
Indeed, diagonalizing \(X=\operatorname{diag}(u,v)\) yields for the \((1,2)\)
entry of \(T^TS-ST\) the expression
\[
 (v-u)Y_{12}
 \left(1-\frac{2(u+v)+(u-v)^2-(\operatorname{tr}Y)^2}{3}
          -\frac{4\det Y}{9}\right),
\]
which coincides with \(f[X,Y]_{12}\).

For any solution \(U\), let \(c_-(U)\) denote its leading \(\zeta^{-2}\)
coefficient in the prescribed \(H_+\) basis along the stem, and let \(F_+(v)\)
denote the analytic solution with leading position \(\zeta^2v\) in the \(H_-\)
basis. Because the logarithm degree is at most two and differentiating
\(\log^2\zeta\) produces twice its coefficient, the two-step transition gives
logarithm-square term \(\frac12 F_+(Kc_-(U))\), and shifting \(\log\zeta\) by
\(2\pi i\) along the positive loop yields
\[
 (M_i-I)^3=0,\qquad (M_i-I)^2U=(2\pi i)^2 F_+(Kc_-(U)).
\]
To evaluate the pairing on the right-hand side of \eqref{eq:pole-square},
observe that \(\zeta_t=-i\zeta(1-\zeta)\) supplies the velocity factors \(2i\)
and \(-2i\) at the two leading levels, while \(J\) acts on \(H_-\) as
multiplication by \(i\) and the bilinear Euclidean pairing of the two chosen
\(H\)-bases is the identity; since all higher terms (including logarithmic
ones) vanish in the limit, we obtain \(\Omega(U,F_+(v))=-2i\,c_-(U)^T v\) and
consequently
\[
 \Omega\bigl(U_1,(M_i-I)^2U_2\bigr)=-2i(2\pi i)^2 c_-(U_1)^T K c_-(U_2).
\]

Equivalently, we may take the stem along \(t=-is\) (\(s>0\)) after turning from
the positive real \(x\)-ray toward \(x=i\coth(s/2)\) outside the pole, and set
\(w=1-e^{-s}\) so that \(\zeta=-(1-w)/w\). In the real gauge
\(y=\operatorname{diag}(I,-iI)Z\), the matrix \(H\) becomes
\(\widehat H=\left(\begin{smallmatrix}0&I\\I&0\end{smallmatrix}\right)\); we
normalize the two real ray columns by \(Z_j(w)\sim w^{p_j}v_j\) using the same
unit parity vectors \(v_j\) as in the physical Frobenius columns, and let
\(g_j\in\mathbb R^2\) denote the coordinates of
\(\lim_{w\uparrow1}(1-w)^2 Z_j(w)\) in the orthonormal \(\widehat H_+\) basis
\((e_k,e_k)/\sqrt2\), which exist and lie in that eigenspace by the regular
singular expansion. Since \(\zeta^{-2}=w^2/(1-w)^2\), each \(c_-(U_j)\) agrees
with \(g_j\) up to the continuation and gauge phases, which for
\(\eta_1=-1,\eta_2=1\) are \(ie^{-i\pi p_1/2}\) and \(e^{-i\pi p_2/2}\),
respectively. Combining
\[
 \ell_2-\ell_1=2e^{-i\pi(p_1+p_2)/2}
                   \cos\!\left(\tfrac{\pi}{2}(p_1-p_2)\right)
\]
with \eqref{eq:pole-square} and \eqref{eq:pole-log-square} yields
the exact normalization
\[
 |d_{12}|=
 \frac{16\pi^{\,2-\kappa_1-\kappa_2}\,
       |f[X,Y]_{12}|}
      {\left|\cos\!\left(\tfrac{\pi}{2}(p_1-p_2)\right)\right|}
       \,|\det(g_1,g_2)|.
\]
Hence, whenever \(f[X,Y]_{12}\ne0\) and \(0\le p_1-p_2<1\), the mixed reflection
pairing is nonzero if and only if the two leading coefficients \(g_1,g_2\) on
the imaginary-time ray are linearly independent.
\end{proof}

\begin{lemma}[A simple half-turn phase at $f=0$]\label{lem:top-half-turn}
Suppose $f=0$. If a top column $U$ has a simple half-turn phase
$\ell\ne\pm1$, then $\Omega(U,PU)\ne0$.
\end{lemma}
\begin{proof}
By \eqref{eq:pole-log-square}, $(M_i-I)^2=0$ and hence $M_i+M_i^{-1}=2I$.
Setting $T=PM_i$, the operator $T$ is anti-symplectic with $TU=\ell U$, and
the identity for $M_i$ implies that $P$ commutes with $T-T^{-1}$. Because
anti-symplecticity pairs the simple $\ell$-line with the simple
$-1/\ell$-line (which must be distinct, since a self-paired generalized
eigenspace is symplectic and even-dimensional), they span the nondegenerate
$P$-invariant two-plane $\ker(T-T^{-1}-(\ell-1/\ell)I)$. If
$\Omega(U,PU)=0$, then $PU=\pm U$ on this plane, whence $M_iU=\ell PU$ and
the sole eigenvalue $1$ of $M_i$ force $\ell=\pm1$.
\end{proof}
The half-turn phases are $\eta e^{-i\pi q}$ for the two indicial exponents $q$
of each stiffness of parity $\eta$ (persisting at resonances by triangularity
of Frobenius continuation), while nonreal exponents have phases off the unit
circle.

\paragraph{Diagonal pairing at a third-level resonance.}\label{par:third-resonance}
Suppose the selected positive exponent $3<p<7/2$ has parity $\eta$, both
parity blocks have simple spectra, and the relative eigenframe angle lies
strictly between $0$ and $\pi/2$. On $f=0$, its diagonal pairing is nonzero if
its half-turn phase is simple or if the only other occurrence of that phase is
an opposite-parity weak exponent $p-3$.

To handle this additional coincidence, let $q$ be the initial exponent with
stiffness $u=q(q-1)/2$, let $r=(q+3)(q+2)/2$ be the target stiffness in the
opposite parity, denote the remaining eigenvalues of the target and initial
parities by $a$ and $v$, and let $e,v_0$ be unit eigenvectors for $r,u$ in the
common frame. In $x=\cot(t/2)$, expanding $y=x^{-q}\sum c_nx^{-n}$ yields
\[
 [k(k-1)I-2R]c_n=-4(k-1)Jc_{n-1}-(k-2)(k-1)c_{n-2},\qquad k=q+n.
\]
The first two inverses carry nonzero denominators $T=q(q+1)-2r$,
$L=q(q+1)-2a$, $W=(q+2)(q+1)-2u$, and $V=(q+2)(q+1)-2v$ by the phase
exclusions, and their spectral decompositions together with
\eqref{eq:pole-log-square} reduce the third obstruction (up to orientation) to
\[
 O_3=\frac{576\,q(q+1)(q+2)\langle e,v_0\rangle f}{TLWV},
\]
whose explicit expansion is recorded in
\path{anc/family/high_e/THIRD_LEVEL_RESONANCE.txt}.

Now hold the remaining three stiffnesses fixed, vary the selected stiffness
through the coincidence, and adjust the squared overlap $z$ so that $f=0$,
which produces a real-analytic family because
$\partial_z f=-4(r-a)(v-u)/9\ne0$. Let $U,Y$ be the collision columns of
exponents $p,1-p$ normalized in physical time, and set $\ell=\eta e^{-i\pi p}$.
Off the coincidence, $Y$ spans the $-1/\ell$-line of $T_0=PM_i$, so
$(T_0+\ell^{-1}I)PU=2U$ forces $PU\in\operatorname{span}(U,Y)$. For $Y$, the
level-three denominator $(q+3)(q+2)-2w$ (with $q=1-p$ and $w$ the opposite
weak stiffness) has a simple zero since $q+3>1/2$, while the numerator
vanishes there by the formula for $O_3$, allowing the coefficient to extend
analytically; because later inverses on the prescribed parity subspaces remain
regular with $O(n^{-2})$ bounds, the series converges on a common local disk
prior to midpoint continuation. Since $\Omega(U,Y)=1-2p\ne0$, the two-plane
remains nondegenerate with $PU\in\operatorname{span}(U,Y)$ at the coincidence,
and $PU$ cannot be proportional to $U$ because unipotence of $M_i$ and $P^2=I$
would force $\ell=\pm1$; hence $\Omega(U,PU)\ne0$.

\paragraph{Ray-coordinate basis and positive recurrence.}
To certify linear independence of $g_1,g_2$ on these rectangles, take $t=-\mathrm i\sigma$ ($\sigma>0$) and
$w=1-e^{-\sigma}$. Choose orthonormal stiffness eigenvectors $e_w,e_s$ in the
even parity plane in increasing stiffness order (eigenvalues $a_0<a_1$), set
$o_j=-Je_j$, and work in the four-vector real-gauge frame
$(e_w,-\mathrm io_w,-\mathrm io_s,e_s)$ corresponding to
$y=\diag(I,-iI)Z$. In this frame $\widehat H$ exchanges entries $1,2$ and
entries $3,4$, so the orthonormal $\widehat H_+$-basis defining $g_j$ has
coordinate vectors $(1,1,0,0)/\sqrt2$ and $(0,0,1,1)/\sqrt2$. Let $b_w<b_*$ be
the eigenvalues of the odd stiffness block $R_-$, and let $\vartheta$ be the
relative angle between the even and odd eigenbases, setting
$c=\cos\vartheta\ge0$ and $s=\sin\vartheta\ge0$ ($c^2+s^2=1$) with consistent
sign choices on each pair. The stiffness matrix $R$ then has outer diagonal
entries $a_0,a_1$ and central $2\times2$ block
$b_w I+(b_*-b_w)(c,s)^T(c,s)$, while the rank-one identity
\eqref{eq:kite-rank-one} ($\det(R_++R_--3I)=0$) yields
\[
 s^2=\frac{(a_0+b_*-3)(a_1+b_w-3)}{(a_1-a_0)(b_*-b_w)},
\]
and $|[X,Y]_{12}|=(a_1-a_0)(b_*-b_w)sc/2$. The two unit leading vectors at
$w=0$ for the odd-top ($r_1=b_*$) and even-top ($r_2=a_1$) columns are
$(0,c,s,0)^T$ and $(0,0,0,1)^T$ (both entrywise nonnegative). Substituting
$\zeta=-(1-w)/w$ into the pole equation yields the ray equation
$(1-w)Z_{ww}-(I+2\widehat H)Z_w=2RZ/w^2$; expanding
$Z_j(w)=w^{p_j}\sum_{n\ge0}z_n w^n$ with $k=p_j+n$ and $d=k(k+1)$ produces the
positive recurrence
\begin{equation}\label{eq:ray-recurrence}
 z_{n+1}=\frac{k}{k+1}\left(I-\frac{2R}{d}\right)^{-1}
         \left(I+\frac{2\widehat H}{k}\right)z_n
        =\frac{k+2}{k+1}\left(I-\frac{2R}{d}\right)^{-1}
         \frac{kI+2\widehat H}{k+2}\,z_n.
\end{equation}
Write $D(x)=(1-2x/d)^{-1}$. For $d>2b_*$ the resolvent has positive
outer diagonal entries $D(a_0),D(a_1)$ and central block
$D(b_w)I+[D(b_*)-D(b_w)](c,s)^T(c,s)$, so the recurrence preserves
coordinatewise nonnegativity. The normalized swap preserves the sums of
each adjacent pair $(1,2)$ and $(3,4)$. Call the first pair designated
for the odd-top column and the second for the even-top column.
The two designated sums of the series, multiplied by $(1-w)^2$, converge
to the corresponding $\sqrt2$-scaled coordinates of $g_1$ and $g_2$.

\begin{lemma}[Uniform separation on the imaginary-time ray]\label{lem:uniform-ray}
Use the ray frame with \(a_0<a_1\), \(b_w<b_*\) and \(a_1\le b_*\), allowing
equality between the two high stiffnesses. Assume \(a_0,b_w\in[L,W]\),
\(b_*-a_1\le\Delta\), \(b_*\le H\), \(p_j\in[p_0,P]\), \(s\le S\), and
\(c\ge c_0\). Each row below gives an envelope and strict upper bounds
\((u_1,u_2,E)\) for the two ratios after twenty steps and the tail factor.
All decimals denote exact rationals.
\begin{equation}\label{eq:ray-envelope}
\begin{array}{c|rrrrrrrr|rrr}
 &S&L&W&\Delta&p_0&P&H&c_0&u_1&u_2&E\\ \hline
 \mathrm A&.20&-.35&.16&.80&3&3.43&4.16&.979&.675&.513&1.490\\
 \mathrm B&.253&-.17&.16&.44&3.23&3.43&4.16&.967&.758&.420&1.461
\end{array}
\end{equation}
Then $g_1$ and $g_2$ are linearly independent.
\end{lemma}
\begin{proof}
At step \(i\), normalize the resolvent in each column by its value at that
column's seed stiffness \(p(p-1)/2\), so that its eigenvalue at stiffness \(x\)
becomes
\[
 W_i(p,x)=\frac{(i+1)(2p+i)}{(p+i)(p+i+1)-2x},
\]
which decreases in \(p\) across the weak interval because its \(p\)-derivative
carries the sign of \(-2p^2-(2p-1)i-4x\); its weak entries before the central
rotation are therefore bracketed by \(a=W_i(P,L)\) and \(w=W_i(p_0,W)\). The
normalized central strong eigenvalue equals \(1\) in column one and is at most
\(R=(1-2\Delta/[(i+1)(2p_0+i)])^{-1}\) in column two (take \(R=1\) in column
one and set \(G=R-a\)), whence the sole cross entry is bounded by \(SG\), the
rotated central weak diagonal by \(w+S^2G\), the left designated strong
diagonal in column one below by \(1-(1-a)S^2\), and the right designated
strong diagonal in column two by \(1\).

Since the normalized swap \((kI+2\widehat H)/(k+2)\) is affine in
\(1/(k+2)\), applying it to given upper and lower vectors at \(k=p_0+i,P+i\)
and taking componentwise maxima \(u\) and minima \(v\) yields the next upper
vector
\[
 (wu_1,\ Ru_2+SG u_3,\ SG u_2+(w+S^2G)u_3,\ u_4),
\]
while for the next lower vector we retain only the designated pair, namely
\((av_1,(1-(1-a)S^2)v_2)\) in column one and \((av_3,v_4)\) in column two.
Starting from upper and lower vectors \((0,1,S,0)\) and \((0,c_0,0,0)\) in
column one and \((0,0,0,1)\) for both in column two, dividing the upper
non-designated pair sum by the lower designated sum after twenty updates
reproduces the tabulated rational bounds.

For subsequent steps, the unnormalized resolvent diagonals lie between
\(D(L)\) and \(D(H)\) while the cross entry is at most \(S[D(H)-D(L)]\), where
\(D(x)=(1-2x/[k(k+1)])^{-1}\); because the swap preserves pair sums, either
pair ratio obeys \(r_{\rm new}+S\le[D(H)/D(L)](r+S)\). Applying
\(\log(1+v)\le v\) and telescoping \(1/[k(k+1)]\) bounds the remaining tail
factor by \(\exp T\le(1-T/512)^{-512}<E\), where \(k_0=p_0+20\) and
\[
 T=\frac{2(H-L)}{k_0[1-2H/(k_0(k_0+1))]}.
\]
Both table rows and the strict product bounds
\(\bigl((u_1+S)E-S\bigr)\bigl((u_2+S)E-S\bigr)<.952,.894\) replay in
\path{anc/family/high_e/uniform_ray_bounds.py}. Because the original
designated sums grow at least linearly (their step factors are at least
\((k+2)D(L)/(k+1)\) with \(\prod_{i\ge0}D(L)>0\)), multiplying by
\((1-w)^2\) in the ray limit removes every finite prefix while preserving the
ratio bounds; positivity of both designated limits and a product strictly
below \(1\) then imply linear independence of \(g_1\) and \(g_2\).
\end{proof}

\paragraph{Ordering the two largest stiffnesses up to the Kepler endpoint.}
For $M=A,B$, write $M=M_0+\alpha M_1$ in the quotient coordinates of
Appendix~\ref{app:kite-circ}, Step~2, and define
\[
 \begin{aligned}
 T_M&=\operatorname{tr} M_1,&
 L_M&=\operatorname{tr}(\operatorname{adj}(M_0)M_1),\\
 J_M&=6T_M-4L_M+\alpha(T_M^2-4\det M_1),&
 G_M&=\tfrac12\left(T_M+\frac{J_M}{3+\sqrt{9+\alpha J_M}}\right).
 \end{aligned}
\]
Because $M_0$ has eigenvalues $0$ and $3$, rationalizing the square root gives
the exact ordered eigenvalues $3+\alpha G_M$ and $\alpha(T_M-G_M)$, and
writing $\alpha=(1-t)/d_0$ with the positive regularized denominator
$d_0=(1-t)\nu$ extends these formulas continuously to $t=1$. By Steps~2--3 of
Appendix~\ref{app:kite-circ}, both blocks share the same trace and determinant
along $x=1/\sqrt3$ for $t<1$, so $G_A-G_B$ vanishes there (and at $t=1$ by
continuity), while directed Taylor arithmetic on four equal $x$-intervals in
$[0.30,0.89]$ crossed with $[0.70,1]$ certifies $\partial_x(G_A-G_B)>0.15$;
hence the difference of the two upper stiffnesses factors as
$(1-t)(x-1/\sqrt3)K(x,t)$ with $K>0$ across the closed strip.

On $0.99\le t\le1$, three equal $x$-intervals suffice to enclose both upper
eigenvalues in $[3,3.127]$ (with positivity of $G_A,G_B$ giving the lower
endpoint $3$ directly without catastrophic cancellation), both lower
eigenvalues in $[-0.059,0.015]$, and $s^2<0.00026$ via
\[
 s^2=\frac{\alpha^2(T_A-G_A+G_B)(T_B-G_B+G_A)}
 {(3+\alpha(2G_A-T_A))(3+\alpha(2G_B-T_B))};
\]
these regularized bounds (including the limiting face $t=1$) place the strip
inside row~A of \eqref{eq:ray-envelope}.

\paragraph{From the ray envelopes to near-collision escape.}
At every physical point in either envelope on this strip, noncommutation from
Appendix~\ref{app:kite-circ}, Step~1, ensures $sc>0$ and $[X,Y]_{12}\ne0$;
order the parity blocks so that $b_*\ge a_1$. If the two weak stiffnesses have
opposite strict signs, then $\det R<0$, whereas if both are nonnegative, then
\[
 f=\frac{(\operatorname{tr}A-3)(\operatorname{tr}B-3)}{3}
     +\frac{2(\det A+\det B)}{9}>0,
\]
because the upper stiffnesses are at least $3$, any positive weak stiffness
gives a positive determinant, and when both weak stiffnesses vanish, strict
mixing in the rank-one formula for $s^2$ forces both upper stiffnesses above
$3$.

If instead both weak stiffnesses are nonpositive, the two factors
$a_0+b_*-3$ and $a_1+b_w-3$ in that same rank-one formula have strictly
positive product and sum $g>0$, forcing both upper stiffnesses above $3$ and
hence $3<p_j<7/2$. Because real weak exponents lie in $[0,1]$, their sole
possible coincidence with a top half-turn phase has difference $3$ and
opposite parity (while the other top exponent differs by less than $1/2$ and
differences with complementary top exponents lie in $(5,6)$); thus at $f=0$
either Lemma~\ref{lem:top-half-turn} or the third-level resonance argument
gives a nonzero selected diagonal pairing, whereas at $f\ne0$
Lemma~\ref{lem:uniform-ray} and the pole-square identity give $d_{12}\ne0$,
so whenever the top rates are unequal we obtain $E_1\ne0$ or $E_2\ne0$.

Finally, at equal top rates the ordering result forces the physical point onto
the equilateral axis. Multiplication by $i$ in the triangular Fourier mode of
Section~\ref{sec:equilateral} induces a real symplectic map $\mathcal I$ on
states that commutes with the differential equation and anticommutes with
reflection $P$, so taking $U_2=\mathcal I U_1$ yields $d_{22}=-d_{11}$ (via
$B_Q=\Omega P$) and hence $\det(d_{ij})=-d_{11}^2-d_{12}^2<0$, giving
$E_2\ne0$ and a neighborhood of uniform escape from the separated top
two-plane.

\section{Positive-tensor recursion for large central mass on the equilateral axis}
\label{app:eq-tail}

We now prove Proposition~\ref{prop:eq-large}. Shifting time by $\pi$ so that
the Kepler denominator becomes $1+e\cos t$, keep $u,H,Z$ from
Section~\ref{sec:equilateral} and set $p=(e/(1+\sqrt{1-e^2}))^2$,
$y=-\exp(it)/\sqrt p$, and $D=y\partial_y$ for $0<p<1$. In the coordinates
$(w,Dw)$, the original and bilinear adjoint equations have generators $A_o+kS$
and $A_d+kS$, where
\[
 A_o=\begin{pmatrix}0&I\\0&2Z\end{pmatrix},\quad
 A_d=\begin{pmatrix}0&I\\0&-2Z\end{pmatrix},\quad
 S=\begin{pmatrix}0&0\\H&0\end{pmatrix},\qquad
 k=\frac{(1+p)y}{(1-y)(1-py)} ,
\]
and the bilinear pairing has matrix
$G=\left(\begin{smallmatrix}-2Z&I\\-I&0\end{smallmatrix}\right)$ with the
adjoint variable on the left. Writing the transported monodromy at zero as
$\exp(2\pi i u L)$ via its nilpotent logarithm (whose even resonant steps among
the indicial exponents $-2,0,0,2$ yield $(uL)^3=0$) and setting $T=LG^{-1}$,
differentiation gives $DT=A_oT+TA_d^T+k(ST+TS^T)$. At the second enclosed pole
the residue is $R=-(1+p)S/(1-p)$ with $R^2=0$, so its local monodromy in the
real-analytic Frobenius gauge is $I+2\pi iR$; taking the real trace of the
product leaves only the constant and the product of the two linear logarithm
terms (as $L$ and $L^2$ are traceless), giving
\[
 \Re\tr M_{\C}=4+4\pi^2u\frac{1+p}{1-p}\,
       \lim_{y\uparrow1}\tr(H T_{11}(y)).
\]
Here $T_{11}=L_{12}$ is the position block, which has a finite limit as
$y\uparrow1$ because conjugation by $I+R\log(1-y)$ leaves the upper-right block
unchanged while the analytic gauge contributes $O((1-y)\log^2(1-y))$.

Expand $T/(1+p)^2=\sum U_j y^j$, which is analytic on $|y|<1$ by regular
origin continuation up to the next pole. Putting $F_j=(1+p)(SU_j+U_jS^T)$,
$C_3=E_3=F_2$, and $C_j=pC_{j-1}+F_{j-1}$, $E_j=E_{j-1}+C_j$ for $j\ge4$,
coefficient comparison yields $(j-A_o\,\cdot-\cdot\,A_d^T)U_j=E_j$ for every
$j\ge5$, while \path{anc/equilateral-tail/tail12.py} records the exact resonant
coefficients through degree four in the indicial basis (including the
$e^2=4p/(1+p)^2$ term at degree four).

To construct an invariant two-sided positive cone, transform each tensor by
$U\mapsto QUQ^T$, where $Q=\diag(B,I)$ and
$B=\left(\begin{smallmatrix}1&3/2\\1&0\end{smallmatrix}\right)$. In both free
generators the upper-right block becomes $B$ while the diagonal velocity block
remains unchanged, so solving the free coefficient equation in descending row
and column order uses nonnegative couplings and strictly positive divisors for
all $j\ge5$. The interaction acquires lower-left block $HB^{-1}$ (with right
block $(HB^{-1})^T$), the trace contracts the transformed position block with
$B^{-T}HB^{-1}$, both weight matrices are entrywise positive on
$0\le u\le17/250$ (as verified below), and the position--position blocks of
$QC_jQ^T$ and $QE_jQ^T$ vanish identically.

To rationalize the mass dependence in the recurrence, introduce
$t=\sqrt{(1+\sigma u)/(1-u)}-1$, so that
\[
 u=\frac{2t+t^2}{(1+t)^2+\sigma},\qquad
 c=\frac{3(1+\sigma)(1+t)}{2((1+t)^2+\sigma)} ,
\]
mapping the physical interval into $0\le t<T=9/50$. Setting $t=Tz/(1+z)$ with
$z\ge0$ and $D=(1+(1+T)z)^2+\sigma(1+z)^2$, multiplication by $D^{j-1}$ clears
the denominators of $U_j,C_j,E_j$ at their respective orders, while $D^{12}$
clears the denominator of the partial trace
$S_{12}=\sum_{j=2}^{12}\tr(H(U_j)_{11})$.

The finite verification in \path{anc/equilateral-tail/tail12.py} works
in ordinary powers of the two independent variables $z,p$: after clearing
denominators, every coefficient of $QU_{12}Q^T$, of the nonstructural entries
of $QC_{12}Q^T$ and $QE_{12}Q^T$, and of $S_{12}-1/50$ is strictly positive
across its respective degree range (41 tensor and trace polynomials totaling
10,395 positive coefficients), and the numerator coefficients of the weight
entries in $HB^{-1}$ and $B^{-T}HB^{-1}$ are likewise strictly positive. This
single check establishes $S_{12}>1/50$ and the inductive starting signs for all
$p\in[0,1]$ across the entire mass interval. Induction then yields
$QU_jQ^T\ge0$ entrywise for every $j>12$, so the positive trace weight makes
all subsequent contributions nonnegative; letting $y\uparrow1$ gives
\[
 \Re\tr M_{\C}\ge4+\frac{4\pi^2 u(1+p)^3}{50(1-p)}>4 .
\]
At every finite mass this strict lower bound persists at $p=0$ by continuity,
and because $m\ge8$ implies $0<u\le(1+8\sqrt3)^{-1}<17/250$, one of the four
complex multipliers, and hence a multiplier of the real essential return, has
modulus strictly greater than one.

\begin{corollary}[A trace bound on the centered equilateral branch]\label{cor:eq-trace-bridge}
For $1/(3\sqrt3)\le m\le5\sqrt3$ and $0\le e<1$, the complex modal return
satisfies $|\tr M_{\C}|>8$ and $\rho(M_{\C})>2+\sqrt3$.
\end{corollary}
\begin{proof}
Set $A=uL$, $T^{(j)}=A^jG^{-1}$, and $t_p=(1+p)/(1-p)$, noting that both
tensors satisfy the recurrence above. Because $A^3=R^2=0$, retaining the
quadratic term in $\exp(2\pi iA)$ during the two-pole calculation yields
\[
 \tr M_{\C}=4+4\pi^2t_p\lim_{y\uparrow1}\tr\bigl(H T^{(1)}_{11}\bigr)
              +4\pi^3 i t_p\lim_{y\uparrow1}\tr\bigl(H T^{(2)}_{11}\bigr),
\]
where the endpoint limit argument for $T_{11}$ applies identically to both
position blocks. Writing $\kappa=\sigma/2$ and
$B=9-6\sigma+(39+15\sigma)u/2$, squaring the second-order resonance matrix
produces the leading degree-four term of $T^{(2)}$ with coefficient
\[
 \frac{u^2(1+p)^4c\kappa B}{36}\,(1,0,2,0)^T(0,-1/2,0,-1).
\]
After factoring out the scalar and reversing the sign, this coefficient is
entrywise nonnegative, an order preserved by the free resolvents from degree
five onward, the interaction, and the trace contraction; since
$t_p(1+p)^4\ge1$, evaluating at $p=0$ with any fixed entrywise minorant
$0\le H_0\le H$ bounds $|\Im\tr M_{\C}|$ below after multiplying by
$4\pi^3u^2c\kappa|B|/36$.

Throughout $1/16\le u\le3/4$, we may take $H_0$ with all entries equal to
$3/2$, for which the comparison tensor is the outer product of the original
solution $x\sim y^2(1,0)^T$ and the adjoint solution obtained by exchanging
the two coordinates and dividing by two. Setting $g=x_1+x_2$ gives
$D(x_1-x_2)=2g$ and $(D^2-4)g=3yg/(1-y)$, whence
$g=y^2\sum_{j\ge0}12y^j/[(j+3)(j+4)]$ and the limiting trace equals
$3g(1)^2/4=12$. Since $u^2|B|$ attains its minimum on $[1/16,3/10]$ at an
endpoint and on $[1/3,3/4]$ at $u=1/3$ (where $u^2|B|>2/25$ as $\sigma<21/5$),
combining $c\ge3/2$, $\kappa>2$, and $\pi>3$ gives $|\Im\tr M_{\C}|>8$ across
$[1/3,3/4]$.

On the left interval $[1/16,3/10]$, note first that $Df=2g$ for $f=x_1-x_2$
gives $f(1)=\sum_{n\ge2}24/[n(n+1)(n+2)]=2$, so before the adjoint division
by two the base columns at $y=1$ are $X_0=(3,1)^T$ and $Y_0=(1,3)^T$. By
concavity of $c^2$ and its endpoint values, $H$ dominates
$H_*=\bigl(\begin{smallmatrix}13/8&13/8\\13/8&3/2\end{smallmatrix}\bigr)$
entrywise, whose first row equals $13/12$ times that of $H_0$; a single
coefficientwise comparison therefore scales the forced part of each first
coordinate by at least $13/12$ while fixing its leading term, yielding
$X\ge(19/6,1)^T$, $Y\ge(13/12,3)^T$, and $Y^TH_*X/2\ge15709/1152>68/5$ at
$y=1$. Because both endpoint values of $u^2|B|$ exceed $101/2000$ (using
$419/100<\sigma<21/5$), substituting $\pi>157/50$, $c\ge13/8$, and
$\kappa>419/200$ again gives $|\Im\tr M_{\C}|>8$.

On the remaining bridge $3/10\le u\le1/3$, transform only the adjoint position
coordinates by $U=\bigl(\begin{smallmatrix}1&3/4\\0&1\end{smallmatrix}\bigr)$,
so that the right free coupling becomes $U$, the interaction block $HU^{-1}$,
and the trace weight $U^{-T}H$. Using the rational parametrization
$\sqrt{(1+\sigma u)/(1-u)}=(179/100+(19/10)z)/(1+z)$ ($z\ge0$) covering this
mass interval and setting $D_7=E_7-(1+p)E_6$, the $24$ nonzero entries of the
transformed matrices $-E_7$ and $-D_7$ have bidegree $(12,5)$ in $(z,p)$ after
clearing positive factors. In exact arithmetic over $\mathbb Q(\sqrt3)$, the
ancillary script \path{anc/equilateral-tail/verify_exact_bridge.py} verifies
that for every power of $z$ the coefficients of $p^j$ and $p^{5-j}$ agree and
are strictly positive for $0\le j\le2$ ($936$ sign checks), establishing
$E_7,D_7\le0$ and hence $C_7\le0$ via $(1+p)C_7=pE_7+D_7$ for all
$0\le p\le1$, while $75+6$ additional sign checks certify $HU^{-1}>0$ entrywise
and $-36\sum_{n=2}^6\tr(H(T_n)_{11})/(1+p)^2>12$ for $T^{(1)}=\sum T_n y^n$.
The transformed tail from degree seven onward is therefore nonpositive, and
since $t_p(1+p)^2\ge1$, the partial-sum bound gives
$\Re\tr M_{\C}\le4-4\pi^2/3<-8$ for all $0\le p<1$ (including $p=0$ by
continuity). Finally, conjugate reciprocity yields
$|\tr M_{\C}|\le2(\rho+\rho^{-1})$ for $\rho=\rho(M_{\C})$, completing the
proof.
\end{proof}

\input{mass-estimates}

\subsection*{Declaration of generative AI and AI-assisted technologies in the manuscript preparation process}
During the preparation of this work, the authors used generative AI tools
to assist with language editing, mathematical derivations, symbolic algebra,
and the preparation and independent checking of verification programs.
After using these tools, the authors reviewed, verified, and edited the
manuscript and accompanying verification files as needed and take full
responsibility for the content of the publication.

{\footnotesize\medskip\noindent
Xijun Hu and Li Wu\\
School of Mathematics, Shandong University, Jinan 250100, P. R. China\\
\href{mailto:xjhu@sdu.edu.cn}{\texttt{xjhu@sdu.edu.cn}}\quad
\href{mailto:vvvli@sdu.edu.cn}{\texttt{vvvli@sdu.edu.cn}}\par}
\end{document}

%% file: dominant-mass.tex
\section{The sharp dominant-mass bound at the circular orbit}\label{sec:dominant-mass}

By Corollary~\ref{cor:convexity}, the dominant-mass assertion in Theorem~M
reduces to strictly convex central configurations. Relabel the four bodies so
that $m_1\ge m_2\ge m_3\ge m_4>0$ (resolving ties in either order) and set
$R=m_1/(m_2+m_3+m_4)$; the two heaviest bodies then form either a side or a
diagonal of the convex quadrilateral. We first record the finite interval
exclusions covering the adjacent ordering up to $R_*$ and the opposite ordering
up to $49/2$, and then exclude the remaining opposite-ordering band
$[49/2,R_*]$ purely analytically, including the limiting mass ratio $R_*$
itself. Throughout this section we work with all four squared exponents of the
eight-dimensional planar essential generator: since the circular monodromy at
$e=0$ is the exponential of this constant generator over one period, spectral
stability is equivalent to all four squared exponents being real and
nonpositive, with multiplicities allowed.

\subsection{Two preliminary exclusions}\label{subsec:mass-cert}
\begin{lemma}\label{lem:mass-cert}
For a strictly convex planar Newtonian central configuration of four
positive masses, spectral stability at the circular orbit implies
$R>49/2$. If the two largest masses are adjacent, it implies $R>R_*$.
\end{lemma}
\begin{proof}
We first set up the coordinate reduction and the sign tested in the finite
verification. Normalize the total mass and the squared angular speed to one,
write $\ell_{ij}=|q_i-q_j|$, and let $\Delta_i$ be the unsigned doubled area of
the triangle opposite vertex $i$. In mass coordinates, the scalar Newtonian
Laplacian has eigenvalues $0,1,1,1+\eta$: translations span its zero line, the
two centered position coordinates lie in the eigenspace with eigenvalue one,
and on the remaining one-dimensional orthogonal complement a unit vector $f$
has entries proportional to the signed opposite areas divided by $\sqrt{m_i}$.
Off the diagonal, the spectral decomposition yields
\[
 \ell_{ij}^{-3}-1=-\eta\, f_i f_j/\sqrt{m_i m_j}.
\]
Because the configuration is strictly convex, the signs of $f_i$ alternate
around the quadrilateral. If $\eta\le0$, then both diagonals would have length
at most one and all four sides length at least one, contradicting the strict
triangle inequalities at the intersection of the diagonals. Hence $\eta>0$,
every side is shorter than one, and both diagonals are longer than one.

Let $\mathcal A$ be the sum over the twelve corners of the four triangles,
\begin{equation}\label{eq:mass-angles}
 \mathcal A=\sum_i\ \sum_{\substack{j<k\\j,k\ne i}}
 \frac{m_jm_k\,\Delta_{ijk}^2}{\ell_{ij}^5\ell_{ik}^5},
 \qquad \Delta_{ijk}=|(q_j-q_i)\wedge(q_k-q_i)|.
\end{equation}
For the monic essential characteristic polynomial
$P(z)=z^4+c_3z^3+c_2z^2+c_1z+c_0$, where $z$ is the squared exponent in units
of the rotation frequency, the quadratic coefficient after centering the roots
is
\begin{equation}\label{eq:mass-newton}
 \mathcal N=c_2-\tfrac38c_3^2
   =9\mathcal A-\tfrac12-5h-\tfrac{19}{2}h^2,\qquad h=\eta/2 .
\end{equation}
Whenever all four roots $z_j$ are real,
$\mathcal N=-\tfrac12\sum_j(z_j-\bar z)^2\le0$ with
$\bar z=\tfrac14\sum_jz_j$, so $\mathcal N>0$ rules out all four roots being
real and therefore excludes spectral stability, whether any purely imaginary
frequencies are simple or multiple. The
geometric identity \eqref{eq:mass-newton} is derived in the next subsection.

For the finite verification, rescale the masses by $m_2$ so that they read
$(r,1,A,B)$ with $0<A,B\le1$, giving $R=r/(1+A+B)$. The four-dimensional charts
are parametrized by the separation of the two light bodies, the two squared
distances from the second primary to the light bodies, and the quotient of the
two primary heights over the light line divided by $r$; from these coordinates,
the stress relation reconstructs the remaining two distances to the light
bodies, the triangle areas, and the masses, while the distance between the two
primaries satisfies the remaining diagonal-product equation. The verification proceeds in
stages: preliminary cuts in the pair ratio $r=m_1/m_2$ exclude the adjacent
ordering through $r=25$ and the opposite ordering through $r=R_*$, using
Tomar's sharp convex Hessian comparison \cite{TomarSharp} together with his
fixed-order uniqueness and analytic dependence on the masses
\cite[Theorem~A and Corollary~B]{Tomar2026v2} for continuation in the adjacent
chart. Subsequent direct covers then eliminate $R\le20$ in the adjacent
ordering and $R\le23$ in the opposite ordering; all chart domains, initial
inequalities, lower-threshold programs, and replay instructions are archived in
\path{anc/mass/README.txt}.

Table~\ref{tab:mass-cover} summarizes the final four covers closing the
remaining bands. In each run the input intervals enclose both endpoints, all
reconstructed quantities are enclosed using outward rounding, and the two final
closure runs also apply interval contraction to the diagonal-product equation
whenever its derivative enclosure excludes zero. At every terminal leaf either
a physical constraint fails or a strictly positive Newton gap $8\mathcal N$ is
certified (possibly via a lower bound retaining selected positive triangle
terms), leaving zero undecided boxes across all four covers, with the specified
upper endpoints included.
\begin{table}[htbp]
\centering\small
\caption{Final finite covers for the two mass orderings. The endpoint
$R_*$ is enclosed as an algebraic number. The programs and arithmetic
conventions are given in \texttt{anc/mass/total24/}.}\label{tab:mass-cover}
\begin{tabular}{@{}llrrr@{}}\toprule
Heaviest pair & Range of $R$ & Boxes tested & Infeasible leaves & Strict leaves\\
\midrule
Adjacent & $[20,24]$       & $4\,166\,647$ & $1\,044\,088$ & $1\,039\,236$\\
Opposite & $[23,24]$       & $404\,121$    & $79\,293$     & $122\,768$\\
Adjacent & $[24,R_*]$      & $5\,307\,519$ & $1\,391\,136$ & $1\,262\,624$\\
Opposite & $[24,49/2]$     & $1\,036\,925$ & $152\,173$    & $366\,290$\\
\bottomrule\end{tabular}
\end{table}
\end{proof}

\subsection{Two geometric obstructions for circular stability}
For any strictly convex planar four-body central configuration normalized as
above, define the moment of inertia $I=\sum_{i<j}m_im_j\ell_{ij}^2$ and, for
each unordered triangle $\tau$, set
\[
 W_\tau=\Delta_\tau^2\prod_{i\in\tau}m_i,\qquad
 K_\tau=\sum_{i\in\tau}
 \frac{\ell_{ij}^2+\ell_{ik}^2-\ell_{jk}^2}{\ell_{ij}^5\ell_{ik}^5},
 \qquad \bar K=\frac{\sum_\tau W_\tau K_\tau}{\sum_\tau W_\tau},
\]
where $\{j,k\}=\tau\setminus\{i\}$ in each summand.

\begin{lemma}\label{lem:mass-obstruct}
For a strictly convex planar Newtonian central configuration of four positive
masses, spectral stability at the circular orbit requires both $\mathcal N\le0$
and $4u\le h^2$, where $4u=9I\bar K-1$.
\end{lemma}
\begin{proof}
Let $\theta_{ij}$ denote the direction angle of the edge $ij$ and put
$v_{ij}=\sqrt{m_j}e_i-\sqrt{m_i}e_j$. Introduce the matrices
\[
 L=\sum_{i<j}\ell_{ij}^{-3}v_{ij}v_{ij}^{T},\qquad
 C=\sum_{i<j}\ell_{ij}^{-3}e^{2\mathrm i\theta_{ij}}v_{ij}v_{ij}^{T}.
\]
In the difference $\tr L^2-\|C\|_F^2$, identical edges cancel and disjoint
edges have zero inner product, while each pair of incident edges enclosing an
angle $\theta$ leaves $2(1-\cos 2\theta)$ times the product of their weights
and squared vector inner product; summing over all pairs yields $4\mathcal A$.
For the centered complex position vector
$Q_i=\sqrt{m_i}(q_{i,x}+\mathrm i q_{i,y})$, centrality implies $C\bar Q=Q$.
After removing translations and the complex line spanned by $Q$, the antilinear
stiffness is represented by a symmetric $2\times2$ matrix $B$ with
$\|B\|_F^2=(9/4)(\|C\|_F^2-1)$, while the complex-linear stiffness has
eigenvalues $3/2$ and $3/2+h$. Choose the unitary basis whose first vector is
the normalized component of $\bar Q$ orthogonal to $Q$ and whose second vector
is the stress eigenvector $f$. Writing $X=BB^*$, $u=2-X_{11}$,
$v=2+4h-X_{22}$, and $\gamma=|X_{12}|^2-h^2|B_{12}|^2$, and setting
$a_1=3/2$, $a_2=3/2+h$, $q_i=(z-a_i)^2+4z$, and
$q_{12}=(z-a_1)(z-a_2)+4z$, the conjugate-block determinant takes the form
\[
 q_1q_2-|B_{11}|^2q_2-|B_{22}|^2q_1-2|B_{12}|^2q_{12}
       +|\det B|^2 .
\]
Substituting $2q_{12}=q_1+q_2-h^2$ and shifting to $w=z+1/2$ yields
\begin{equation}\label{eq:mass-affine-polynomial}
 P(z)=(w^2+u)((w-h)^2+v)-\gamma .
\end{equation}
Consequently $\mathcal N=u+v-h^2/2$, and substituting $\tr L^2=3+4h+4h^2$
establishes \eqref{eq:mass-newton}.

By the Gram determinant of $(1,q_x,q_y)$ with mass weights,
$\|\bar Q-\operatorname{proj}_Q\bar Q\|^2=4\sum_\tau W_\tau/I$. To evaluate
$X_{11}$, we expand $\|Q\|^2-\|C^*\bar Q\|^2$ vertex by vertex: the two
harmonics have degrees one and three with edge coefficients
$\sqrt{m_i}m_j/\ell_{ij}^2$, and the trigonometric identity
$\cos\theta-\cos3\theta=4\cos\theta\sin^2\theta$ yields
$4\sum_\tau W_\tau K_\tau$. Because $C\bar Q=Q$, the projection terms cancel;
dividing by the Gram norm and multiplying by $9/4$ gives $4u=9I\bar K-1$.

Finally, suppose that all four squared exponents are real and nonpositive.
Their sum forces $h\le1$ and their variance gives $u+v\le h^2/2$. If
$u>h^2/4$, then $u>v$, $|B_{11}|\le\sqrt2$, and
$|B_{22}|^2-|B_{11}|^2=4h+u-v>4h$, whence $|B_{22}|>|B_{11}|+h$ and the reverse
triangle inequality applied to $X_{12}$ yields $\gamma\ge0$. When $\gamma=0$,
the factor $w^2+u$ in \eqref{eq:mass-affine-polynomial} already has nonreal
roots. When $\gamma>0$, dividing $P$ by $w^2+u$ on the real axis gives a
function with a unique, nondegenerate minimum: its derivative is negative for
$w\le0$ and positive for $w\ge h$, while its critical points in $(0,h)$ solve
\[
 \gamma=(h-w)(w^2+u)^2/w .
\]
Because $3hw^2-4w^3-hu<0$ throughout $(0,h)$ whenever $u>h^2/4$, the right-hand
side is strictly decreasing there, so $P$ has at most two real roots counting
multiplicities. This proves the second obstruction $4u\le h^2$.
\end{proof}

\subsection{The analytic exclusion in the sharp mass range}
In the remaining opposite-ordering band $49/2\le R\le R_*$, denote the
normalized mass fractions by $p,m,a,b$, with the two heaviest masses $p,m$
opposite, and set
\[
 s=a+b,\qquad T=s/m,\qquad \beta=\min(a,b)/s,\qquad
 49/51\le p\le p_* .
\]
In particular, $0<T\le2$ and $p(1-p)\ge 1/27$. The choice between the two
obstructions of Lemma~\ref{lem:mass-obstruct} depends on the relative light
mass $T$: for $T\le1$ we compare a triangle on the heavy diagonal with the
triangle through the opposite light vertex using the area weights that also
govern the stress, whereas for $T\ge1$ the area sum \eqref{eq:mass-angles}
retains positive triangle-corner contributions that the affine bound can
discard.

\begin{proposition}\label{prop:mass-opposite}
Suppose the heaviest pair is opposite and $49/2\le R\le R_*$. Then the
circular relative equilibrium is spectrally unstable.
\end{proposition}
\begin{proof}
For $T\le1$, place the two heaviest bodies at $0$ and $D$ on the real axis,
write the light positions as $X_a+\mathrm iY_a$ and $X_b-\mathrm iY_b$ with
$Y_a,Y_b>0$, and let $L$ be their separation. Interchanging the two light
bodies if necessary, let $U\ge V$ denote the two positive inverse-cube side
defects at the second primary, so that their squared distances to that primary
are $C_a=g(U)$ and $C_b=g(V)$ with $g(z)=(1+z)^{-2/3}$. Define
\[
 \omega=\frac{Y_a}{Y_a+Y_b},\qquad
 \lambda=\frac{(1-\omega)X_a+\omega X_b}{D},\qquad F=1-L^{-3}.
\]
The vertical components of this weighted chord cancel, while the stress
equations identify $\omega U+(1-\omega)V=\lambda FT$; the complementary
average $(1-\omega)C_a+\omega C_b$ controls its horizontal projection. Indeed,
the height formula gives $1\le Y_b/Y_a\le\sqrt{C_b/C_a}$, and comparing the two
averages after scaling by $C_a$ is tightest at the upper endpoint
$Y_b/Y_a=\sqrt{C_b/C_a}$, where setting $k=(C_b/C_a)^{1/4}$ reduces the
inequality to $(k-1)^2(k^2+k+1)\ge0$. It follows that
\[
 g(\lambda FT)\le(1-\omega)C_a+\omega C_b,\qquad
 \tfrac12\le\lambda\le 1-\tfrac12g(\lambda FT).
\]
Retaining these same area weights in $K_\tau$ yields $\bar K>3-7s/5$
(Appendix~\ref{app:mass-lower}), while the inertia and stress comparisons of
Appendix~\ref{app:mass-geometry} give $I>I_0=p(1-p)+ms$, $9I_0\le103/289$,
$h<7s/8$, $m>1/52$, and $s\le1/51$. Since $p(1-p)\ge1/27$, we obtain
\[
 \frac{4u-h^2}{s}>
 \frac{27}{52}-\frac75\frac{103}{289}
              -\frac{49}{64\cdot51}>0 ,
\]
violating the affine obstruction uniformly down to arbitrarily small positive
light masses.

For $T\ge1$, set $A=a/m$ and $B=b/m$, so that $A+B=T$, $A,B\le1$, and
$AB/T=T\beta(1-\beta)$. Whenever $AB/T\ge1/9$, the two triangles on the heavy
diagonal yield
\[
 \mathcal A>\tfrac32p(1-p)+\tfrac{16}{27}h .
\]
This bound follows by keeping the two light-vertex terms and the second-primary
terms with their physical mass weights; after substituting the exact stress
identity, the resulting lower bound is a concave function of a single height
ratio that is strictly positive at both endpoints
(Appendix~\ref{app:mass-balanced}). Since $h<1/32$, equation
\eqref{eq:mass-newton} implies $\mathcal N>0$. Because $(1-A)(1-B)\ge0$ gives
$AB/T\ge(T-1)/T$, this covers every $T\ge9/8$.

It remains to treat the narrow band $1\le T\le9/8$. When $\beta\ge1/30$, the
light-diagonal bound $L<1.606$ keeps the angular deficit below the positive
terms in the same Newton sum, and Appendix~\ref{app:mass-narrow} establishes a
strict positive lower bound for a positive rescaling of the sufficient Newton
inequality. When $\beta\le1/30$, the triangle through the heavier light body
instead yields $u>h^2/4$ by Appendix~\ref{app:mass-one}. Since both estimates
include the separating values, one of the two necessary inequalities in
Lemma~\ref{lem:mass-obstruct} fails throughout the entire closed mass band.
\end{proof}

\subsection{The Routh limit and sharpness}\label{subsec:mass-routh}
Combining Lemma~\ref{lem:mass-cert} with Proposition~\ref{prop:mass-opposite}
establishes the strict lower bound in \eqref{eq:sharp-total-ratio} for every
mass ordering. To show that $R_*$ is optimal even for linear stability, place
two primaries of masses $1-\mu$ and $\mu$ at $(0,0)$ and $(1,0)$ and two wings
of equal positive mass $\epsilon$ at $(x,\pm y)$. At $\epsilon=0$ these wing
positions are the restricted triangular points $(1/2,\pm\sqrt3/2)$, and at
$\mu_*=(9-\sqrt{69})/18$ the relation $27\mu(1-\mu)=1$ produces the double
Routh frequency in each triangular block; this is the limiting geometry
identified by Roberts \cite[Eq.~(40)]{RobK}. We analyze how the two blocks
split when both wings acquire positive mass.

Write $U=(x^2+y^2)^{-3/2}$, $V=((1-x)^2+y^2)^{-3/2}$, and $\tau=(4y^3)^{-1}$.
The horizontal and vertical force-balance equations read
\[
 (1-\mu)(U-1)=\epsilon(1-x)(2V-\tau),\qquad
 \mu(V-1)=\epsilon x(2U-\tau).
\]
Because the Jacobian of $(U,V)$ with respect to $(x,y)$ is invertible at the
triangular points, the implicit function theorem yields an analytic family of
strictly convex kite central configurations for small $\epsilon>0$ and $\mu$
near $\mu_*$. Let $z$ be the squared exponent in units of the actual rotation
frequency. Near $z=-1/2$, both the primary block and the vertical wing block of
the Cartesian pencil are invertible; eliminating them successively and
multiplying the resulting $2\times2$ Schur complement by $z-9/4$ gives, in the
two horizontal wing coordinates,
\[
 G=f(z,\mu)I_2+\epsilon H(z,\mu,\epsilon),\qquad
 f=(z+1/2)^2+27\mu(1-\mu)/4-1/4 .
\]
For negative real $z$ the Cartesian pencil is Hermitian after mass weighting,
and since the two wings carry equal mass, $H$ is Hermitian for real arguments.
At $(-1/2,\mu_*,0)$, direct symbolic expansion of the differentiated force
equations and the two-primary block solve (reproduced in
\path{anc/mass/pair/BINARY_KITE.md} and
\path{anc/mass/pair/binary_kite_exact.py}) shows that the diagonal entries of
$H$ coincide while its off-diagonal entry $b$ is nonzero:
\[
 H_{11}=H_{22}=\frac{23}{2}-\frac{7\sqrt3}{18},\qquad
 |b|^2=\frac{6155}{108}-\frac{401\sqrt3}{72}>0 .
\]
The two eigenvalues $h_+>h_-$ of $H$ are therefore real-analytic near
$(-1/2,\mu_*,0)$. Solving $f+\epsilon h_\pm=\partial_z(f+\epsilon h_\pm)=0$
for $(\mu,z)$ at each sign (whose Jacobian at $\epsilon=0$ has diagonal entries
$3\sqrt{69}/4$ and $2$) produces two analytic curves $\mu_\pm(\epsilon)$ issuing
from $\mu_*$ with slopes $-4h_\pm/(3\sqrt{69})$, so that
$\mu_+(\epsilon)<\mu_-(\epsilon)$ for all sufficiently small $\epsilon>0$.
Each factor $f+\epsilon h_\pm$ has a strict local minimum in $z$ whose value
increases strictly with $\mu$, so at $\mu=\mu_+(\epsilon)-\epsilon^2$ both
minima are negative; hence each factor has two distinct negative real roots and
the two factors share no common root. Because these four squared exponents
exhaust the essential polynomial, the resulting circular relative equilibrium
is linearly stable, and
\[
 \lim_{\epsilon\downarrow0}
    \frac{1-\mu}{\mu+2\epsilon}
      =\frac{1-\mu_*}{\mu_*}
      =\frac{25+3\sqrt{69}}{2}.
\]
This proves sharpness of the bound \eqref{eq:sharp-total-ratio}, completing
the proof of Theorem~M.

%% file: mass-estimates.tex
\section{Geometric estimates for opposite primary masses}\label{app:mass-estimates}
The estimates in this appendix prove Proposition~\ref{prop:mass-opposite}.
The mass and length normalizations are those of Section~\ref{sec:dominant-mass}.
Every terminating decimal in an inequality denotes its exact rational value.

\subsection{Uniform estimates from the stress relation}\label{app:mass-geometry}
Throughout this appendix $49/2\le R\le R_*$, $p,m$ are the normalized masses of the two opposite heaviest bodies and $0<A,B\le1$ in units of the second mass. We use units of
the second mass for the side-defect formulas, writing the masses as
$r,1,A,B$, with $r=p/m$, $t=A+B=T$ and $M'=r+1+t=1/m$. Put the
lights at $(L/2,0),(-L/2,0)$ and the primaries at $(x,H_1),(y,-H_2)$.
The heavy diagonal has length $D$. Reflect the chart so that $U\ge V$ are
the two side defects $\ell_{2j}^{-3}-1$. Put $F=1-L^{-3}$, $H=1-D^{-3}$,
$g(z)=(1+z)^{-2/3}$, $w=H_2/H_1$ and $\alpha=w/r$. The dominant side
squares are $g(\alpha U),g(\alpha V)$ and the others $g(U),g(V)$.
Let $c_\pm=(1+w)/2\pm(wx+y)/L$ be the unsigned doubled areas opposite the
two lights, divided by $LH_1$. The signed stress identity in
Lemma~\ref{lem:mass-cert} gives
\begin{equation}\label{eq:mass-stresschart}
 A=Vc_+/F,\quad B=Uc_-/F,\quad H=\alpha UV/F,\quad
 x=\frac{g(\alpha V)-g(\alpha U)}{2L},\quad
 y=\frac{g(V)-g(U)}{2L}.
\end{equation}
We record the bounds used below, with a derivation of the two uniform
side-defect estimates:
\[
 0<w\le1,\quad \alpha\le1/r,\quad
 U<4B/3,\quad V<4A/3,\quad 4/3<L<\sqrt3,\quad D^2<13/12 .
\]
Every side from the dominant body has length $\ell>1/2$. Otherwise the
inverse-square fields of the two outside bodies on this segment have
derivative norm at most $2/(1-\ell)^3$ before mass weighting: each
outside body is at diagonal distance greater than one from one end.
Subtract the endpoint accelerations and project along the side. This would
give $(p+m_j)/\ell^3\le1+2(1-p)/(1-\ell)^3\le83/51<8p$.
If $\alpha\ge1$, all four side squares exceed $1/4$,
$0\le x,y\le3/8$, $H_1\le H_2/24$, and $H_2\le\sqrt3/2$.
Then $D^2\le(3/8)^2+(25/24)^2(3/4)<1$. Hence $\alpha<1$.
The height squared increases in both side squares on this chart, so
$H_1\ge H_2$.

For $C_0=1-g(U)$ the area ratios give
$c_-\ge (1+w)(1-C_0/L^2)/2$. Since $F/(1-L^{-2})\le3/2$,
$U<3B\le3$, whence $C_0<5/8$. Also
$H_1+H_2\ge\sqrt{1-C_0^2/(4L^2)}$ and $H_1\le\sqrt{1-L^2/4}$.
Consequently $U/B<K$ whenever
\[
 K^2(L^2-C_0^2/4)(L^2-C_0)^2-(L^3-1)^2(4-L^2)>0 .
\]
For $(K,C_0)=(3/2,5/8)$ and $(4/3,11/24)$ all nine Bernstein
coefficients in $L-1$ on $[0,1]$ are positive. Their full exact
vectors are given in \path{anc/mass/analytic/check_binary.py}.
The first comparison gives $C_0<11/24$, and the second gives $U<4B/3$.
Equation~\eqref{eq:mass-stresschart} gives $V/A\le U/B$.
As $c_+\ge1/2$, $V\le2F$ and $H<2\alpha U<1/9$.
If $L\le4/3$, inserting $g(1/18)>24/25$, $g(4/3)>9/16$ in the two
height formulas gives $H_1>5/7$, $H_2>1/3$, incompatible with
$D<(9/8)^{1/3}<22/21$. Finally,
\[
 3-L^2=(D^2-1)+\sum_{\rm sides}(1-\ell_{ij}^2)
             +(H_1-H_2)^2+(x+y)^2>0 .
\]

We also require the following inertia and stress bounds. For this paragraph
$a,b$ denote the two light mass fractions and $s=a+b$:
\begin{equation}\label{eq:mass-basic-inertia}
 I>p(1-p)+ms+\tfrac5{12}ab,\qquad
 h<1/32,\qquad h<7s/8\quad\text{if }T\le1.
\end{equation}
Indeed, $AU+BV=(1+w)UV/F$. Grouping the four losses on the sides with
the heavy diagonal gain gives
\[
 (M')^2[I-p(1-p)]\ge
 t+AB\left[L^2-\frac{2(1+w+w^2)F}{3c_+c_-}\right]
\]
by $1-g(E)\le2E/3$ and $D^2-1\ge2H/3$. The side-square deficit
$C_0<11/24$ gives $2|c_+-(1+w)/2|/(1+w)<33/128$, and
$|x-y|<11/64$. Hence $H_1+H_2>63/64$, $H_1<3/4$ and $w>5/16$.
The coefficient of $F$ is less than
$\frac83(361/441)/(1-(33/128)^2)<47/20$.
The function $L^2-(47/20)(1-L^{-3})$ is increasing for $L\ge4/3$
and its endpoint value exceeds $5/12$.

In the heavy-axis chart the squared heights above the heavy diagonal are
at least
\[
 \frac{24}{25}
 -\frac{(13/12+24/25-9/16)^2}{4(13/12)}>(13/20)^2 .
\]
Indeed the squared height increases in the two adjacent side squares and
decreases in the base square on the given ranges. All doubled areas
are at most one. With $c=20/13$, the stress identity expressed by the
opposite areas therefore gives $2h\le F[cs+c^2ab(1/m+1/p)]$.
Use $F<13/16$, $ab/m\le s/2$, $s\le4/153$, $p\ge49/51$ for
$h<1/32$. For $T\le1$ use instead $ab/m\le s/4$, $ab/p\le s/196$ and
$s\le1/51$ for the stronger bound in \eqref{eq:mass-basic-inertia}.

\subsection{The weighted chord estimate for \texorpdfstring{$T\le1$}{T at most one}}\label{app:mass-lower}
Use the opposite ordering and the mass band $49/2\le R=p/(1-p)\le R_*<25$, where $p,m,a,b$ are the normalized masses, $s=a+b$, $t=s/m$, and $0<t\le1$. The argument is uniform in the positive light split. Set $\chi=ab/s^2$, $M=1/m=(1+R)(1+t)$, and $r=p/m=R(1+t)$. Write $A,B$ for the two light masses in units of $m$, ordered below by the side defects. The inputs from Appendix~\ref{app:mass-geometry} are $4/3<L<\sqrt3$, $U,V<4/3$, $Q=U+V\le4t/3$, $0<\alpha\le w/r\le 1/[R(1+t)]$, and the exact stress identities.

Use the heavy-axis chart with primary points $0,D$ and light points $X_a+\mathrm iY_a$ and $X_b-\mathrm iY_b$, where $Y_a,Y_b>0$. Write $d=D^2$, $x=L^2$ for the light diagonal square, $F=1-L^{-3}$, $H=1-D^{-3}$, $g(z)=(1+z)^{-2/3}$, and $S(z)=(1-g(z))/z$ with $S(0)=2/3$. Order the two light vertices so that the defects on the second-primary sides satisfy $U\ge V$. Their second-primary squared sides are $C_a=g(U)$ and $C_b=g(V)$, and their dominant-primary squared sides are $A_a=g(\alpha U)$ and $A_b=g(\alpha V)$. Set

\[
\omega=\frac{Y_a}{Y_a+Y_b},\qquad
\lambda=\frac{(1-\omega)X_a+\omega X_b}{D},\qquad
w=\frac{1-\lambda}{\lambda},\qquad
C'=\frac{1-\omega}{\lambda},\qquad D'=\frac{\omega}{\lambda}.
\]

These are the area ratios of the light-axis chart. The two light opposite doubled areas are $DY_b,DY_a$, and the opposite area at the second primary is $\lambda D(Y_a+Y_b)$. The stress identities are

\[
\begin{gathered}
 A=VC'/F,\qquad B=UD'/F,\qquad H=\alpha UV/F,\\
 \alpha=\frac{w}{R(1+t)},\qquad q=\omega U+(1-\omega)V=\lambda Ft .
\end{gathered}
\]

For each light vertex,

\[
\frac{X_i}{D}=\frac12+\frac{A_i-C_i}{2d},\qquad
Y_i^2=\frac{A_i+C_i}{2}-\frac d4-\frac{(A_i-C_i)^2}{4d}.
\]

The convex combination of the two light positions with weights $1-\omega,\omega$ has zero vertical coordinate and horizontal coordinate $\lambda D$. Its exact moment relation is

\begin{equation}
\lambda^2d+\omega(1-\omega)x=(1-\omega)A_a+\omega A_b.
\label{eq:chord-1}
\end{equation}

\paragraph{The weighted chord inequality.}

For fixed $\alpha,d$, write $A(C)=g(\alpha(C^{-3/2}-1))$. As $C$ increases from $C_a$ to $C_b$, both $C$ and $A(C)$ increase. The height-square formula increases in each variable since $|A-C|<d$. Thus $Y_a\le Y_b$. Also,

\[
\frac{Y^2}{C}=1-\frac{(d+C-A(C))^2}{4dC},
\qquad A'(C)=\alpha(A(C)/C)^{5/2}.
\]

The positive function $(d+C-A(C))/\sqrt C$ increases. Its derivative has the sign of $C-d+A-2CA'$. This is positive because $C>9/16$, $d<13/12$, $A>24/25$, and $2CA'\le 2\alpha C^{-3/2}\le 2\alpha(1+U)<(1/12)(7/3)=7/36$. Here $U<4/3$ and the side and diagonal bounds follow from Appendix~\ref{app:mass-geometry}, together with $\alpha<1/24$. It follows that $1\le W=Y_b/Y_a\le\sqrt{C_b/C_a}$.

Let $r_c=C_b/C_a\ge1$. The inequality

\[
\frac{1+Wr_c^{-3/2}}{1+W}\ \ge\
\left(\frac{W+r_c}{1+W}\right)^{-3/2}
\]

is hardest at $W=\sqrt{r_c}$, since its two sides are respectively nonincreasing and nondecreasing in $W$. At that endpoint it reduces, with $k_c=r_c^{1/4}$, to $(k_c-1)^2(k_c^2+k_c+1)\ge0$. Undoing the scaling by $C_a$ gives $g(q)\le(1-\omega)C_a+\omega C_b$. The heavy-axis projection, $d>1$, and $A_i\le1$ now imply

\begin{equation}
\frac12\le\lambda\le1-\frac12 g(\lambda Ft).
\label{eq:chord-2}
\end{equation}

Also $W\le[(1+U)/(1+V)]^{1/3}\le U/V$. Hence $A\le B$, and the area denominator below has the lower bound

\begin{equation}
\mathcal D=\frac{AD'^2+BC'^2}{t}+\frac{AB}{t}(1+w\alpha)
\ge \frac1{4\lambda^2}+\chi t.
\label{eq:chord-3}
\end{equation}

\paragraph{Uniform angular and distance bounds.}

From $Q\le4t/3$, $t\le1$, $\alpha\le2/[49(1+t)]$, and $F>37/64$, we get $\alpha Q\le4/147$ and $H\le256/16317$. Therefore $d<1.011$, $A_i>.981$, and $Y_i>.689$. To verify the height bound, insert $A_i=.981$, $C_i=9/16$, and $d=1.011$ into the height-square formula, which increases in $A_i,C_i$ and decreases in $d$. The upper bound $Y_i\le\sqrt3/2$ follows from $X_i\ge D/2$ and $A_i\le1$. Thus both normalized light heights exceed $221/500$, and $\omega(1-\omega)>493/2000=:k_0$.

Equation \eqref{eq:chord-1} gives $q/t=\lambda F\le F\sqrt{1-k_0x}$. Concavity gives $F\le(16x+21)/81$, its tangent at $x=9/4$. The squared bound $((16x+21)/81)^2(1-k_0x)$ attains its maximum on $16/9\le x\le3$ at $x=(32-21k_0)/(48k_0)$. The maximum is strictly less than $(47/100)^2$. Consequently $q<(47/100)t$ and $Q\le q/\omega<(16/15)t$.

Repeat the geometric estimates with $Q\le(16/15)t$. Now $\alpha Q\le16/735$, $H\le4096/407925$, $A_i>197/200$, $C_i>77/125$, $d<1007/1000$, and $Y_i>5/7$. Thus $9/20<\omega\le1/2$, $\omega(1-\omega)\ge99/400$, and $Q<(21/20)t$.

Equation \eqref{eq:chord-2}, $F<.81$, and $t\le1$ give $\lambda<.62$. For a fixed $F$ the derivative in $\lambda$ of the right side of \eqref{eq:chord-2} is bounded above by $F/3<.27$. Comparing at $.62$ proves the bound by the rational inequality $g(.81\cdot.62)>2(1-.62)$. Equation \eqref{eq:chord-1} now gives $x\ge4[(197/200)-(.62)^2(1007/1000)]>19/8$, and consequently $.72<F<.81$.

\paragraph{Grouped angular numerator.}

For a triangle let $K(X,Y,Z)$ be the function $K_\tau$ of Section~\ref{sec:dominant-mass}, evaluated at its three squared side lengths. Let $K_a,K_b$ refer to the two triangles with heavy-diagonal base through the lights. Write $L_{\rm dom}=3-K_{\rm dom}$ and $L_{\rm sec}=3-K_{\rm sec}$ for the two light-diagonal triangles with apices at the dominant and second primary, respectively. In mass units $(r,1,A,B)$ put $\Delta_m=LH_1$. Divide
$\sum_\tau W_\tau(K_\tau-3)$ by $rAB\Delta_m^2$ to obtain $n$,
and $\sum_\tau W_\tau$ by $rt\Delta_m^2$ to obtain $\mathcal D$.
Equation~\eqref{eq:mass-stresschart} then gives

\begin{equation}
n=F\left[D'\frac{K_a-3}{U}+C'\frac{K_b-3}{V}\right]-L_{\rm dom}-w\alpha L_{\rm sec},
\qquad \bar K-3=\frac{\chi t}{\mathcal D}\,n.
\label{eq:chord-4}
\end{equation}

For the heavy-base gains use the algebraic identity

\[
K(X,Y,1)=1-X-Y+2X^{-3/2}+2Y^{-3/2}
 +(X+Y-1)(X^{-5/2}-1)(Y^{-5/2}-1).
\]

For $X=g(\alpha E)$, $Y=g(E)$, and $E=U,V$, the last term is nonnegative because $X+Y>1$. Since $2\alpha E\ge3(1-g(\alpha E))$, the gain relative to three at base square one is at least $2E+1-g(E)+4(1-g(\alpha E))$. For the change of base square from 1 to $d$, the identity

\[
-K_Z(X,Y,Z)=(XY)^{-5/2}+Z^{-7/2}
 \left[\tfrac32 Z(X^{-5/2}+Y^{-5/2})
  +\tfrac52(X-Y)(X^{-5/2}-Y^{-5/2})\right]
\]

gives the upper bound $P(E)=4.10+4.24E+1.42E^2$. Indeed $X^{-5/2}<(1+16/735)^{5/3}<1.04$, $Z\ge1$, and the last product is nonpositive. Then $-K_Z\le2.54(1+E)^{5/3}+1.56\le P(E)$ by the quadratic Taylor majorant of $(1+E)^{5/3}$. The diagonal loss is bounded using $d-1\le.68H$. This follows by the derivative bound on $(1-H)^{-2/3}$ for $0\le H\le4096/407925$.

The positive heavy gains sum by weighted Jensen to at least $(F/\lambda)[2+S(q)+4\alpha S(\alpha q)]$. Indeed $S(z)=(2/3)\int_0^1(1+uz)^{-5/3}\,du$ is convex, and the exact mean of $U,V$ with weights $\omega,1-\omega$ is $q$. Since $q<.47t$ and $\alpha q\le .47/49$, we have $S(q)>.48$ and $S(\alpha q)>.65$. The aggregate diagonal loss is at most $.68\alpha[\omega VP(U)+(1-\omega)UP(V)]/\lambda$. The expression in square brackets is bounded by

\begin{equation}
4.10(.55)Q+[4.24+1.42q]UV\le 2.37t+1.36t^2.
\label{eq:chord-5}
\end{equation}

This uses $Q\le1.05t$ and $UV\le Q^2/4$.

For either light-diagonal triangle with adjacent squares $X,Y\le1$, the two light-corner terms sum to at least $2(1-F)$ by replacing $X,Y$ in their positive denominators by one. Thus its loss $3-K$ is at most

\[
1+2F+(x-X-Y)(XY)^{-5/2}.
\]

For the dominant triangle, $2-X-Y\le(2/3)\alpha Q$ and $(XY)^{-5/2}\le(1+\alpha Q/2)^{10/3}\le1+(12/7)\alpha Q$. The last estimate follows by differentiating for $\alpha Q\le16/735$. This yields

\begin{equation}
L_{\rm dom}\le x+2F-1+\alpha t[.73+1.8(x-2)].
\label{eq:chord-6}
\end{equation}

For the second-primary triangle, $X+Y\ge2g(21t/40)\ge37/20-(7/20)t$ and $(XY)^{-5/2}\le(1+21t/40)^{10/3}\le1+3.1t$. The $g$ lower bound is obtained from its tangent at $t=1$, and the other inequality follows by convexity and the endpoint bound $(61/40)^{10/3}<4.1$. Therefore,

\begin{equation}
L_{\rm sec}\le1+2F+(1+3.1t)(x-1.85+.35t).
\label{eq:chord-7}
\end{equation}

Set $v=1/\lambda$. Together \eqref{eq:chord-4}--\eqref{eq:chord-7} give

\[
n\ge 2.48Fv-(x+2F-1)-\alpha B(t),
\]

where

\[
B(t)=.68v(2.37t+1.36t^2)+t[.73+1.8(x-2)]
 +(v-1)[1+2F+(1+3.1t)(x-1.85+.35t)]-2.6Fv.
\]

Its constant coefficient is negative because $B(0)/v\le(x-.85)/2-1.6F<0$. Its linear and quadratic coefficients are positive, so $B(t)/(1+t)$ is increasing. Also $B(1)>0$. Using $\alpha=(v-1)/[R(1+t)]$ and $R\ge49/2$ gives the joint lower bound

\begin{equation}
\begin{aligned}
 n\ge N(x,F,v):={}&2.48Fv-(x+2F-1)\\
 &-\frac{v-1}{49}\Big[(2.5364-2.6F)v+.73+1.8(x-2)\\
 &\hspace{29mm}+(v-1)\bigl(1+2F+4.1(x-1.5)\bigr)\Big].
\end{aligned}
\label{eq:chord-8}
\end{equation}

\paragraph{A single comparison for the remaining scalars.}

Take $x_0=2.53$, $\lambda_0=.612$, and $v_0=250/153$. If $x\le x_0$, then $F<.752$ and the same fixed-point argument for \eqref{eq:chord-2} gives $\lambda\le\lambda_0$, because $g(.752\lambda_0)>2(1-\lambda_0)$. If $x\ge x_0$, then \eqref{eq:chord-1} gives $\lambda\le\sqrt{1-(99/400)x}$. At $x_0$ this square root is below $\lambda_0$, and its derivative is below $-1/5$. By concavity,

\[
\lambda\le\lambda_0-(x-x_0)/5.
\]

The two comparisons give the continuous upper bound $\lambda\le\lambda_0-(x-x_0)_+/5$.

On $19/8\le x\le3$, $.72\le F\le.81$, and $1\le v\le2$, the function $N$ increases strictly in $v$. Write $P_0=.73+1.8(x-2)$ and $L_0=1+2F+4.1(x-1.5)$. Then

\[
N_v=2.48F-\big[(2v-1)(2.5364-2.6F)+P_0+2(v-1)L_0\big]/49>0
\]

by endpoint bounds. Thus it suffices to evaluate $N$ along $v=1/[\lambda_0-(x-x_0)_+/5]$. On $x\le x_0$ this value decreases with $x$ since $N_x<-1$ and $N_F<3$ at $v=v_0$, and $F'(x)<.18$. On $x\ge x_0$ use $v'=v^2/5$, $F>.75$, $F'>.096$, $x=5.59-5/v$, and $1+2F+4.1(x-1.5)\le4.1x-3.53$. Substituting these in

\[
N_x+F'N_F+\frac{v^2}{5}N_v
\]

gives the lower cubic

\[
-\frac{15177}{12250}+\frac{744}{3125}v
+\frac{359531}{612500}v^2-\frac{99877}{612500}v^3.
\]

It increases for $0\le v\le2$ since $719062-299631v>0$ there, and its value at $v_0$ is $37016743/6267759750>0$. The joint lower bound therefore attains its minimum at $x_0$. By $F(x_0)>.751$ and $N_F>0$,

\[
n>N(x_0,.751,v_0)=-89500091/1147041000>-2/25.
\]

Finally, \eqref{eq:chord-3}, $\chi\le1/4$, $\lambda<5/8$, and $M<26(1+t)$ give

\[
\frac{\mathcal D}{M\chi}\ge\frac{64/25+t}{26(1+t)}\ge\frac{89}{1300}.
\]

As $(7/5)(89/1300)>2/25$, equation \eqref{eq:chord-4} gives $\bar K>3-(7/5)s$ with $s=t/M$.

\subsection{One small light mass}\label{app:mass-one}
Let the four mass fractions be \(p,m,a,b\), with the two largest masses \(p,m\) opposite, \(a\ge b>0\), and \(s=a+b\). Set \(p_*=(9+\sqrt{69})/18\). We prove spectral instability throughout
\[
49/51\le p\le p_*,\qquad b/s\le1/30 .
\]
All lengths are normalized so that squared angular speed and total mass are both one.

\paragraph{Heights and the physical stress parameters.}

Place the primaries at \((0,0),(D,0)\) and the lights at \((x_a,Y_a),(x_b,-Y_b)\), with \(Y_i>0\). Put \(A_j=r_{1j}^2,\ C_j=r_{2j}^2,\ U=r_{ab}^2,\ F=1-U^{-3/2},\ H=1-D^{-3}\). Write \(\Delta_i\) for the unsigned doubled area opposite \(i\). Each \(\Delta_i\le1\) since every triangle has two sides shorter than one. All projections are strictly between the heavy vertices since \(D>1\) and \(A_j,C_j<1\).

The side bounds of Appendix~\ref{app:mass-geometry} apply since \(p/m\ge49/2>24\). They give \(A_j>24/25,\ C_j>9/16,\ H<1/9,\ U<3\), hence \(D^2<(9/8)^{2/3}<13/12\). For a triangle on the heavy diagonal the squared height is
\[
\mathcal H(A,C,d)=A-\frac{(d+A-C)^2}{4d},\qquad d=D^2 .
\]
It is increasing in \(A,C\) and decreasing in \(d\) on the relevant box. Its \(d\)-derivative is \(-[1-(A-C)^2/d^2]/4\). Consequently
\[
Y_j^2>\mathcal H(24/25,9/16,13/12)=2832671/6240000>(13/20)^2 .
\]
In particular \(\Delta_b=DY_a,\ \Delta_a=DY_b>13/20\). This argument applies directly to each positive-mass configuration.

Write \(E_{ij}=r_{ij}^{-3}-1\) on sides, \(\Omega=\sum_i\Delta_i^2/m_i\), where \((m_1,m_2,m_a,m_b)=(p,m,a,b)\), and \(c=20/13\). The signed stress relation gives
\[
 E_{ia}=F\frac{b\Delta_i}{m_i\Delta_b},\quad
 E_{ib}=F\frac{a\Delta_i}{m_i\Delta_a},\quad
 H=\frac{Fab\Delta_1\Delta_2}{pm\Delta_a\Delta_b},\quad
 \eta=\frac{Fab\Omega}{\Delta_a\Delta_b}.
\]
In our sector \(m\ge(29/59)(1-p)>1/53,\ s\le(30/59)(1-p)<1/50,\ b<1/1500\). Here \(1-p_*>1/26\) follows by squaring \(\sqrt{69}<108/13\). Hence \(H<c^2b/p<.00165,\ D<1.001,\ D^{-8}>.995\). From \(A_j=(1+E_{1j})^{-2/3}\), and likewise for \(C_j\),
\[
 A_a>.999,\quad A_b>.9786,\quad C_a>.965,\quad C_b>.536.
\]
For the \(C\)'s one can use \(E_{2a}<c/29,\ E_{2b}<c\) and cube the required inequalities. Thus \(x_a/D<.518,\ x_b/D<.732,\ Y_a>.85,\ Y_b>.65\), and \(9/4<U<3\).

Let \(\Lambda=\Delta_a+\Delta_b=D(Y_a+Y_b)\), \(\omega=\Delta_b/\Lambda\), \(\lambda=\Delta_2/\Lambda=(1-\omega)x_a/D+\omega x_b/D\). Then \(\Delta_1/\Lambda=1-\lambda\). To order the projections and heights, the preceding side bounds already give \(x_j/D>.48\). Hence \(E_{1j}/E_{2j}=(1-\lambda)m/(\lambda p)<1\), so that \(A_j>C_j\) and \(x_j/D>1/2\). Also \(E_{ib}/E_{ia}=(a/b)Y_a/Y_b>29\cdot.65>1\), so \(A_a>A_b,\ C_a>C_b\). The monotonicity of \(\mathcal H\) gives \(Y_a>Y_b\). It follows that
\[
1/2\le\omega\le20/33,\qquad 1/2\le\lambda\le2/3,\qquad
\Lambda^2/\Omega\le b/\omega^2\le4b .
\]
The weighted centroid of the two lights with weights \(1-\omega,\omega\) is \((\lambda D,0)\). The corresponding moment identity gives
\[
\lambda^2D^2+\omega(1-\omega)U=(1-\omega)A_a+\omega A_b\le1 .
\]
Here \(\omega(1-\omega)>19/80\). Applying \(\sqrt{x}\le(x+(5/8)^2)/(2(5/8))\) yields \(\lambda\le89/80-19U/100\).

\paragraph{The triangle average.}

Use $K_T$ and its weighted mean $\bar K$ from Section~\ref{sec:dominant-mass}. The weight of the triangle opposite \(i\) is \(\Delta_i^2/(m_i\Omega)\). For the triangle on the heavy base through \(j\), put \(x=A_j/D^2,\ y=C_j/D^2\). Direct expansion gives
\[
D^8 K_T=1-x-y+2x^{-3/2}+2y^{-3/2}
 +(x+y-1)(x^{-5/2}-1)(y^{-5/2}-1).
\]
The last term is positive since \(A_j+C_j>D^2\). In the first terms, the part independent of the two side defects, after removing
\(D^{-8}[2E_{1j}+1-A_j+2E_{2j}+1-C_j]\), is bounded below by
\[
3D^{-8}+4D^{-8}(D^3-1)+D^{-8}(A_j+C_j)(1-D^{-2})
\ \ge\ 3-\tfrac{13}{4}H .
\]
Indeed \(D^{-8}\ge1-8H/3,\ D^3-1\ge H,\ 1-D^{-2}\ge2H/3\), and \(A_j+C_j>1.508\).

For \(E>0\), \(d(E)=[1-(1+E)^{-2/3}]/E\) is decreasing. On \([0,c]\) it is at least .3, as follows at the far endpoint by cubing. Taylor's inequality \(d(E)\ge2/3-5E/9\) gives \(d(E_{2a})>.636\) and \(d(E_{1j})>.645\). On multiplying by the two triangle weights, the contribution with \(E_{ia}\) has the factor \(F\Delta_i\Delta_b/(m_i\Omega)\) and the one with \(E_{ib}\) the factor \(F\Delta_i\Delta_a/(m_i\Omega)\). Thus the averaged side-gain coefficients can be bounded below by \(k_1=13/5,\ k_2=61/25\), since \(.995[2+(.636+.3)/2]>61/25\) and \(\omega\ge1/2\).

Put \(L_i=3-K_{\hat i}\) for the triangle opposite primary \(i\). Summing all four weighted contributions yields
\[
\bar K\ge3-\tfrac{13}{4}H+
\frac{\Lambda^2}{\Omega}\left\{
\frac{1-\lambda}{p}\big[k_1F-(1-\lambda)L_1\big]
+\frac{\lambda}{m}\big[k_2F-\lambda L_2\big]\right\}.
\]
In either triangle on the light diagonal, only its apex term can be negative. The cosine-law bound on that term gives \(L_1<3+2/(.965\cdot.536)^2<10.5\). In the other triangle \(A_a+A_b>79/40,\ (A_aA_b)^{-5/2}<17/16\). Its two positive light-corner terms sum to at least \(2U^{-3/2}\), by replacing their adjacent side factors \(A_j^{5/2}\) by one. Therefore
\[
 L_2\le1+2F+(17/16)(U-79/40).
\]
Concavity gives \(F\ge F_0(U)=2/5+2U/15\) on \([9/4,3]\): this line lies below \(1-U^{-3/2}\) at both ends. Let \(l(U)=89/80-19U/100\). The coefficient \(2l(U)-61/25\) is negative throughout. Hence
\[
\lambda L_2-k_2 F\le l(U)[1+(17/16)(U-79/40)+2F_0(U)]-(61/25)F_0(U).
\]
The quadratic on the right attains its maximum \(210794281/1489551360<1/7\) on the real line. Since \(F>7/10,\ H<c^2b/p\), we obtain \(\bar K\ge3-Cb\), where
\[
C=\frac{13c^2}{4(.96)}+
4\left[\frac{2}{3}\frac{53}{7}+
  \frac{1}{2(.96)}\big(10.5/2-2.6\cdot.7\big)\right]=154405/4368 .
\]

\paragraph{Inertia, stress and spectral instability.}

Write \(I_0=p(1-p)+ms\). The four sides lose at most \((8c/3)ab\) in the inertia relative to unit length, from the stress identities and \(1-(1+E)^{-2/3}\le 2E/3\). The light diagonal contributes \(abU>ab\); the heavy diagonal is longer than one. Hence \(I>I_0-(25/8)ab\). Also \(I<1/25\): use \(p(1-p)\le98/2601,\ ms\le(2/51)^2/4,\ D^2-1<H,\ pmH<c^2ab,\ U<3,\ ab<1/75000\). Finally the stress formula gives
\[
\eta\le c s+c^2ab(1/p+1/m)<1.63s.
\]
The affine spectral coefficient is \(u=-1/4+(9/4)I\bar K\). Since \(p(1-p)\ge1/27\) on the stated band,
\[
\frac{u-\eta^2/16}{s}>
\frac{27}{212}
-\frac{(9/100)C+27/64}{30}
-\frac{(163/100)^2}{800}
=\frac{151537713}{38584000000}>0 .
\]
Since $h=\eta/2$, Lemma~\ref{lem:mass-obstruct} excludes spectral stability, including the endpoints in $p$ and equality in $b/s$.

\subsection{The Newton inequality for balanced light masses}\label{app:mass-balanced}
Consider the strictly convex planar Newtonian circular four-body family with the two largest bodies opposite, masses \(p,m,a_0,b_0\) summing to one, and \(49/2\le R=p/(1-p)\le (25+3\sqrt{69})/2\). Normalize the squared angular speed to one. Put \(s=a_0+b_0\), \(t=T=s/m\); in the light-axis chart of Appendix~\ref{app:mass-geometry} the unnormalized masses are \(r,1,a,b\), with \(r=p/m,\ a=a_0/m,\ b=b_0/m\). We may interchange the light labels. The conclusions below hold for \(1\le t\le2\).

If \(ab/t\ge1/9\), then the Newton sign
\[
\mathcal A>\tfrac32p(1-p)+\tfrac{16}{27}h
\]
holds, with \(\mathcal A,h\) as in \eqref{eq:mass-angles}--\eqref{eq:mass-newton}. In particular \(9\mathcal A>1/2+(16/3)h\) and spectral stability is excluded. Since \(ab\ge t-1\), this covers \(T\ge9/8\) and also the more balanced splits for \(1\le T<9/8\).

\paragraph{Comparisons in the light-axis chart.}

Write \(L,D\) for the light and heavy diagonals, \(F=1-L^{-3}\), \(H=1-D^{-3}\), \(g(q)=(1+q)^{-2/3}\). The two vertex heights relative to the light diagonal are \(H_1,H_2\), with \(H_1\ge H_2\), and their projections \(x,y\) are measured from the midpoint of that diagonal. Write \(w=H_2/H_1\), \(\alpha=w/r\), \(c=(1+w)/2\), \(W=U+V\), \(P=UV/F\), where \(U\ge V\) are the side defects seen from the second primary. By Appendix~\ref{app:mass-geometry},
\[
\begin{gathered}
 4/3<L<\sqrt3,\quad F>37/64,\quad D^2<13/12,\\
 0\le U,V<4/3,\quad U<4b/3,\quad V<4a/3,\quad H=\alpha P .
\end{gathered}
\]
Here \(t=a+b\), \(0<a,b\le1\), \(r\ge(49/2)(1+t)\). The reflected orientation gives \(x=[g(\alpha V)-g(\alpha U)]/(2L)\) and \(y=[g(V)-g(U)]/(2L)\). The derivative ratio \(\alpha(1+q)^{5/3}/(1+\alpha q)^{5/3}<1\) for \(q\le4/3,\alpha\le1/49\) gives \(0\le x\le y\le 11/64\) by the side deficit bound of Appendix~\ref{app:mass-geometry}. Also \(5/16<w\) by \(H_1+H_2>\sqrt{1-(11/64)^2}>63/64\) and \(H_1<3/4\).

Use \(C'=c+\delta,D'=c-\delta,\delta=(w x+y)/L\) for the two light-area ratios relative to the second primary area. The exact stress equations give
\[
 Ft=cW-\delta(U-V),\qquad aU+bV=(1+w)P,\qquad
 2h=m\big[(1+w)W-Ft+(1+w\alpha)P\big].
\]
These follow from \(a=VC'/F,\ b=UD'/F\) and \(2h/m=UC'+VD'+(1+w^2/r)UV/F\). Consequently \(W/t\ge F/c\) and \(P/t=F ab/(t C'D')\ge (F/c)(ab/t)/c\).

We need
\[
 w<11/14,\qquad F/c\ge17/20,\qquad H_1^2/L^3>371/6400.
\]
For the \(F/c\) estimates, \(W\le4t/3\), \(UV\le(16/9)t^2/4\) give \(\alpha W\le(16/441)w\) and \(H\le (2048/48951)w<1/23\). The bound \(D^2-1\le(7/10)H\) follows by convexity from \((23/22)^{2/3}<237/230\). The dominant height satisfies
\[
 L^2=2g(\alpha U)+2g(\alpha V)-4x^2-4H_1^2,\qquad
 H_1^2=\frac{D^2-(x-y)^2}{(1+w)^2}.
\]
Using \(x\le\alpha W/(3L)\), \(1-g(q)\le 2q/3\), and \(w>5/16\) in the loss terms yields
\[
 L^2\ge 4-4/(1+w)^2-(3/25)w.
\]
Indeed the coefficient of \(w\) in the upper bound on the loss is at most \(64/1323+(14/5)(2048/48951)(256/441)+64/194481<3/25\).

On \(0\le q\le4/3\), concavity of \(1-g(q)\) and \(g(4/3)<43/75\) give \(1-g(q)\ge(8/25)q\), so
\[
\frac{1-w}{1+w}
=\frac{H_1^2-H_2^2}{D^2-(x-y)^2}
\ \ge\ \rho W,\qquad
\rho=\left(\frac8{25}-\frac2{147}\right)\frac6{13}.
\]
The numerator is at least \(\tfrac12[(1-g(U))+(1-g(V))-(2/3)\alpha W]\) since \(y^2\ge x^2\). The denominator is smaller than \(13/12\). First \(W\ge(37/64)t\) gives \(w<7/8\). On \(w\le2/5\), the basic \(F>37/64\) yields \(F/c>33/40\). On \(2/5\le w\le7/8\) the comparison follows at both endpoints from the displayed floor for \(L^2\). It propagates to the full interval by concavity of \(1-[4-4/(1+w)^2-(3/25)w]^{-3/2}\) as a function of \(w\). Then \(W\ge (33/40)t\) gives \(w<13/16\). On \(w\le9/25\) use \(F>37/64\) to get \(F/c>17/20\). On \([9/25,13/16]\), apply the same concavity comparison at its two endpoints. One more insertion in the displayed inequality with \(\rho\) gives \(w<11/14\). In particular
\[
 H_1^2/L^3\ge \frac{1-(11/64)^2}{(1+w)^2 3\sqrt3}>
 \frac{1-(11/64)^2}{(1+11/14)^2(21/4)}=\frac{371}{6400}.
\]
The endpoint comparisons are recorded in \path{anc/mass/analytic/check_newton.py}.

\paragraph{Lower bound for the triangle sum.}

For a triangle on the heavy diagonal write \(A=g(\alpha E),C=g(E),d=D^2\) for the squares of the side from the dominant body, the side from the second body and the heavy diagonal. Its doubled area is \(X_E\). Here \(E\) is either \(U\) or \(V\). Put \(\Phi(E)=(1+E)-\tfrac14(1+E)^{1/3}\ge3/4+(11/12)E\). Direct use of squared area gives
\[
\begin{aligned}
\frac{X_E^2}{(AC)^{5/2}}
&=(1+\alpha E)(1+E)\left(1-\frac{(A+C-d)^2}{4AC}\right)
 \ge (1+\alpha E)\Phi(E),\\
\frac{X_E^2}{(dC)^{5/2}}
&=(1-H)(1+E)\left(1-\frac{(d+C-A)^2}{4dC}\right)
 \ge \Phi(E)-\tfrac78\alpha E-\tfrac{1561}{480}H.
\end{aligned}
\]
For the first line \(0<A+C-d\le AC\) as \(A,C\le1,\ d\ge1\) and \(A>24/25,\ C>9/16,\ d<13/12\). For the second line put \(q=d-A\), so \(0\le q\le(7/10)H+(2/3)\alpha E\) and \(q/(4C)<1/16\) by the same bounds. The angular factor is at least \(1-C/4-(9/16)q\). Multiplying by \(1-H\) costs at most \(H\), because \(1-C/4-(9/16)q\le1\). Since \(1+E\le7/3\), the stated coefficients follow.

The two heavy-triangle contributions in the first line have weights \(pm\). Those in the second line have weights \(pma,pmb\), respectively, with the assignment \((E,a)=(U,a)\), \((E,b)=(V,b)\). The remaining heavy-triangle terms contribute at least \(ms/3\), since their angle denominator quotient is \(X_E^2/(Ad)^{5/2}> (13/20)^2 D^{-3}>1/3\) by the uniform heavy-diagonal heights of Appendix~\ref{app:mass-geometry}. From the light-axis triangle with dominant vertex retain the two contributions weighted by \(pa_0,pb_0\). They give at least \(ps B\), \(B=H_1^2/L^3\). All other contributions to \(\mathcal A\) are nonnegative.

Combining these lower bounds with the exact formula for \(h\) gives
\[
\begin{aligned}
\frac{\mathcal A-\tfrac32p(1-p)-\tfrac{16}{27}h}{s}\ \ge\
 &\left(\tfrac{11}{12}p-\tfrac{16}{27}c\right)\frac Wt
    +p(B-\tfrac34)+\tfrac8{27}F\\
 &+\left[2pc(\tfrac{11}{12}-\tfrac78\alpha)
        -\tfrac{1561}{480}p\alpha t-\tfrac8{27}(1+w\alpha)\right]\frac Pt\\
 &+m\left[\tfrac13+w\left(\tfrac{3W}{4t}+\tfrac{11(U^2+V^2)}{12t}\right)\right].
\end{aligned}
\]
The last line uses \(p\alpha=wm\), preserving the linear gain in the first area ratio.

\paragraph{A scalar concavity comparison.}

Set \(q_0=17/20,\ p_0=49/51,\ B_0=371/6400,\ w_0=11/14,\ A_0=w_0/49,\ A_1=4w_0/147\). Then \(\alpha\le A_0,\alpha t\le A_1\). The coefficient of \(W/t\) is positive. The part involving \(p\) after taking \(W/t\ge q_0\) and \(B\ge B_0\) has \(11q_0/12+B_0-3/4>0\). The coefficient of \(P/t\) is bounded below by \(D_0 c-D_1>0\) for \(21/32\le c\le25/28\), where
\[
 D_0=2p_0(11/12-7A_0/8),\qquad
 D_1=(1561/480)A_1+(8/27)(1+w_0A_0).
\]
For \(ab/t\ge1/9\), we have \(P/t\ge q_0/(9c)\). Finally \(U^2+V^2\ge W^2/2\) and \(m>1/[26(1+t)]\) show that the last line is at least
\[
 \frac{1/3+w[(3/4)q_0+(11/24)q_0^2t]}{26(1+t)}
 \ge \frac{1/3+w[(3/4)q_0+(11/12)q_0^2]}{78}.
\]
The fraction is decreasing in \(t\), by its linear numerator and \(t\le2\). This uses \(1-p>1/26\).

The total lower bound is therefore
\[
 \begin{aligned}
 G(c)={}&p_0(11q_0/12+B_0-3/4)-(8/27)q_0c+(D_0c-D_1)\frac{q_0}{9c}\\
       &+\frac{1/3+(2c-1)[(3/4)q_0+(11/12)q_0^2]}{78}.
 \end{aligned}
\]
It is concave in \(c>0\), since the only nonlinear term is a negative multiple of \(1/c\). Its endpoint values at \(c=21/32\) and \(25/28\) are \(5344205013013/138637258905600\) and \(43189747/46050322500\), respectively. This proves the strict sign. Since $p(1-p)\ge1/27$, \eqref{eq:mass-newton} and $h<1/32$ give \(\mathcal N>0\).

\subsection{The Newton inequality on the transition strip}\label{app:mass-narrow}
Assume \(1\le t=T\le9/8\), \(49/51\le p\le p_*\), with both largest masses opposite and both light masses \(a_0,b_0\) in units of the second-largest mass satisfying \(t/30\le a_0,b_0\le1\). Use the length normalization of Appendix~\ref{app:mass-geometry}. Set \(m\) to be the second-largest mass fraction, \(r=p/m\), \(s=mt\), and \(h_s\) to be the half-stress in the essential quartic. In the light-axis chart let \(L,D\) be the light and heavy diagonal lengths, \(g,k\) the dominant and second heights, and \(x,y\) their projections. Write \(H=1-D^{-3}\), \(F=1-L^{-3}\), \(w=k/g\), \(\alpha=w/r\), \(N=g+k\). Choose \(U\ge V\) for the two side defects from the smaller primary, and let \(q(u)=(1+u)^{-2/3}\), \(C(u)=1-q(u)\). Put
\[
 \begin{gathered}
 c=(1+w)/2,\qquad \delta=\frac{w[C(\alpha U)-C(\alpha V)]+C(U)-C(V)}{2L^2},\\
 W=U+V,\qquad P=UV,\qquad d=(U-V)/W,\qquad \sigma=\delta d .
 \end{gathered}
\]
The stress equations give \(a_0=V(c+\delta)/F,\ b_0=U(c-\delta)/F\), with \(U\) the defect at the heavy triangle through \(a_0\). For \(\kappa=1+w^2/r\),
\[
 Ft=(c-\sigma)W,\qquad a_0 U+b_0 V=2cP/F,\qquad
 2h_s/m=Ft+2\sigma W+\kappa P/F,\qquad H=\alpha P/F .
\]
\paragraph{An upper bound on the light diagonal.}
Here $y<.162$ follows from $U<4/3$, $L>4/3$ and
$y=[C(U)-C(V)]/(2L)$. The derivative comparison
$\alpha C'(\alpha u)/C'(u)<1$ gives $0\le x\le y$.
Put \(X=C(U),Y=C(V),B=X+Y,z=X-Y\), and let \(\phi(b)=(1-b)^{-3/2}-1\). Thus \(U=\phi(X),V=\phi(Y)\). Put \(h_0=\sqrt{1-L^2/4}\). The heavy-side relation gives
\(k=\sqrt{D^2-(x-y)^2}-g\ge \sqrt{1-y^2}-h_0>0\), since \(0\le x\le y\), \(D>1\), \(g\le h_0\), and \(y<.162\), \(h_0<.746\). Consequently
\[
 \frac{q(U)+q(V)}2=k^2+y^2+L^2/4
 \ge 1+h_0^2-2h_0\sqrt{1-y^2}+L^2/4
 =2-2h_0\sqrt{1-y^2}.
\]
This yields \(B\le 4h_0-2-2h_0 y^2\), with \(y=z/(2L)\). Further
\[
 Ft=c(U+V)-\delta(U-V)\le c(U+V)-\frac{z(U-V)}{2L^2}.
\]

For upper and lower candidate bounds \(l\le L<L_o\), write \(K=1/(2L_o^2)\) and let \(c_*\) be any upper bound for \(c\). Then \(Ft\le f(B,z)\), where
\[
 f(B,z)=(c_*-Kz)\phi((B+z)/2)+(c_*+Kz)\phi((B-z)/2).
\]
Set \(B_{\max}>4\sqrt{1-l^2/4}-2\). The convexity of \(\phi\) gives \(W\le\phi(B)\le\phi(B_{\max})<W_{\max}\) by endpoint comparison. The bounds
\[
 \begin{gathered}
 c=\frac{g+k}{2g}\le D/(2g),\qquad
 1-D^{-3}\le W_{\max}^2/(196(1-l^{-3})),\\
 g^2\ge1-L_o^2/4-W_{\max}/147-(W_{\max}/(147l))^2
 \end{gathered}
\]
give the tabulated upper bound on \(c\).

For fixed \(B\), \(f(B,z)\) increases in \(z\). To see this, expand each \(\phi\) at \(B/2\) with shifts \(z/2,-z/2\). The coefficient of \((z/2)^{2j}\), \(j\ge1\), is
\(2[c_*\phi^{(2j)}(B/2)/(2j)!-2K\phi^{(2j-1)}(B/2)/(2j-1)!]\), strictly positive since \(c_*\ge2K\) and the ratio of the two successive Taylor factors exceeds one. Here \(0\le z\le B<1\) guarantees convergence. The maximum at fixed \(B\) is therefore \((c_*-KB)\phi(B)\), increasing in \(B\) since \(\phi(B)\le B\phi'(B)\) and \(c_*-2KB>0\).

The following are three consecutive improvements of a global upper bound, starting with $L_o=\sqrt3$ from Appendix~\ref{app:mass-geometry}. For each row \(L\ge l\) implies \(Ft\le(c_*-KB_{\max}) W_{\max}<1-l^{-3}\le F\), contradiction.
\[
\begin{array}{ccccc}
l&L_o&B_{\max}&W_{\max}&c_*\\
1.63&\sqrt3&.318&.776&1\\
1.62&1.63&.346&.892&.875\\
1.615&1.62&.360&.954&.866
\end{array}
\]
Use the prior geometric \(c\le1\) in the first row.

For the last two improvements use \(B\le B_{\max}-.112 z^2\), since \(h_0/(2L_o^2)>.112\). Also \(\delta\le1.09 z/(2l^2)\), as follows from the derivative ratio \(C'(\alpha u)\alpha/C'(u)\le\alpha(1+u)^{5/3}<.09\), \(w\le1\). Therefore \(c+\delta<.95\) in both rows. Since \(V=a_0F/(c+\delta)\ge F/(30(c+\delta))\), we have \(Y>.017\) by cubing the lower bound on \(F\). It follows that \(z+.034+.112 z^2<B_{\max}\).

The function \(f(B,z)\) increases with \(B\) because both coefficients \(c_*\pm K z\) are positive. Along \(B=B_{\max}-.112 z^2\) it also increases with \(z\) as long as \(Y\ge0\). In fact, with \(X=(B+z)/2,Y=(B-z)/2\),
\[
 f_z\ge \frac{c_*}{2}(\phi'(X)-\phi'(Y))-K z(\phi'(X)+\phi'(Y)),
 \qquad 0<f_B\le\frac{c_*}{2}(\phi'(X)+\phi'(Y)).
\]
The first bound follows from \(\phi(X)-\phi(Y)\le z(\phi'(X)+\phi'(Y))/2\) by convexity of \(\phi'\). For the ratio of derivative difference and sum, write
\[
 \frac{\phi'(X)-\phi'(Y)}{\phi'(X)+\phi'(Y)}
 =\frac{[(1+\xi)/(1-\xi)]^{5/2}-1}{[(1+\xi)/(1-\xi)]^{5/2}+1}
 \ge\frac{2\xi}{1+\xi^2}\ge (25/26)z,
 \qquad \xi=z/(2-B).
\]
The last inequality uses \(\xi\ge z/2\), \(0\le z<.4\) and monotonicity of \(2\xi/(1+\xi^2)\) on \([0,1)\). For positive imbalance the derivative along the curve is positive by \(25/26-2K/c_*-2(.112)>0\). Take the bound \(z_*\) in each row, for which \(z_*+.034+.112 z_*^2>B_{\max}\). At \(B=B_{\max}-.112 z_*^2\), both \(X,Y\) are nonnegative. Bound their \(\phi\) values from above by \(U_*,V_*\), respectively, as follows:
\[
\begin{array}{cccccccc}
l&L_o&B_{\max}&W_{\max}&c_*&z_*&U_*&V_*\\
1.607&1.615&.3813&1.055&.859&.335&.917&.026\\
1.606&1.607&.3840&1.07&.852&.338&.930&.026
\end{array}
\]
Both upper bounds \((c_*-Kz_*)U_*+(c_*+Kz_*)V_*<1-l^{-3}\) hold, giving the final strict global bound \(L<1.606\).

Clearing positive denominators and taking the indicated powers reduces each row to rational comparisons, recorded in \path{anc/mass/analytic/check_cap.py}.

\paragraph{The Newton margin.}
Since \(p(1-p)\ge1/27\), we have \((18pm)^{-1}\le3(1+t)/2\). From the uniform height estimate in Appendix~\ref{app:mass-geometry},
\[
 h_s\le\tfrac{F}{2}\left[\tfrac{20}{13}s+
       (\tfrac{20}{13})^2 ab(1/m+1/p)\right]<.018 .
\]
Here \(a,b\) in this bound are the light mass fractions, \(F<.759\) by the preceding diagonal bound, \(s\le6/289\), \(ab/m\le ts/4\), and \(ab/p\le s^2/(4p)\). Thus \((5+(19/2)h_s)/(18p)<.3\). Using \eqref{eq:mass-newton}, it suffices to prove
\[
 Z=\frac{\mathcal A}{pm}-\tfrac32(1+t)-.3(Ft+2\sigma W+\kappa P/F)>0 .
\]

\paragraph{Bounds used in the triangle estimates.}

We have \(4/3<L<1.606\) by the preceding diagonal bound, \(U,V<4/3\), \(W\le3/2\), \(r\ge49\), and \(0<\alpha\le1/49\). Also \(.432>C(U)\) and \(F>37/64\). For \(h_0=\sqrt{1-L^2/4}\), the dominant height satisfies
\[
 0\le h_0^2-g^2=\tfrac12[C(\alpha U)+C(\alpha V)]+x^2
 \le\alpha W/3+(\alpha W/(3L))^2
 <.336\alpha W .
\]
The explicit sum is less than \(.0103\), giving \(g>.587\) and \(h_0+g>1.182\). Since \(y=[C(U)-C(V)]/(2L)\), we have \(0\le x\le y<.162\) and
\[
 .986<N=\sqrt{D^2-(x-y)^2}\le D<1.007,\qquad D-1\le.35 H.
\]
Indeed \(H\le(3/2)^2/[4\cdot49\cdot(37/64)]<.02\), and the derivative of \((1-H)^{-1/3}\) on this range is at most \(.35\).

Set \(A=11/12\), \(B=1/67\), \(G(u)=1+u-(1+u)^{1/3}/4\). On \(0\le u\le4/3\),
\[
 .75+Au+Bu^2\le G(u)\le .75+u .
\]
For the lower bound use \(G''(u)=(1+u)^{-5/3}/18\) and Jensen's inequality with the triangular Taylor weight. This gives a quadratic coefficient \((1+u/3)^{-5/3}/36\ge1/67\).

For the heavy-diagonal triangle through a light with side defect \(u\), let \(X=q(\alpha u),Y=q(u),J=D^2\). Its doubled area squared is \(\mathcal D(X,Y,J)=XY-(X+Y-J)^2/4\). The relevant range has \(X>.981,\ 9/16<Y\le1,\ 1\le J<1.007^2\), and therefore \(\partial_J\mathcal D>0\). At \(X=J=1\), \(\mathcal D(1,Y,1)Y^{-5/2}=G(u)\).

At \(J=1\), the negative \(X\)-derivative of \(\mathcal D(X,Y,1)/(XY)^{5/2}\) is at least
\[
 X^{-7/2}Y^{-3/2}[2X-5Y/8-X(1-X)/(2Y)]
       >\tfrac{13}{10}(1+u).
\]
The first inequality follows by expanding the derivative and using \(0<X+Y-1\le Y\). The second uses the indicated bounds on \(X,Y\). Since \(1-X\ge(2/3)\alpha u(1+\alpha u)^{-5/3}\ge(3/5)\alpha u\), the contribution to \(\mathcal A/(pm)\) at this light vertex is at least \(G(u)+(39/50)\alpha u(1+u)\).

At the second primary, the geometric factor is instead \(\mathcal D(X,Y,J)/(JY)^{5/2}\), with the additional raw light mass as weight in \(\mathcal A/(pm)\). The \(X\)-derivative of \(\mathcal D(X,Y,1)\) is at most \((Y+.019)/2\), so the replacement of \(X=1\) costs at most \((7/20)\alpha u(1+u)\) in the normalized factor. The factor \(J^{-5/2}=(1-H)^{5/3}\ge 1-(5/3)H\) costs at most \((5/3)H G(u)\) additionally. The two light-vertex terms of the triangle with dominant apex contribute at least \(t\zeta\) in units \(pm\), where \(\zeta=g^2/L^3\), by dropping each factor \(q(\alpha u)^{-5/2}\ge1\). The unused terms are nonnegative.

The preceding estimates give
\[
 Z\ge AW+B(U^2+V^2)+(\zeta-.75-.3F)t-.6\sigma W
       +(2Ac-.3\kappa)P/F+\mathcal R,
\]
where
\[
 \mathcal R=\tfrac{39}{50}\alpha(W+U^2+V^2)
 -\tfrac7{20}\alpha[a_0U(1+U)+b_0V(1+V)]
 -\tfrac53 H[a_0G(U)+b_0G(V)] .
\]
Multiply by \(2gF/W=2g(c-\sigma)/t\). For \(E=2gFZ/W\) this gives
\[
 \begin{aligned}
 E\ge{}& 2gAF+gFBW(1+d^2)+N(\zeta-.75-.3F)\\
       &+2g(.75-\zeta-.3F)\sigma+(2AN-.6g\kappa)P/W+2gF\mathcal R/W .
 \end{aligned}
\]

\paragraph{Absorbing geometric losses.}

Write \(\zeta_0=h_0^2/L^3\). Replacing \(g\) by \(h_0\) in \(2gAF\) and \(\zeta\) by \(\zeta_0\) in \(N(\zeta-.75-.3F)\) costs at most \(.396\alpha W\) and \(.143\alpha W\), respectively. Use \(h_0^2-g^2<.336\alpha W\), \(h_0+g>1.182\), and \(N<1.007\). The positive term from \(\mathcal R\) contributes at least \(.529\alpha(1+W/2)\), because \(g>.587,F>37/64\), and \(U^2+V^2\ge W^2/2\). This pays both costs since \(W\le3/2\).

Replacing \(N\) by one in \(N(\zeta_0-.75-.3F)\) costs at most \(.35H\), by \(N\le1+.35H\) and \(-1<\zeta_0-.75-.3F<0\). The middle term of \(\mathcal R\) costs at most \((49/30)(1.007)P/(49W)\) after scaling. Use \(a_0U+b_0V=2cP/F,\ U,V<4/3,\alpha\le1/49\). The bound \(\delta/c\le C(U)/L^2<.243\) follows from \(C(\alpha U)-C(\alpha V)\le C(U)-C(V)\), by the derivative ratio. Therefore
\[
 (a_0U+b_0V)/t\le W/[2(1-.243)]<1,\qquad
 a_0G(U)+b_0G(V)\le(7/4)t.
\]
Thus the last term costs at most \((35/12)(1.007)H\). Using \(H\le P/[49(37/64)]\), \(W\le1.5\), \(g<3/4,N>.986\), and \(\kappa\le50/49\), the combined costs leave at least \(1.14P/W\) out of \((2AN-.6g\kappa)P/W\).

Put \(J(L)=(11/6)h_0 F+\zeta_0-.75-.3F\). Using \(\zeta\le\zeta_0\) in the \(\sigma\) term gives
\[
 E\ge J(L)+1.14 W(1-d^2)/4
    +2g(.75-\zeta_0-.3F)\sigma+(1/67)gFW(1+d^2).
\]
Integrating \(C'(u)=(2/3)(1+u)^{-5/3}\) on \([V,U]\) and using convexity gives
\[
 \sigma\ge \frac{Wd^2}{3L^2(1+W/2)^{5/3}} .
\]

\paragraph{One-variable comparison and final sign.}

Let \(L_*=1.606,L_0=4/3\) and \(g_0=\sqrt{1-L^2/4-.0103}\). The product \(g_0 F\) is concave on this full interval, since \(g_0\) is positive, decreasing and concave, while \(F\) is positive, increasing and concave. Its endpoint values exceed \(.426\), giving \(gF>.426\) and \(W\ge Ft/c=2gFt/N>.846\). The previous estimate then gives coefficients \(.241\) for \(1-d^2\) and \(.00537\) for \(1+d^2\).

The coefficient for \(d^2\) from \(\sigma\) exceeds \(.031\). Set \(q_0(L)=.75-\zeta_0-.3F=.45-.7L^{-3}+.25L^{-1}\). It is positive and increasing. Its logarithmic derivative is below \(1.54\), by \(q_0\) increasing and \(q'_0\) decreasing and the values at \(L_0\). The negative logarithmic derivative of \(g_0/L^2\) is \(L/(4g_0^2)+2/L>1.85\) by bounding the terms separately at the endpoints. Thus \(2g_0q_0/(3L^2)\) decreases. Also \(W/(1+W/2)^{5/3}\) increases for \(0<W\le1.5\). The product of the first expression at \(L_*\) and the latter at \(.846\) exceeds \(.031\), as verified by sixth powers.

The function \(J\) is concave. Dropping its negative \(h_0''F\) term, its second derivative multiplied by \(L^5\) is at most
\[
 15.6-22h_0-11L^2/(4h_0)-L^2/2<0
\]
using \(.5959<h_0<.746\). At the endpoints \(J(L_*)>-.0631\) and \(J(L_0)>-.0631+.59(L_*-L_0)\), so \(J(L)>-.0631+.59(L_*-L)\).

Finally put \(\lambda=\delta/c\). The dominant defect difference is at most \(.09[C(U)-C(V)]\) by the derivative ratio. Also \(c\ge .986/(2h_0)\) and \(C(U)+C(V)\le4h_0-2\) by the preceding diagonal bound. Hence
\[
 \lambda\le j(L)=1.09 h_0(4h_0-2)/(.986 L^2).
\]
We have \(j(L_*)<.0981\) by \(h_0(L_*)<.596\). The product derivative gives \(|j'|<2.4\) by \(h_0<.746, |h'_0|<.675, 4h_0-2<.984, |(4h_0-2)'|<2.7, L^{-2}<.563, |(L^{-2})'|<.844\), using weak inequalities at the endpoints if needed. Since \(V\ge Ft/[30(c+\delta)]\), we have \(V/W\ge(1-\lambda)/[30(1+\lambda)]\), and therefore
\[
 d^2\le [1-2(1-\lambda)/(30(1+\lambda))]^2
       \le .894+.64(L_*-L).
\]
For the last bound the square on the right has derivative in \(\lambda\) at most \(4/15\) on \(0\le\lambda\le1\); the same bounds show \(j(L)<1\).

Combining the comparisons gives
\[
 \begin{aligned}
 E&>-.0631+.59(L_*-L)+.241(1-d^2)+.031d^2+.00537(1+d^2)\\
  &\ge .00033078+[.59-.20463\cdot.64](L_*-L)>0 .
 \end{aligned}
\]
This proves spectral instability on the entire strip, with mass endpoints included. The exact scalar comparisons are recorded in \path{anc/mass/analytic/check_narrow.py}.